\documentclass[a4paper,10.5pt]{article}
\usepackage{amsmath,amssymb,amsthm}
\usepackage{etoolbox}

\makeatletter
\patchcmd{\maketitle}{\@fnsymbol}{\@arabic}{}{}
\makeatother

\usepackage{color}

\theoremstyle{definition}
 \newtheorem{dfn}{Definition}[section]
 \newtheorem{remark}[dfn]{Remark}

\theoremstyle{plain}
 \newtheorem{thm}[dfn]{Theorem}
   
 \newtheorem{lem}[dfn]{Lemma}

\numberwithin{equation}{section}

\title{Global well-posedness, large-time behavior, and the zero-activity limit of the incompressible active nematic liquid crystal system}
\author{
Miho Murata
\thanks{Department of Mathematical and System Engineering,
Faculty of Engineering,
Shizuoka University, 
3-5-1 Johoku, Chuo-ku, Hamamatsu-shi, Shizuoka,
432-8561, Japan
\endgraf
e-mail address: murata.miho@shizuoka.ac.jp
\endgraf
Supported by JSPS KAKENHI Grant Numbers JP26K06877, JP23K22405
}
\enskip and \enskip
Apala Majumdar
\thanks{Department of Mathematics, The University of Manchester,
Manchester M13 9PL, United Kingdom
\endgraf 
e-mail address: apala.majumdar@manchester.ac.uk
\endgraf
Supported by a University of Manchester start-up grant}}
\date{}

\begin{document}
\maketitle

\begin{abstract}
We study the global well-posedness and large-time behavior of the incompressible active nematic liquid crystal system in the whole space $\mathbb R^N$, $N \ge 3$, close to the trivial equilibrium. 
Using time-weighted maximal $L_p$-$L_q$ regularity and decay estimates for the associated semigroups, we establish the global existence and uniqueness of solutions for sufficiently small initial data in suitable Besov spaces. 
We treat both the cases $a > 0$ and $a = 0$, where $a$ is a temperature dependent parameter in the bulk potential, and obtain polynomial decay estimates.
In particular, when $a = 0$, the decay rates for the velocity are slower than those obtained for $a>0$. 
We also investigate the dependence of the admissible size of the initial data on the parameters $a$ and $\kappa$, where $\kappa$ denotes the activity coefficient. 
Finally, we rigorously justify the zero-activity limit $\kappa \to 0$ by establishing convergence of solutions of the active system to those of the corresponding passive system in time-weighted norms.
\end{abstract}

\section{Introduction}
Liquid crystals are states of matter that exhibit properties intermediate between those of liquids and solids. 
Nematic liquid crystals, one of the most common liquid crystals, are anisotropic fluids that possess long-range orientational order without positional order. 
In contrast to isotropic fluids, the constituent molecules tend to align along a preferred direction, while retaining the ability to flow.
Moreover, the molecular alignment is nonpolar, meaning that the directions represented by a unit vector $n$ and its opposite $-n$ are physically equivalent.
For general background on liquid crystals, we refer to de Gennes and Prost \cite{GP}.

Active matter refers to nonequilibrium systems whose constituents continuously consume energy and convert it into mechanical motion or forces. 
In some active matter systems, the constituents exhibit nematic orientational order, in which they tend to align along a common axis without distinguishing between opposite directions. Such systems can be described as active nematic liquid crystals. 
Examples include suspensions of swimming bacteria exhibiting nematic order \cite{NN} and microtubule bundles driven by molecular motors \cite{SC}.

In contrast to passive nematic liquid crystals, whose constituents do not generate active stresses through continuous energy consumption, active nematics generate internal stresses that can induce spontaneous fluid motion even in the absence of external forces. 
Thus, active nematics combine the orientational order characteristic of conventional nematic liquid crystals with the nonequilibrium dynamics of active matter.

In the Landau-de Gennes theory, the orientational order of nematic liquid crystals is described by a symmetric traceless tensor, called the $Q$-tensor; see \cite{GP}.
In the $N$-dimensional setting, the $Q$-tensor is a symmetric traceless $N \times N$ matrix, that is,
\[
	S_0 =\{Q \in \mathbb R^{N^2} \mid {\mathrm tr} Q=0, \enskip Q=Q^\mathsf{T}\},
\]
where $Q^{\mathsf T}$ denotes the transposed $Q$.
The $Q$-tensor characterizes the degree and direction of molecular alignment. 
In particular, $Q=0$ corresponds to the isotropic state, in which there is no preferred direction of molecular orientation, whereas $Q \ne 0$ models nonzero orientational order or an ordered nematic phase.
The $Q$-tensor formulation allows spatial variations in both the degree and directions of orientational ordering and provides a framework for describing transitions between isotropic and nematic states.

We consider the incompressible active nematic liquid crystal model based on the Beris-Edwards formulation \cite{BE}, as described in \cite{DMYS}. 
We focus on the co-rotational case, in which the flow-alignment parameter, characterizing the relative effects of tumbling and alignment, is set to zero.
%
%We consider the co-rotational case of the incompressible active nematic liquid crystal model based on the Beris-Edwards formulation described in \cite{DMYS}, 
%in which the flow-alignment parameter, characterizing the relative effects of tumbling and aligning, is set to zero. 
In this case, the coupling term describing the rotation of the nematic order tensor induced by the fluid flow is given by
$W(u)Q - QW(u)$, where 
$W(u) = (\nabla u -(\nabla u)^{\mathsf T})/2$
denotes the antisymmetric part of $\nabla u$.
More precisely, we consider the following system in the $N$-dimensional Euclidean space $\mathbb R^N$, $N \ge 3$:
\begin{equation}\label{nonlinear0}
\left\{
	\begin{aligned}
		&\partial_t u + (u \cdot \nabla)u + \nabla p \\
		&\enskip = \mu \Delta u + {\rm Div}(QH - HQ) - L{\rm Div} (\nabla Q \odot \nabla Q) - \kappa {\rm Div} Q,
		& \quad&\text{in $\mathbb R^N \times (0, T)$}, \\
		&{\rm div} u=0& \quad&\text{in $\mathbb R^N \times (0, T)$}, \\
		&\partial_t Q + (u \cdot \nabla)Q = \Gamma H - W(u) Q + Q W(u) 
		& \quad&\text{in $\mathbb R^N \times (0, T)$}, \\
		&(u, Q)|_{t=0} = (u_0, Q_0)& \quad&\text{in $\mathbb R^N$}.
	\end{aligned}\right.
\end{equation}
Here, $\partial_t = \partial/\partial t$, $t$ is the time variable, 
$u(x, t) = (u_1(x, t), \ldots, u_N(x, t))^{\mathsf T}$ is the fluid velocity,
$Q=(Q_{ij}(x, t)) \in S_0$ is the order parameter tensor for $i, j= 1, \dots, N$, 
and $p=p(x, t)$ is the pressure.
For a vector of functions $v$,
we set ${\rm div} v = \sum_{j=1}^N \partial_j v_j$,
and also for $N \times N$ matrix field $A$ with $(j,k)^{\rm th}$ components $A_{jk}$, 
the quantity ${\rm Div} A$ is an 
$N$-vector with $j^{\rm th}$ component $\sum_{k=1}^N\partial_kA_{jk}$,
where $\partial_k=\partial/\partial x_k$.
In addition,
%$D(u) = (\nabla u +(\nabla u)^{\mathsf T})/2$ and
%$W(u) = (\nabla u -(\nabla u)^{\mathsf T})/2$
%denotes the antisymmetric parts of $\nabla u$,
the $(i, j)$ component of $\nabla Q \odot \nabla Q$
is $\sum^N_{\alpha, \beta = 1} \partial_i Q_{\alpha\beta} \partial_j Q_{\alpha\beta}$,
$I$ is the $N\times N$ identity matrix, $\mu>0$ denotes the viscosity coefficient, $L>0$ is the elastic constant, $\Gamma^{-1} > 0$ is the rotational viscosity, $\kappa \in \mathbb R$ is the activity coefficient.
Depending on the sign of the activity coefficient $\kappa$, active nematic systems can exhibit two distinct types of force-dipole behavior. 
For $\kappa>0$, the particles are extensile, whereas for $\kappa<0$, they are contractile.
Extensile particles drive fluid outward along their long axes and inward from their sides, whereas contractile particles generate flows in the opposite directions.
For simplicity, we focus on the case $\kappa > 0$ and also investigate the zero-activity limit $\kappa \to 0$, in which the active system reduces to the corresponding passive system.

The molecular field $H$, which drives the relaxational dynamics of the nematic order tensor $Q$, is given by
\[
	H = L\Delta Q - A Q + B\left(Q^2 - \frac{{\mathrm tr}(Q^2)}{N}I \right) - C Q {\mathrm tr}(Q^2).
\]
It is defined by $H = -\delta \mathcal F(Q)/\delta Q$, where the variational derivative is taken in the space $S_0$, and $\mathcal F(Q)$ is 
the Landau-de Gennes free energy functional
\[
	\mathcal F(Q)=\int_{\mathbb R^N}\left(\frac{L}{2} |\nabla Q|^2 + F(Q)\right) \,dx.
\]
Here, $F(Q)$ denotes the bulk free energy density defined by
\[
	F(Q) = \frac{A}{2} {\mathrm tr}(Q^2) - \frac{B}{3} {\mathrm tr}(Q^3) + \frac{C}{4}({\mathrm tr}(Q^2))^2
\]
with material parameters $A, B \in \mathbb R$ and $C>0$. 
The coefficient $A$ may depend on temperature. 
In thermotropic models, $A$ is often taken to be proportional to $T-T_*$, where $T_*$ is a characteristic temperature below which the isotropic phase loses stability (cf. \cite{TDGY}). 
%In lyotropic models, the concentration dependence of $A$ may be described by $A = k(\rho_*-\rho)/2$, where $k>0$ and $\rho_*$ is a characteristic concentration (cf. \cite{MP}).}
In particular, $A=0$ corresponds to $T=T_*$, at which the linear bulk relaxation vanishes.

Set $\nu = \Gamma L$, $a = \Gamma A$, $b = \Gamma B$, and $c = \Gamma C$.
Then we separate \eqref{nonlinear0} into linear parts and nonlinear parts as follows:
\begin{equation}\label{nonlinear}
\left\{
	\begin{aligned}
		&\partial_t u - \mu \Delta u + \nabla p + \kappa {\rm Div} Q = f(u, Q),
		\enskip
		{\rm div} u=0
		& \quad&\text{in $\mathbb R^N \times (0, T)$}, \\
		&\partial_t Q - \nu \Delta Q + aQ
		=G(u, Q) & \quad&\text{in $\mathbb R^N \times (0, T)$}, \\
		&(u, Q)|_{t=0} = (u_0, Q_0)& \quad&\text{in $\mathbb R^N$},
	\end{aligned}\right.
\end{equation}
The right-hand sides
\begin{equation}\label{nonlinear term} 
\begin{aligned}
	f(u, Q)&= -(u \cdot \nabla)u - L{\rm Div} (\nabla Q \odot \nabla Q) + L{\rm Div}(Q \Delta Q - \Delta Q Q),\\
	G(u, Q)&= -(u \cdot \nabla) Q - W(u)Q + QW(u) + b\left(Q^2 - \frac{{\mathrm tr}(Q^2)}{N}I \right) -c Q {\mathrm tr}(Q^2).
\end{aligned}
\end{equation}

When $\kappa=0$, the system reduces to the co-rotational passive Beris-Edwards model.
The passive system has been extensively studied from a mathematical perspective.
In particular, Paicu and Zarnescu \cite{PZ2} established the global existence of weak solutions in two and three dimensions as well as weak-strong uniqueness in two dimensions.
Liu and Zhao \cite{LZ} investigated the global existence of smooth solutions for sufficiently small initial data $(u_0, Q_0) \in L_3(\mathbb R^3) \times (\dot W^1_3(\mathbb R^3) \cap L_\infty(\mathbb R^3))$. 
They also proved uniqueness under the additional assumptions $u_0 \in L_2(\mathbb R^3)$ and $Q_0 \in H^1(\mathbb R^3)$.

We next review some results on the active nematic liquid crystal system.
Chen, Majumdar, Wang, and Zhang \cite{CMWZ} established the existence of global weak solutions in two and three dimensions. 
In two dimensions, they also proved higher regularity and weak-strong uniqueness. Lian and Zhang \cite{LianZ} obtained the existence of global weak solutions for an inhomogeneous incompressible active liquid crystal system in bounded domains in two and three dimensions. Yang and Li \cite{YL} established a weak-strong uniqueness result for Leray-Hopf type weak solutions in the three-dimensional whole space. 
Furthermore, Yang \cite{Y} established the local existence and uniqueness of Koch-Tataru type solutions for sufficiently small initial data in $(u_0, Q_0) \in BMO^{-1}(\mathbb R^3) \times L_\infty(\mathbb R^3)$.

Recently, Yang and Yang \cite{YY} investigated the global well-posedness and large-time behavior of a three-dimensional incompressible active liquid crystal system. 
Their analysis is restricted to the case $a>0$.
They established the global existence and uniqueness of strong solutions for sufficiently small initial data $(u_0, Q_0) \in H^s(\mathbb R^3) \times H^{s+1}(\mathbb R^3)$, where $s \ge 2$. Under additional assumptions on the initial data, they also obtained optimal decay rates for solutions.
In particular, they pointed out that global well-posedness for initial data in $H^1(\mathbb R^3) \times H^2(\mathbb R^3)$ remains unclear. 

Another important issue is the zero activity limit, that is, 
the convergence of solutions of the active system to those of the corresponding passive system as $\kappa \to 0$.
Jiang, Tang, and Wang \cite{JTW} established global well-posedness for an active nematic liquid crystal system on the torus $\mathbb T^N$ with $N=2, 3$. 
Under additional regularity assumptions on the initial data, they also rigorously justified the zero-activity limit toward the corresponding passive system.

In the present paper, we investigate the global well-posedness and large-time behavior of solutions near the trivial equilibrium in the whole space $\mathbb R^N$, $N \ge 3$, with particular emphasis on the effects of the parameters $a$ and $\kappa$. 
First, we establish global well-posedness and time-weighted decay estimates for $a>0$. 
We then consider the case $a=0$, which was not treated in \cite{YY}, and obtain decay estimates for the velocity with decay exponents reduced by $1/2$ compared with those for $a>0$. 
Finally, we investigate the zero-activity limit $\kappa \to 0$, which was also not addressed in \cite{YY}, and establish convergence of solutions of the active system to those of the corresponding passive system in time-weighted norms.

To obtain these results, we employ a time-weighted maximal $L_p$-$L_q$ regularity framework, where $p$ and $q$ denote the time and spatial integrability exponents, respectively. 
This framework provides control of time derivatives and higher-order spatial derivatives. 
Combined with decay estimates for the semigroups, we can establish polynomial decay estimates for solutions.
These estimates enable us to control the nonlinear terms on the infinite time interval and then construct solutions by a fixed-point argument. 
In particular, appropriate choices of time weights allow us to obtain different decay estimates for the cases $a>0$ and $a=0$.
By carefully tracking the constants in these estimates, we also investigate how the admissible size of the initial data depends on $a$ and $\kappa$.

Our approach also allows us to relax the Sobolev regularity assumptions on the initial data imposed in \cite{YY}. 
In the three-dimensional case, Theorem \ref{global} allows $p=2$ and $q = 2, 6$. 
In particular, the initial data satisfy $u_0 \in H^1(\mathbb R^3)$ and $Q_0 \in H^2(\mathbb R^3)$, together with the additional conditions $u_0 \in B^1_{6, 2}(\mathbb R^3) \cap L_r(\mathbb R^3)$ and $Q_0 \in B^2_{6, 2}(\mathbb R^3) \cap B^2_{r, 2}(\mathbb R^3)$. 
Thus, compared with \cite{YY}, which assumes initial data in $H^s(\mathbb R^3)\times H^{s+1}(\mathbb R^3)$ with $s\ge 2$, our result requires lower Sobolev regularity, although additional integrability and Besov regularity conditions are imposed on the initial data.

\subsection{Notation}
We summarize several symbols and functional spaces used 
throughout the paper.
Let $\mathbb N$, $\mathbb R$, and $\mathbb C$ denote the sets of 
all natural numbers, real numbers, and complex numbers, respectively. 
Set $\mathbb N^N_0 = \mathbb N^N \cup \{0\}$.

For Banach spaces $X$ and $Y$, $\mathcal L(X,Y)$ denotes the set of 
all bounded linear operators from $X$ into $Y$,
$\mathcal L(X)$ is the abbreviation of $\mathcal L(X, X)$, and 
$\rm{Hol}\,(U, \mathcal L(X,Y))$ denotes
 the set of all $\mathcal L(X,Y)$ valued holomorphic 
functions defined on a domain $U$ in $\mathbb C$. 

For $1 \le p \le \infty$ and $m \in \mathbb N_0$,
$L_p(\mathbb R^N)$ and $W_p^m(\mathbb R^N)$ 
denote the Lebesgue space and Sobolev space on $\mathbb R^N$;
while $\|\cdot\|_{L_q(\mathbb R^N)}$ and $\|\cdot\|_{W_q^m(\mathbb R^N)}$
denote their norms, respectively.
Set $W^0_p(\mathbb R^N) = L_p(\mathbb R^N)$.
In addition, for $m, n \in \mathbb N_0$, $m < n$, $0< \theta <1$, and $1 \le p, q \le \infty$, let $s = (1-\theta)m + \theta n$.
We define the Besov space on $\mathbb R^N$ as
\[
	B^s_{q, p}(\mathbb R^N) = (W^m_q(\mathbb R^N), W^n_q(\mathbb R^N))_{\theta, p}
\]
with the norm $\|\cdot\|_{B_{q, p}^s(\mathbb R^N)}$ (cf. \cite[Theorem 6.2.4]{BL}),
where $(\cdot, \cdot)_{\theta, p}$ denotes the real interpolation functor.

The $d$-product space of $X$ is defined by 
$X^d=\{f=(f, \ldots, f_d) \mid f_i \in X \, (i=1,\ldots,d)\}$,
while its norm is denoted by 
$\|\cdot\|_X$ instead of $\|\cdot\|_{X^d}$ for the sake of 
simplicity. 

For the Banach space X, we also denote the usual Lebesgue space and Sobolev space of $X$-valued functions 
defined on time interval $I$ by $L_p(I, X)$ and $W^m_p(I, X)$ with $m \in \mathbb N$; 
while $\|\cdot\|_{L_p(I, X)}$, $\|\cdot\|_{W_p^m(I, X)}$
denote their norms, respectively.

For vectors $u$ and $v$, we define 
\[
	(u, v) = \sum^N_{j=1} \int_{\mathbb R^N} u_j(x) \overline{v_j(x)}\,dx,
\]
where $\overline{v_j(x)}$ is the complex conjugate of $v_j(x)$.

Let $\mathcal F$ and $\mathcal F^{-1}$ 
denote the Fourier transform and 
its inverse transform, respectively, which are defined by 
\begin{align*}
	\mathcal F[f](\xi) = \widehat f (\xi) = \int_{\mathbb R^N} e^{-ix \cdot \xi}f(x)\,dx, \quad
	\mathcal F^{-1}[g](x) = \frac{1}{(2\pi)^N} \int_{\mathbb R^N} e^{ix \cdot \xi}g(\xi)\,d\xi. 
\end{align*}
The Laplace transform $\mathcal L$ and its inverse transform $\mathcal L^{-1}$
are defined by
\begin{equation}\label{def:L}
	\mathcal L[f](\lambda) = \int_{\mathbb R}e^{-\lambda t}f(t)\,dt, \quad
	 \mathcal L^{-1}[g](t)= \frac{1}{2\pi}\int_{\mathbb R}e^{\lambda t}g(\tau)\,d\tau,
\end{equation}
which are written by the Fourier transform
and its inverse transform in $\mathbb R$ as 
\[
	\mathcal L[f](\lambda) = \mathcal F[e^{-\gamma t}f(t)](\tau),
	\quad \mathcal L^{-1}[g](t) = e^{\gamma t}\mathcal F^{-1}[g(\tau)](t),
\]
where $\lambda=\gamma+i\tau$.

The letter $C$ denotes generic constants, and the constants 
$C_{a,b,\ldots}$ and $C(a, b, \ldots)$ depend on $a,b,\ldots$. 
The values of constants $C$ and $C_{a,b,\ldots}$ 
may change from line to line. 

Furthermore, we introduce the following spaces:
\begin{align*}
	\widehat H^1_q(\mathbb R^N) &= \{f \in L_{q, {\rm loc}} (\mathbb R^N) \mid \nabla f \in L_q(\mathbb R^N)^N\},\\
	J_q(\mathbb R^N) &=\{u \in L_q(\mathbb R^N)^N \mid (u, \nabla \varphi) = 0 \quad \forall \varphi \in \widehat H^1_{q'}(\mathbb R^N)\},
\end{align*}
where $q'=q/(q-1)$.
We construct global solutions in the following function spaces associated with maximal $L_p$-$L_q$ regularity (see Definition \ref{def:mr} below):
\begin{equation}\label{sol space}
\begin{aligned}
	X_{p, q, T}^1 &=  
	W^1_p((0, T), L_q(\mathbb R^N)^N) \cap L_p((0, T), W^2_q(\mathbb R^N)^N),\\
	X_{p, q, T}^2 &=
	W^1_p((0, T), W^1_q(\mathbb R^N; S_0)) \cap L_p((0, T), W^3_q(\mathbb R^N; S_0)).
\end{aligned}
\end{equation}
We call these spaces the maximal $L_p$-$L_q$ regularity classes.
Their time trace spaces at $t=0$ are characterized by real interpolation.  
%Besov spaces arise naturally as trace spaces in the maximal $L_p$-$L_q$ regularity framework. 
%In particular, the time trace space associated with $W^1_p((0,T), L_q(\mathbb R^N)) \cap L_p((0,T), W^2_q(\mathbb R^N))$ is given by
More precisely,
\begin{align*}
	\operatorname{Tr}_{t=0} X_{p, q, T}^1
	&=(L_q(\mathbb R^N), W^2_q(\mathbb R^N))_{1-1/p,p}
	=B^{2(1-1/p)}_{q, p}(\mathbb R^N),\\
	\operatorname{Tr}_{t=0} X_{p, q, T}^2
	&=(W^1_q(\mathbb R^N; S_0), W^3_q(\mathbb R^N; S_0))_{1-1/p,p}
	=B^{3-2/p}_{q, p}(\mathbb R^N; S_0)
\end{align*}
(cf. \cite[Proposition 1.2.10]{L}).
This is the reason why we choose initial data in Besov spaces for our analysis.

%We employ spatial exponents $q_1$ and $q_2$, together with an additional exponent $r$ when necessary. 
%The exponent $q_1$ is used to derive decay estimates, while the condition $q_2>N$ is imposed to apply Sobolev's embedding theorem when estimating the nonlinear terms in the maximal regularity framework. 
%The precise conditions on these exponents will be specified in the main theorems below.
We employ three spatial exponents $r$, $q_1$, and $q_2$. 
The exponent $r$ is used to obtain decay estimates through the $L_r$-$L_q$ estimates for the associated semigroups, while $q_1$ determines the decay rates of the solutions. 
The exponent $q_2>N$ is chosen to apply Sobolev's embedding theorem when estimating the nonlinear terms. 
The precise relationships among these exponents, as well as additional restrictions required for the time-weighted estimates, are specified in each theorem below.
%We will choose two spatial exponents $q_1$ and $q_2$; $q_1$ is required for decay estimates under the condition $2 < q_1 < N$, while $q_2$ is necessary for maximal regularity estimates.
%Since Sobolev's embedding theorem is used to estimate the nonlinear terms, the condition $q_2 > N$ is required. Detailed conditions will be described in the main theorems below.

\subsection{Main theorem}
In this paper, we consider \eqref{nonlinear} for $a \ge 0$. Since $a=\Gamma A$ with $\Gamma>0$, the condition $a \ge 0$ corresponds to the high-temperature regime $T \ge T_*$ in thermotropic model.
%, or to the low-concentration regime $\rho \le \rho_*$ in the lyotropic model.}
In this subsection, we state our main results concerning global well-posedness, large-time behavior, and the zero-activity limit.
In each global well-posedness result below, the quantity $\mathcal I$ denotes the size of the initial perturbation from the trivial equilibrium $(u, Q) = (0, 0)$. 
The smallness condition $\mathcal I \le \epsilon^2$ ensures that the initial data are sufficiently close to this equilibrium in the prescribed function spaces. 
Physically, this corresponds to a small perturbation of the isotropic state with zero fluid velocity.

For $a>0$, we establish global well-posedness in two different ranges of $p$.
%In order to state the global well-posedness for \eqref{nonlinear0} with $a>0$, 
We introduce a space for initial data for the first two theorems.
\begin{align*}
%X^\rho_{p, q, t}
%&= L_p((0, t), W^3_q(\BR^N)) \cap W^1_p((0, t), W^1_q(\BR^N)), \\
%X^\bu_{p, q, t}
%&= L_p((0, t), W^2_q(\BR^N)^N) \cap W^1_p((0, t), L_q(\BR^N)^N), \\
%	D_{q, p}(\mathbb R^N)&=\{(u, Q) \mid u \in (B^{2(1-1/p)}_{q, p}(\mathbb R^N)^N \cap J_q(\mathbb R^N)), \enskip 
%	Q \in B^{3-2/p}_{q, p}(\mathbb R^N; S_0)\},\\
	\mathcal X(\mathbb R^N) &= \Big{\{}(u, Q) \mid u \in \bigcap_{q=q_1, q_2} \left(B^{2(1-1/p)}_{q, p}(\mathbb R^N)^N \cap J_q(\mathbb R^N)\right) \cap L_r(\mathbb R^N)^N,\\
	& Q \in \bigcap_{q=r, q_1, q_2} B^{3-2/p}_{q, p}(\mathbb R^N; S_0) \Big{\}}.
\end{align*}
Here,
the Besov spaces are used to apply maximal regularity.
In addition, $L_r(\mathbb R^N)$ is required to obtain the decay estimates.
To obtain the decay estimates of the velocity, we use the $L_r$-$L_{q_i}$ estimate for the Stokes semigroup with $i=1, 2$.

First, we state the case of $1< p \le 2$. Define
\begin{equation}\label{N}
\begin{aligned}	
	\mathcal N_1 (u)(T)
	&=\sum_{q=q_1, q_2} 
	\left(\|<t>^{\beta} u\|_{L_\infty((0, T), L_q(\mathbb R^N))}
	+ \|<t>^{\beta} \partial_t u\|_{L_p((0, T), L_q(\mathbb R^N))}\right)\\
	&\enskip +\|<t>^{\beta} \nabla u\|_{L_p((0, T), W^1_{q_1}(\mathbb R^N))}
	+ \|<t>^{\beta} u\|_{L_p((0, T), W^2_{q_2}(\mathbb R^N))}, \\
	\mathcal N_2 (Q)(T)
	&=\sum_{q=r, q_1, q_2} 
	\big(\|e^{\gamma t} Q\|_{L_\infty((0, T), W^1_q(\mathbb R^N))}
	+ \|e^{\gamma t} \partial_t  Q\|_{L_p((0, T), W^1_q(\mathbb R^N))}\\
	&\enskip + \|e^{\gamma t} Q\|_{L_p((0, T), W^3_q(\mathbb R^N))}\big), 
\end{aligned}
\end{equation}
where $<t>= 1+t$, $\beta$ and $\gamma$ are given in Theorem \ref{global} below.
These quantities are designed to capture both the regularity and the large-time decay of solutions. 
The functional $\mathcal N_1(u)(T)$ measures the polynomial decay of the velocity together with time-weighted control of its time and spatial derivatives. 
On the other hand, $\mathcal N_2(Q)(T)$ controls the exponential decay of the $Q$-tensor, together with its times and spatial derivatives. 
The different time weights reflect the distinct decay properties of the linearized equations: the velocity exhibits polynomial decay governed by the Stokes semigroup, 
while the $Q$-tensor decays exponentially thanks to the damping term when $a>0$. 
Moreover, the spatial norms are chosen to apply maximal $L_p$-$L_q$ regularity and to control the nonlinear terms through suitable product estimates and Sobolev embeddings.

\begin{thm}\label{global} Assume that $a, \kappa>0$ and $0 < \gamma < a/2$.
Let $0 < T < \infty$, $0 < \sigma < 1$, and
let $p$ be an exponent with $1 < p \le 2$ and set $p'=p/(p-1)$.
Suppose that one of the following conditions holds:
\begin{enumerate}
\item \label{N ge 3}
Let $N \ge 3$.
Let $r$, $q_1$, and $q_2$ be numbers such that
\begin{equation}\label{condi:pq}
	r= q_1/2, \enskip q_1=2+\sigma, 
\enskip
\left\{
\begin{aligned}
	&q_2 \geq \frac{N(2+\sigma)}{N-(2+\sigma)}& &{\text if~} N=3, 4, \\
	&q_2>N& &{\text if~} N\geq 5.
\end{aligned}
\right.
\end{equation}
\item \label{N=3}
Let $N=3$.
Let 
$r$, $q_1$, and $q_2$ be numbers such that
\[
	r = \left(\frac12 + \frac{1}{2+\sigma}\right)^{-1} = \frac{2(2+\sigma)}{4+\sigma}, \enskip q_1=2, \enskip q_2=6.
\]
\end{enumerate}
Set 
\[
	\ell = \frac{N}{2}\left(\frac{1}{r} - \frac{1}{q_1}\right) + \frac12.
\]
Suppose that 
\begin{equation}\label{condi:b}
	\frac{1}{p'} < \beta < \ell -\frac{1}{p}.
\end{equation}
Then there exists a small number $\epsilon_0=\epsilon_0 (\kappa, a)>0$ such that 
the following assertion holds.

Let $0 < \epsilon \le \epsilon_0$, and 
assume that initial data 
$(u_0, Q_0) \in \mathcal X(\mathbb R^N)$
with
\[
	\mathcal I :=
	\sum_{q=q_1, q_2} \|u_0\|_{B^{2(1-1/p)}_{q, p}(\mathbb R^N)} +\|u_0\|_{L_r(\mathbb R^N)}
	 + \sum_{q=r, q_1, q_2} \|Q_0\|_{B^{3-2/p}_{q, p}(\mathbb R^N)} < \epsilon^2.
\]
Then
the problem \eqref{nonlinear0} 
admits a unique solution $(u, Q, p)$ with
\begin{align*}
	&u \in X^1_{p, q_1, T} \cap X^1_{p, q_2, T}, \quad
	Q \in X^2_{p, r, T} \cap X^2_{p, q_1, T} \cap X^2_{p, q_2, T},\\
	& p \in \bigcap_{q=q_1, q_2} L_p((0, T), \widehat H^1_q(\mathbb R^N))
\end{align*}
satisfying the estimates
\begin{align*}
	&\mathcal N_1 (u)(T) + \mathcal N_2 (Q)(T)\le \epsilon, \\
	&\sum_{q = q_1, q_2} \|<t>^{\beta} \nabla p\|_{L_p((0, T), L_q(\mathbb R^N))} \le C(1+\kappa)\epsilon
\end{align*}
with some positive constant $C=C(N, p, \sigma, q_1, q_2, \mu, \nu, b, c, L, \gamma, \beta)$.

\end{thm}

\begin{remark} \thetag1~
%The estimate \eqref{thm1.1 decay} provides the uniform estimate in $T$ of the solutions. 
Since $T>0$ is arbitrary and $\epsilon$ is independent of $T$, Theorem \ref{global} yields the global well-posedness of \eqref{nonlinear0} and the polynomial decay of the velocity and exponential decay of the $Q$-tensor. 
The decay of $u$ describes the relaxation of the fluid velocity toward the zero steady state, 
while the decay of $Q$ represents the relaxation of the orientational order toward the isotropic state.\\
%$T>0$ is taken arbitrarily
% and $\epsilon$ is chosen independent of $T$,
%therefore, Theorem \ref{global} 
%yields the global well-posedness for  
%\eqref{nonlinear0}.\\
%\thetag2~ 
%\textcolor{red}
%{The quantity $\mathcal I$ measures the size of the initial perturbation from the trivial equilibrium $(u, Q)=(0, 0)$. 
%Physically, this corresponds to a small perturbation of the isotropic equilibrium state with zero fluid velocity.}\\
\thetag2~ 
When \eqref{N ge 3},
$q_2$ satisfies $q_2 > N$ for any $N \geq 3$ because
$N(2+\sigma)/(N-(2+\sigma)) >N$ when $N=3, 4$.
By \eqref{condi:pq}, we can choose $q_2=15$ when $N=3$,
for instance.
\\
\thetag3~
To derive the time-weighted a priori estimates for the velocity, we decompose the solution into two parts: one satisfying a time-shifted Stokes equation and the other satisfying an auxiliary Stokes equation, which we call the compensation equation. 
The details of this decomposition are given in Section \ref{proof of main}.
To derive the time-weighted a priori estimates for the velocity $u$ in the compensation equation, we require the conditions
\begin{equation}\label{condi:apriori}
	\beta p' > 1, \quad \left(\ell -\beta \right)p > 1, \quad \frac{N}{2}\left(\frac{1}{r}-\frac{1}{q}\right) >\beta 
\end{equation}
for $q=q_1, q_2$ and $0 < \sigma <1$,
where the last condition is necessary to estimate the lower-order terms in $L_\infty$-$L_q$ setting.
If $1 < p \le 2$, the last condition of \eqref{condi:apriori} automatically follows from the second one.
Therefore, we choose $\beta$ such that \eqref{condi:b} holds.
\\
\thetag4~
To find $\beta$ satisfying \eqref{condi:b}, $1/p'<\ell -1/p$ is necessary.
When \eqref{N ge 3}, this condition is equivalent to $q_1 < N$. 
Furthermore, to consider the space $L_{q_1/2}$, $q_1/2>1$ is necessary; therefore, we choose $q_1$ such that $2<q_1<N$. 
Then we need the constraint regarding dimensions to be necessary; namely, $N \ge 3$.
%On the other hand, we can choose any $p$ with $1<p<\infty$.
\\
\thetag5~
To obtain the decay estimates of $u$ in $L_{q_1}(\mathbb R^N)$, we need conditions $\beta p'>1$ and 
\[
	\left\{\frac{N}{2}\left(\frac{1}{r} - \frac{1}{q_1}\right) - \beta\right\}p > 1.
\]
To choose $\beta$ satisfying these condition, $N>2(2+\sigma)$ is necessary.
Therefore, we only consider the decay estimate of $(\nabla, \nabla^2) u$ in $L_{q_1}(\mathbb R^N)$.
\\
\thetag6~
The proof of Theorem \ref{global} can also be applied to the passive system, namely, \eqref{nonlinear0} with $\kappa=0$, yielding a global solution in the same function space as in the active case. This allows us to study the zero-activity limit $\kappa \to 0$, see Theorem \ref{thm:lim}.
\end{remark}

Next, we state the case of $p>2$. We define
\begin{equation}\label{def:l}
	\ell_1 = \frac{N}{2 q_1} - \delta, \quad \ell_2 = \frac{N}{q_1} - \frac{N}{2 q_2} - \delta.
\end{equation} 
\[
\begin{aligned}	
	[v]_{q, \ell, (\alpha, \beta)} &= \sup_{\alpha < t < \beta} <t>^\ell \|v(\cdot, t)\|_{L_q(\mathbb R^N)}, \quad [v]_{q, \ell, T} = [v]_{q, \ell, (0, T)},\\
	\mathcal L_1 (u)(T)
	&=[u]_{\infty, \frac{N}{q_1}, T} + [\nabla u]_{\infty, \frac{N}{q_1}+\frac12, T} + [u]_{q_1, \frac{N}{2q_1}, T} + [\nabla u]_{q_1, \frac{N}{2q_1}+\frac12, T} \\
	&\enskip + [u]_{q_2, \frac{N}{q_1}-\frac{N}{2q_2}, T} + [\nabla u]_{q_2, \frac{N}{q_1}-\frac{N}{2q_2}+\frac12, T} \\ 
	& \enskip + \sum^2_{i=1} (\|<t>^{\ell_i} \partial_t u\|_{L_p((0, T), L_{q_i}(\mathbb R^N))} + \|<t>^{\ell_i} u\|_{L_p((0, T), W^2_{q_i}(\mathbb R^N))}),\\
	\mathcal L_2 (Q)(T)
	&=\sum_{q=q_1/2, q_1, q_2} 
	\big(\|e^{\gamma t} Q\|_{L_\infty((0, T), W^1_q(\mathbb R^N))}
	+ \|e^{\gamma t} \partial_t  Q\|_{L_p((0, T), W^1_q(\mathbb R^N))}\\
	&\enskip + \|e^{\gamma t} Q\|_{L_p((0, T), W^3_q(\mathbb R^N))}\big) + \|e^{\gamma t} Q\|_{L_\infty((0, T), W^1_\infty(\mathbb R^N))}.
\end{aligned}
\]
The quantities $\mathcal L_1(u)(T)$ and $\mathcal L_2(Q)(T)$ are introduced to capture the decay estimates stated in Theorem \ref{global a>0}, together with the regularity needed to control the nonlinear terms. 
In particular, $\mathcal L_1(u)(T)$ captures the polynomial decay of the velocity and its spatial gradient, including their $L_\infty$ decay estimates, while $\mathcal L_2(Q)(T)$ describes the exponential decay of the $Q$-tensor, as in the previous theorem.
The parameters $p$, $q_1$, $q_2$, and $\delta$ determine the regularity and decay properties of the solutions. 
The exponent $p$ measures time integrability, while $q_1$ and $q_2$ describe spatial integrability. 
The exponent $q_1$ is used to obtain decay estimates through the semigroup, whereas $q_2 > N$ provides sufficient spatial regularity to control the nonlinear terms. 
The small parameter $\delta > 0$ is introduced to choose time weights that ensure the integrability of the nonlinear terms over the infinite time interval.
\begin{thm}\label{global a>0} Assume that $N\geq 3$, $a, \kappa>0$, and $0 < \gamma < a/2$.
Let $0 < T < \infty$.
Let $p$, $q_1$, $q_2$, and $\delta$ satisfy
\[
	2 < q_1 < N < q_2 < \infty, \quad \frac{2}{p} + \frac{N}{q_2} < 1,
\]
and
\[
	\frac{1}{p} < \delta < \frac{N}{2q_1}.
\]
Then there exists a small number $\epsilon_0=\epsilon_0 (\kappa, a)>0$ such that 
the following assertion holds.

Let $0<\epsilon \le \epsilon_0$, and set $r=q_1/2$ in the definition of $\mathcal X(\mathbb R^N)$. 
Assume that initial data 
$(u_0, Q_0) 
\in \mathcal X(\mathbb R^N)$ satisfying
\[
	\mathcal I :=
	\sum_{q=q_1, q_2} \|u_0\|_{B^{2(1-1/p)}_{q, p}(\mathbb R^N)} +\|u_0\|_{L_{q_1/2}(\mathbb R^N)}
	 + \sum_{q=q_1/2, q_1, q_2} \|Q_0\|_{B^{3-2/p}_{q, p}(\mathbb R^N)} < \epsilon^2.
\]
Then
the problem \eqref{nonlinear0} 
admits a unique solution $(u, Q, p)$ with
\begin{align*}
	&u \in X^1_{p, q_1, T} \cap X^1_{p, q_2, T}, \quad
	Q \in X^2_{p, q_1/2, T} \cap X^2_{p, q_1, T} \cap X^2_{p, q_2, T},\\
	& p \in \bigcap_{q=q_1, q_2} L_p((0, T), \widehat H^1_q(\mathbb R^N))
\end{align*}
satisfying the estimates
\begin{align*}
	&\mathcal L_1 (u)(T) + \mathcal L_2 (Q)(T)\le \epsilon, \\
	&\sum_{i = 1}^2 \|<t>^{\ell_i} \nabla p\|_{L_p((0, T), L_{q_i}(\mathbb R^N))} \le C(1+\kappa)\epsilon
\end{align*}
with some positive constant $C=C(N, p, q_1, q_2, \mu, \nu, b, c, L, \gamma)$.

\end{thm}
\begin{remark}
\thetag1~
The main difference between Theorems \ref{global} and \ref{global a>0} lies in the range of the time exponent $p$. Theorem \ref{global} deals with $1<p\le 2$, whereas Theorem \ref{global a>0} treats $p>2$ under the additional condition $2/p+N/q_2<1$.
% In particular, when $a>0$, the decay estimates for the velocity retain the same decay exponents as those of the Stokes semigroup, even for $p>2$. Thus, extending the range of $p$ does not lead to a loss in the decay exponents.
\\
\thetag2~
We choose the exponents $q_1$ and $q_2$ independently, unlike the choice in \cite{SS}, in order to include the three-dimensional case. 
More precisely, in \cite{SS}, the exponents are assumed to satisfy
\[
\frac{1}{q_1} = \frac{1}{q_2} + \frac{1}{N},
\quad N < q_2\le 2N.
\]
When $N=3$, the condition $3 < q_2 \le 6$ yields
\[
\frac32 < q_1 \le 2.
\]
On the other hand, in our argument,  $q_1 > 2$ is required in order to apply the $L_p$-$L_q$ estimate for the Stokes semigroup with $q = q_1/2 > 1$. 
Therefore, we choose $q_1$ and $q_2$ independently.
\\
\thetag3~
This argument yields $q$-dependent decay rates for $u$, but requires the additional condition
\[
	\frac{2}{p}+\frac{N}{q_2}<1,
\]
which restricts the admissible range of $(p, q_2)$:
\[
	p>2, \quad q_2>\frac{Np}{p-2}.
\]
%Since $Q$ decays exponentially when $a>0$, the argument used for the case $a=0$ can also be applied to the case $a>0$, and in this case the decay estimate for $u$ is obtained without the $1/2$-loss in the decay rate. Then this argument yields $q$-dependent decay rates for $u$, but requires the additional condition
%\eqref{restrict}, which restricts the admissible range of $(p, q_2)$. 
\thetag4~
The condition
$
    \delta < N/(2q_1)
$
ensures that $\ell_i>0$ for $i=1, 2$.
Since
\[
	\frac{2}{p} < 1-\frac{N}{q_2} < 1 < \frac{N}{q_1},
\]
the interval
$
    1/p < \delta < N/(2q_1)
$
is nonempty.

\end{remark}

To state the global well-posedness when $a=0$, we define
the space for initial data
\begin{align*}
	\mathcal X_0(\mathbb R^N) &= \Big{\{}(u, Q) \mid u \in \bigcap_{q=q_1, q_2} \left(B^{2(1-1/p)}_{q, p}(\mathbb R^N)^N \cap J_q(\mathbb R^N)\right) \cap L_{q_1/2}(\mathbb R^N)^N,\\
	& Q \in \bigcap_{q=q_1, q_2} B^{3-2/p}_{q, p}(\mathbb R^N; S_0) \cap L_{q_1/2}(\mathbb R^N)^{N^2} \Big{\}}.
\end{align*}
Furthermore, we define the decay rates and the norms as follows:
$\widetilde \ell_1 = \ell_1 - \frac12$, $\widetilde \ell_2 = \ell_2 - \frac12$, where $\ell_1$ and $\ell_2$ are defined in \eqref{def:l}, and
\begin{align*}
	\mathcal M_1(u)(T) &= [u]_{\infty, \frac{N}{q_1}-\frac12, T} + [\nabla u]_{\infty, \frac{N}{q_1}, T} + [u]_{q_1, \frac{N}{2q_1} - \frac12, T} + [\nabla u]_{q_1, \frac{N}{2q_1}, T} \\
	& \enskip+ [u]_{q_2, \frac{N}{q_1}-\frac{N}{2q_2} - \frac12, T} + [\nabla u]_{q_2, \frac{N}{q_1}-\frac{N}{2q_2}, T} \\
	& \enskip + \sum^2_{i=1} (\|<t>^{\widetilde \ell_i} \partial_t u\|_{L_p((0, T), L_{q_i}(\mathbb R^N))} + \|<t>^{\widetilde \ell_i} u\|_{L_p((0, T), W^2_{q_i}(\mathbb R^N))})\\
	\mathcal M_2(Q)(T) &= [Q]_{\infty, \frac{N}{q_1}, T} + [\nabla Q]_{\infty, \frac{N}{q_1}+ \frac12, T} + [Q]_{q_1, \frac{N}{2q_1}, T} + [\nabla Q]_{q_1, \frac{N}{2q_1} + \frac12, T}\\
	&\enskip + [Q]_{q_2, \frac{N}{q_1}-\frac{N}{2q_2}, T} + [\nabla Q]_{q_2, \frac{N}{q_1}-\frac{N}{2q_2}+\frac12, T}\\
	&\enskip + \sum^2_{i=1} (\|<t>^{\ell_i} \partial_t Q\|_{L_p((0, T), W^1_{q_i}(\mathbb R^N))} + \|<t>^{\ell_i} Q\|_{L_p((0, T), W^3_{q_i}(\mathbb R^N))}).
\end{align*}
As in the previous theorem, the quantities $\mathcal M_1(u)(T)$ and $\mathcal M_2(Q)(T)$ measure the decay and regularity of the solutions. 
However, when $a=0$, both $u$ and $Q$ exhibit polynomial decay, and the decay exponents obtained for $u$ and $\nabla u$ are reduced by $1/2$ compared with those of the Stokes semigroup. This loss in the decay estimates is due to the active term $-\kappa\operatorname{Div}Q$.
\begin{thm}\label{global a=0} Set $a=0$.
Assume that $N \ge 3$ and $\kappa>0$.
Let $0 < T < \infty$.
Let $p$, $q_1$, $q_2$, and $\delta$ satisfy
\[
	2 < q_1 < N < q_2 < \infty, \quad \frac{2}{p} + \frac{N}{q_2} < 1, \quad 1 + \frac{2}{p} < \frac{N}{q_1}
\]
and
\[
	\frac{1}{p} < \delta < \frac{N}{2q_1} - \frac12.
\]
Then there exists a small number $\epsilon_0=\epsilon_0 (\kappa)>0$ such that 
the following assertion holds.

Let $0 < \epsilon \le \epsilon_0$, and assume that initial data 
$(u_0, Q_0) 
\in \mathcal X_0(\mathbb R^N)$ with
\[
	\mathcal I
	:= \|(u_0, Q_0)\|_{L_{q_1/2}(\mathbb R^N)} + \sum_{q=q_1, q_2} (\|u_0\|_{B^{2(1-1/p)}_{q, p}}
	+ \|Q_0\|_{B^{3-2/p}_{q, p}})< \epsilon^2.
\]
Then the problem \eqref{nonlinear0} with $a=0$
admits a unique solution $(u, Q)$ with
\[
	u \in X^1_{p, q_1, T} \cap X^1_{p, q_2, T}, \quad 	Q \in X^2_{p, q_1, T} \cap X^2_{p, q_2, T}, \quad p \in \bigcap_{q=q_1, q_2} L_p((0, T), \widehat H^1_q(\mathbb R^N))
\]
satisfying the estimates
\begin{align*}
	&\mathcal M_1 (u)(T) + \mathcal M_2(Q)(T) \le \epsilon,\\
	&\sum_{i = 1, 2} \|<t>^{\widetilde \ell_i} \nabla p\|_{L_p((0, T), L_{q_i}(\mathbb R^N))} \le C(1+\kappa)\epsilon
\end{align*}
with some positive constant $C=C(N, p, q_1, q_2, \mu, \nu, b, c, L)$.

\end{thm}

\begin{remark}
\thetag1~
The proof also applies to the passive case $a=\kappa= 0$, in which no loss in the decay rate of $u$ occurs; see Section \ref{sec:strategy}.\\
%\thetag2~
%We note that no loss in the decay rate occurs for $a>0$ even when $p>2$, although the decay estimates are derived directly from the Duhamel formula (e.g., \cite{P}), as we see in Theorem \ref{global a>0}. 
%Thus, the loss of one-half power arising in the case $a=0$ cannot be attributed merely to the choice $p>2$ or to the use of the Duhamel's approach. 
%Rather, it is associated with the lack of exponential decay of $Q$ and the resulting slower decay of the active coupling term. This interpretation is further supported by the passive case $a=\kappa=0$, in which no loss occurs.
%\\
\thetag2~
The additional restriction on $\delta$ 
\[
	\delta < \frac{1}{p} + \frac{N}{q_1} - 1
\]
arises from the lack of exponential decay of $Q$ when $a=0$. 
In contrast to the case $a>0$, where the exponential decay of $Q$ provides integrability in time, we have to rely only on its polynomial decay when $a=0$. 
Consequently, an additional condition on $\delta$ is required to ensure the integrability of the corresponding Duhamel terms.

Moreover, $\widetilde \ell_i>0$ for $i=1, 2$ requires
$\delta<N/(2q_1)-1/2$, which is the stronger restriction
since $q_1<N$.
Thus, we impose $\delta<N/(2q_1)-1/2$.
Such $\delta$ exists if and only if
$1+2/p<N/q_1$.
\end{remark}

As a consequence of Theorem \ref{global}, we prove the active-to-passive limit: as the activity parameter $\kappa$ tends to zero, the global solution of the active system \eqref{nonlinear0} converges to that of the corresponding passive system.
For each $0 < \kappa \le \kappa_0$, let $(u^\kappa, p^\kappa, Q^\kappa)$ denote the solution to system \eqref{nonlinear0} with activity parameter $\kappa$ and initial data $(u_0^\kappa, Q_0^\kappa)$. 
We denote by $(u, p, Q)$ the solution to the corresponding passive system obtained by setting $\kappa=0$, with initial data $(u_0, Q_0)$.
For initial data $(u_0, Q_0)$, we define
%\begin{equation}\label{nonlinear3}
%\left\{
%	\begin{aligned}
%		&\partial_t u^\kappa - \mu \Delta u^\kappa + \nabla p^\kappa +\kappa {\rm Div} Q^\kappa = f(u^\kappa, Q^\kappa),
%		\enskip
%		{\rm div} u^\kappa=0
%		& \quad&\text{in $\mathbb R^N \times (0, T)$}, \\
%		&\partial_t Q^\kappa -\nu \Delta Q^\kappa + aQ^\kappa
%		=G(u^\kappa, Q^\kappa) & \quad&\text{in $\mathbb R^N \times (0, T)$}, \\
%		&(u^\kappa, Q^\kappa)|_{t=0} = (u^\kappa_0, Q^\kappa_0)& \quad&\text{in $\mathbb R^N$},
%	\end{aligned}\right.
%\end{equation}
\[
	\mathcal I (u_0, Q_0) :=
		\sum_{q=q_1, q_2} \|u_0\|_{B^{2(1-1/p)}_{q, p}(\mathbb R^N)} +\|u_0\|_{L_{q_1/2}(\mathbb R^N)}
	 + \sum_{q=q_1/2, q_1, q_2} \|Q_0\|_{B^{3-2/p}_{q, p}(\mathbb R^N)}.
\]

\begin{thm}\label{thm:lim}
Let $\kappa_0, a > 0$, and assume that $p$, $q_1$, $q_2$, and $\beta$ satisfy the same conditions as in Theorem \ref{global}.
Then there exists a constant $\epsilon_1 = \epsilon_1(\kappa_0, a)>0$ such that the following assertion holds.
Let $0 < \epsilon \le \epsilon_1$, and assume that initial data $(u_0^\kappa, Q_0^\kappa)$, $0 < \kappa \le \kappa_0$, and $(u_0, Q_0)$ satisfy
\[
	\sup_{0 < \kappa \le \kappa_0} \mathcal I (u_0^\kappa, Q_0^\kappa) \le \epsilon^2, \quad \mathcal I (u_0, Q_0) \le \epsilon^2
\]
and
\begin{equation}\label{converge initial}
%	(u_0^\kappa, Q_0^\kappa) \to (u_0, Q_0) \enskip \text{strongly in}\enskip \mathcal X(\mathbb R^N)
	\mathcal I (u_0^\kappa - u_0, Q_0^\kappa - Q_0) \to 0 
\end{equation}
as $\kappa \to 0$.
Then for any $0 < \kappa \le \kappa_0$, \eqref{nonlinear0} and the corresponding passive system \eqref{nonlinear0} with $\kappa = 0$ admit unique global solutions $(u^\kappa, Q^\kappa, p^\kappa)$ and $(u, Q, p)$, respectively.
In addition,
\begin{align*}
	&\mathcal N_1(u^\kappa - u)(\infty) + \mathcal N_2(Q^\kappa - Q)(\infty) \to 0,\\
	&\sum_{q=q_1, q_2} \|<t>^{\beta} \nabla (p^\kappa - p)\|_{L_p(\mathbb R_+, L_q(\mathbb R^N))} \to 0
\end{align*}
as $\kappa \to 0$,
where $\mathcal N_1(u)(\infty)$ and $\mathcal N_2(Q)(\infty)$ are the norms defined in \eqref{N} with $T=\infty$.
\end{thm}
\begin{remark}
\thetag1~
These convergence results illustrate that the convergence of the active solutions to the corresponding passive solutions as $\kappa\to0$, in time-weighted norms. 
More precisely, the velocity converges in polynomially weighted norms, while the $Q$-tensor converges in exponentially weighted norms. 
The convergence also holds for their time and spatial derivatives in the corresponding norms, as well as for the pressure gradients in polynomially weighted $L_p$-$L_q$ spaces.
Physically, these convergence results indicate that the effects of activity on the fluid motion and orientational order vanish as $\kappa \to 0$.\\
\thetag2~
In the same manner as in Theorem \ref{thm:lim}, the active-to-passive limit can also be obtained under the same assumptions as in Theorem \ref{global a>0}.
In addition, the zero-activity limit can also be obtained in the case $a=0$. 
When $a=0$, the decay rate of $Q$ is the same for $\kappa = 0$ and $\kappa > 0$, whereas the decay rate of $u$ for $\kappa > 0$ is slower by one-half power than that for $\kappa = 0$. Therefore, we consider the convergence in the time-weighted norms corresponding to the slower decay rate. 
More precisely, under the same assumptions as in Theorem \ref{global a=0}, we have
\[
	\mathcal M_1(u^\kappa - u)(\infty) + \mathcal M_2(Q^\kappa - Q)(\infty) \to 0
\]
as $\kappa \to 0$.
\end{remark}

\subsection{Proof strategy and the effect of activity}\label{sec:strategy}
We now outline the proof strategies for Theorems \ref{global}, \ref{global a>0}, and \ref{global a=0}, and discuss the effect of the active coupling on the large-time behavior of solutions.
For Theorem \ref{global} with $a>0$ and $1<p\le 2$, we explain our proof strategy by writing the equation symbolically as
\[
	\partial_t u-\mathcal Au=f, \quad u|_{t=0}=u_0,
\]
where $\mathcal A$ is a closed linear operator with domain $D(\mathcal A)$ and $f$ denotes the corresponding nonlinear term. 
We decompose the solution as $u = u_1 + u_2$, where $u_1$ solves the time-shifted equation
\[
	\partial_t u_1 + u_1 - \mathcal Au_1 = f, \quad u_1|_{t=0}=0,
\]
and $u_2$ solves the compensation equation
\[
	\partial_t u_2 - \mathcal Au_2 = u_1, \quad u_2|_{t=0}=u_0.
\]
First, we apply maximal $L_p$-$L_q$ regularity to the time-shifted equation. To estimate $u_2$, we use the Duhamel formula
\[
	u_2(t) = e^{\mathcal At}u_0 + \int_0^t e^{\mathcal A(t-s)} u_1(s)\,ds.
\]
{We split the time integral into the regions $t-s > 1$ and $0 < t-s < 1$, since different semigroup estimates are suitable for these two regions. 
For $t-s > 1$, we use the $L_r$-$L_q$ decay estimates of the analytic semigroup $\{e^{t \mathcal A}\}_{t \ge 0}$ to obtain the desired time decay. 
For $0 < t-s < 1$, we instead use the domain estimate 
\[
	\|e^{\mathcal A(t-s)}u_1(s)\|_{D(\mathcal A)} \leq C\|u_1(s)\|_{D(\mathcal A)}.
\]
to avoid singularity when $s=t$.
To apply the domain estimate, the key observation is that $u_1(s) \in D(\mathcal A)$ for $s>0$, as a consequence of maximal regularity. 

On the other hand, for Theorem \ref{global a>0} with $a>0$ and $p > 2$, and Theorem \ref{global a=0} with $a=0$, we directly estimate the standard Duhamel formula using the decay properties of the associated semigroups.
Then we use these decay estimates to establish the weighted maximal regularity estimates.
%The essential difference between these two cases lies in the decay of $Q$: when $a>0$, $Q$ decays exponentially, whereas for $a=0$ only polynomial decay is available. 
%This difference results in a loss of one-half power in the decay rate of $u$ in the latter case.

The effect of activity on the decay rate of the velocity becomes particularly apparent when $a=0$. 
When $a>0$, the exponential decay of $Q$ allows us to control the active coupling term $-\kappa {\rm Div} Q$ without any loss in the decay rate of $u$. 
More precisely, for $1 < p \le 2$, we exploit this exponential decay to derive weighted estimates for the time-shift equation for $u$, 
whereas for $p>2$, the decay of $u$ is obtained directly from the Duhamel formula.

In contrast, when $a=0$, no polynomial decay rate is available for $Q$ in $L_{q_1/2}(\mathbb R^N)$, and we only have a uniform bounded in time in this space. 
As a result, the direct estimate of the active coupling term in the Duhamel formula leads to a loss of one-half power in the decay rate of $u$ and $\nabla u$ compared with those of the Stokes semigroup; see Section \ref{sec:low u} for details. 
In the passive case $a = \kappa = 0$, the global existence argument remains applicable, but this loss in the decay rate of $u$ does not occur. 
This comparison indicates that the loss observed for $a=0$ and $\kappa>0$ reflects the effect of the active coupling term $-\kappa {\rm Div} Q$. 
As discussed in Remark \ref{rem loss}, this loss can also be explained by the low-frequency behavior of the linear coupled system.

The remainder of this paper is organized as follows. 
In Section 2, we establish the linear estimates needed for our analysis. 
In Sections 3 and 4, we prove global well-posedness for $a > 0$ in the cases $1 < p \le 2$ and $p > 2$, respectively. 
In Section 5, we establish global well-posedness for $a = 0$ when $p > 2$. 
Finally, in Section 6, we investigate the zero-activity limit as $\kappa \to 0$.

\section{Linear estimates}
In this section, we establish the exponentially weighted maximal $L_p$-$L_q$ regularity estimates and the semigroup estimates used in the subsequent sections.
We first consider the time-shifted heat and Stokes equations:
\begin{equation}\label{shifted heat}
\left\{
	\begin{aligned}
		&\partial_t u - \nu \Delta u + au
		=f & \quad&\text{in $\mathbb R^N \times (0, T)$}, \\
		&u|_{t=0} = u_0& \quad&\text{in $\mathbb R^N$},
	\end{aligned}\right.
\end{equation}
and
\begin{equation}\label{shifted Stokes}
\left\{
	\begin{aligned}
		&\partial_t u - \mu \Delta u + au + \nabla p
		=f, \quad {\rm div} u = 0& \quad&\text{in $\mathbb R^N \times (0, T)$}, \\
		&u|_{t=0} = u_0& \quad&\text{in $\mathbb R^N$},
	\end{aligned}\right.
\end{equation}
respectively, where $a>0$.
Theorem \ref{thm:mr heat full} provides maximal $L_p$-$L_q$ regularity for \eqref{shifted heat}, which will be applied to the $Q$-tensor equation. 
Theorem \ref{thm:mr Stokes full} gives the corresponding result for \eqref{shifted Stokes}, which governs the velocity. 
Note that the choice of the underlying spaces in the two theorems are different: $W_q^1(\mathbb R^N)$ for the shifted heat equation and $J_q(\mathbb R^N)$ for the shifted Stokes equation.
Particular attention is paid to the dependence of the constants in the maximal regularity estimates on $a$.

\begin{thm}\label{thm:mr heat full}
Let $a>0$.
Let $0 < T < \infty$.
Let $1<p, q<\infty$ and $\nu>0$. Let $0 \le \gamma < a/2$.
Then %the following assertion hold.
%\begin{enumerate}
%\item\label{mr:shift heat1}
%For any 
%$e^{\gamma t} f \in L_p((0, T), L_q(\mathbb R^N)^N)$,
%\eqref{shifted heat} admits a unique solution
%\[
%	e^{\gamma t} u \in W^1_p((0, T), L_q(\mathbb R^N)^N) \cap L_p((0, T), W^2_q(\mathbb R^N)^N)
%\]
%possessing the estimate 
%\[
%	\begin{aligned}
%		&\|e^{\gamma t} \partial_t u\|_{L_p((0, T), L_q(\mathbb R^N))}
%		+
%		\|e^{\gamma t} u\|_{L_p((0, T), W^2_q(\mathbb R^N))}\\
%		&\le
%		C \max\{1, a^{-1/2}, a^{-1}\}
%		\|e^{\gamma t}f\|_{L_p((0, T), L_q(\mathbb R^N))},
%	\end{aligned}
%\]
%where $C$ is a constant depending on $N$, $p$, $q$, and $\eta$.
%\item\label{mr:shift heat2}
for any $u_0 \in B^{3-2/p}_{q, p}(\mathbb R^N)$,
$e^{\gamma t} f \in L_p((0, T), W^1_q(\mathbb R^N)^{N^2})$,
\eqref{shifted heat} admits a unique solution
\[
	e^{\gamma t} u \in W^1_p((0, T), W^1_q(\mathbb R^N)^{N^2}) \cap L_p((0, T), W^3_q(\mathbb R^N)^{N^2})
\]
possessing the estimate 
\[
	\begin{aligned}
		&\|e^{\gamma t} \partial_t u\|_{L_p((0, T), W^1_q(\mathbb R^N))}
		+
		\|e^{\gamma t} u\|_{L_p((0, T), W^3_q(\mathbb R^N))}\\
		&\le
		C M_a
		(\|u_0\|_{B^{3-2/p}_{q, p}(\mathbb R^N)} + \|e^{\gamma t}f\|_{L_p((0, T), W^1_q(\mathbb R^N))}),
	\end{aligned}
\]
where we have set $M_a = 1+a+a^{-1}$ and
$C$ is a constant depending on $N$, $p$, $q$, and $\nu$.

%\end{enumerate}
\end{thm}

\begin{thm}\label{thm:mr Stokes full}
Let $a>0$.
Let $0 < T < \infty$.
Let $1<p, q<\infty$ and $\mu>0$. Let $0 \le \gamma < a/2$.
Then for any $u_0 \in B^{2(1-1/p)}_{q, p}(\mathbb R^N) \cap J_q(\mathbb R^N)$,
$e^{\gamma t} f \in L_p((0, T), L_q(\mathbb R^N)^N)$,
\eqref{shifted Stokes} admits a unique solution
\begin{align*}
	e^{\gamma t} u &\in W^1_p((0, T), J_q(\mathbb R^N)) \cap L_p((0, T), W^2_q(\mathbb R^N)^N \cap J_q(\mathbb R^N)),\\
	e^{\gamma t} p &\in L_p((0, T), \widehat H^1_q(\mathbb R^N)), 
\end{align*}
with the pressure $p$ being unique up to an additive function of time,
%unique up to an additive constant on $p$,
possessing the estimate 
\begin{equation}\label{est:mr Stokes}
	\begin{aligned}
		&\|e^{\gamma t} \partial_t u\|_{L_p((0, T), L_q(\mathbb R^N))}
		+
		\|e^{\gamma t} u\|_{L_p((0, T), W^2_q(\mathbb R^N))} + \|e^{\gamma t} \nabla p\|_{L_p((0, T), L_q(\mathbb R^N))}\\
		&\le
		C M_a
		(\|u_0\|_{B^{2(1-1/p)}_{q, p}(\mathbb R^N)} + \|e^{\gamma t}f\|_{L_p((0, T), L_q(\mathbb R^N))}),
	\end{aligned}
\end{equation}
where %we have set $M_a = \max\{a^{-1/2}, a^{-1}, (1+a)^2, (1+a)^2 a^{-1/p}, (1+a)^2 a^{-1/(2p)}\}$ and
$C$ is a constant depending on $N$, $p$, $q$, and $\mu$.
\end{thm}

\subsection{Definitions of maximal regularity and $\mathcal R$-boundedness}
To establish Theorems \ref{thm:mr heat full} and \ref{thm:mr Stokes full}, we first consider the inhomogeneous problem with zero initial data by means of maximal regularity and then the homogeneous problem with nonzero initial data by means of semigroup theory. 
We recall the definitions of maximal regularity.

\begin{dfn}\label{def:mr}
Let $X$ be a Banach space, 
$\mathcal A$ be a closed operator with dense domain $D(\mathcal A)$, and $1<p<\infty$. 
We say that 
$\mathcal A$ has maximal regularity if for any $f \in L_p((0, T), X)$, the Cauchy problem
\[
\partial_t u -\mathcal Au =f, \enskip u|_{t=0}=0
\]
has a unique solution 
\[
	u \in W^1_p((0, T), X) \cap L_p((0, T), D(\mathcal A))
\]
satisfying
\[
\|\partial_t u\|_{L_p((0, T), X)} + \|\mathcal A u\|_{L_p((0, T), X)} \le C\|f\|_{L_p((0, T), X)},
\]
where a positive constant $C$ is independent of $f$.
\end{dfn}

%Maximal regularity allows us to control the time derivative and the highest-order spatial derivatives of the solution in terms of the forcing term. 
%These estimates are essential for controlling the nonlinear terms and constructing solutions by a fixed-point argument.
One of the methods to obtain maximal regularity is to establish the $\mathcal R$-boundedness of the solution operator families for the resolvent problem corresponding to \eqref{shifted heat} and \eqref{shifted Stokes}, 
and then apply the Weis operator-valued Fourier multiplier theorem.
Here, we introduce the definition and properties of $\mathcal R$-boundedness, and the Weis operator-valued Fourier multiplier theorem.
\begin{dfn}\label{def:R-bound}
Let $X$ and $Y$ be Banach spaces.
A family of operators $\mathcal T \subset \mathcal L(X,Y)$ is called $\mathcal R$-bounded 
on $\mathcal L(X,Y)$, if there exist constants $C > 0$ and $p \in [1,\infty)$ 
such that for any $n \in \mathbb N$, $\{T_{j}\}_{j=1}^{n} \subset \mathcal T$,
$\{f_{j}\}_{j=1}^{n} \subset X$, and sequences $\{r_{j}\}_{j=1}^{n}$
 of independent, symmetric, $\{-1,1\}$-valued random variables on $[0,1]$, 
we have  the inequality:
\[
	\left( \int^1_0 \|\sum_{j=1}^n r_j(u)T_j f_j\|_Y^p \,du \right)^{1/p} 
	\le C \left( \int^1_0 \|\sum_{j=1}^n r_j(u)f_j\|_X^p\,du \right)^{1/p}.
\]
The smallest such $C$ is called $\mathcal R$-bound of $\mathcal T$, 
which is denoted by $\mathcal R_{\mathcal L(X,Y)}(\mathcal T)$.
\end{dfn}

We note that the $\mathcal R$-boundedness implies the uniform boundedness of the operator family $\mathcal T$.
%In fact, choosing $n=1$ in Definition \ref{def:R-bound}, we observe that there exists a constant $C$ such that $\|T f\|_Y \le C \|f\|_X$ holds for any $T \in \mathcal T$ and $f \in X$.
In what follows, we use the fundamental properties of $\mathcal R$-bounded operator families concerning sums, products, and multiplication by bounded scalar functions (cf. \cite[Proposition 3.4, Remark 3.2]{DHP}).

%\begin{lem}\label{property}
%\begin{enumerate}
%\item %\label{lem:Rbound2}
%Let $X$, $Y$ and $Z$ be Banach spaces and 
%let $\mathcal T$ and $\mathcal S$ be $\mathcal R$-bounded families
% in $\mathcal L(X, Y)$ and $\mathcal L(Y, Z)$, respectively. 
%Then $\mathcal S \mathcal T=\{ST \mid T\in \mathcal T, S \in \mathcal S\}$ is also 
%an $\mathcal R$-bounded family 
%in $\mathcal L(X, Z)$ and 
%\[
%\mathcal R_{\mathcal L(X, Z)}(\mathcal S \mathcal T) \le \mathcal R_{\mathcal L(X, Y)}(\mathcal T)\mathcal R_{\mathcal L(Y, Z)}(\mathcal S). 
%\]
%\item %\label{lem:Rbound3}
%Let $1 < q < \infty$ and let $D$ be domain in $\mathbb R^N$. 
%Let $m(\lambda)$ be a bounded function 
%defined on a subset $\Lambda$ 
%in a complex plane $\mathbb C$, and let $M_m(\lambda)$ 
%be a multiplication operator with 
%$m(\lambda)$ defined by $M_m(\lambda)f=m(\lambda)f$ 
%for any $f\in L_q(D)$. 
%Then
%\[
%	\mathcal R_{\mathcal L(L_q(D))}(\{M_m(\lambda) \mid \lambda \in \Lambda\}) \le 
%	K_q^2 \sup_{\lambda \in \Lambda} |m(\lambda)|,
%\]
%where $K_q$ is a positive constant appearing in Khintchine's inequality.
%\end{enumerate}
%\end{lem}

Let $\mathcal D(\mathbb R, X)$ be the set of all $X$ 
valued $C^{\infty}$ functions having compact support.
Let $\mathcal S(\mathbb R^N, X)$ be the Schwartz class
of $X$-valued functions on $\mathbb R^N$,
while $\mathcal S'(\mathbb R^N, X)$ be the space of $X$-valued tempered distributions.
Given $M \in L_{1,\rm{loc}}(\mathbb R \backslash \{0\}, \mathcal L(X, Y))$, 
we define the operator $T_{M} : \mathcal F^{-1} \mathcal D(\mathbb R,X)\rightarrow \mathcal S'(\mathbb R,Y)$ 
by
\begin{align}\label{eqTM}
	T_M \phi=\mathcal F^{-1}[M\mathcal F[\phi]],\quad (\mathcal F[\phi] \in \mathcal D(\mathbb R,X)).
\end{align}
Here, $\mathcal F$ and $\mathcal F^{-1}$ denote the Fourier transform and its inverse transform, respectively.
\begin{thm}[Weis \cite{W}]\label{Weis}
Let $X$ and $Y$ be two UMD (Unconditional Martingale Difference) Banach spaces and $1 < p < \infty$. 
Let $M$ be a function in $C^{1}(\mathbb R \backslash \{0\}, \mathcal L(X,Y))$ such that 
\begin{align*}
	\mathcal R_{\mathcal L(X,Y)} (\{(\tau \partial_\tau)^{\ell} M(\tau) \mid
	 \tau \in \mathbb R \backslash \{0\}\}) \leq r < \infty
	\quad (\ell =0,1)
\end{align*}
with some constant $r$. 
Then the operator $T_{M}$ defined in \eqref{eqTM} 
is extended to a bounded linear operator from
 $L^p(\mathbb R,X)$ into $L^p(\mathbb R,Y)$. 
Moreover, denoting this extension by $T_{M}$, we have 
\begin{align*}
	\|T_{M}\|_{\mathcal L(L^p(\mathbb R,X), L^p(\mathbb R,Y))} \leq Cr
\end{align*}
for some positive constant $C$ depending on $p$, $X$ and $Y$. 
\end{thm}

\subsection{$\mathcal R$-bounded resolvent estimates for the Laplacian}
%The $\mathcal R$-boundedness of the solution operator families for the resolvent problem corresponding to the linearized equations plays a key role in establishing maximal $L_p$-$L_q$ regularity. 
In this subsection, we consider the existence of $\mathcal R$-bounded solution operators for the resolvent problem corresponds to the Laplacian.
Let $0 < \epsilon < \pi/2$ and $\lambda_0>0$. 
Set
\[
	\Sigma_{\epsilon} 
	=\{z \in \mathbb C \setminus \{0\} \mid |\arg z| < \pi - \epsilon\}, \quad
	\Sigma_{\epsilon, \lambda_0} 
	=\{z \in \Sigma_{\epsilon} \mid |z| \ge \lambda_0\}.
\]
The following lemma states the existence of $\mathcal R$-bounded solution operator families for 
\begin{equation}\label{resolvent prob heat}
	zu - \eta \Delta u = f \quad \text{in $\mathbb R^N$}.
\end{equation} 
%for two problems in $\mathbb R^N$:
%\begin{align}
%	&\lambda u - \eta \Delta u = f, \label{resolvent prob heat}\\
%	&(\lambda + a) u - \eta \Delta u = f \enskip(a>0). \nonumber
%	%&(\lambda + a) u - \mu \Delta u + \nabla p = f, \quad {\rm div} u=0.
%\end{align}
%The first resolvent problem corresponds to the Laplacian, whereas the second includes the positive parameter $a$, which shifts the spectral parameter from $\lambda$ to $\lambda+a$. 
%This shift is used to obtain estimates for the exponentially damped evolution equation.}
%First, we consider \eqref{resolvent prob heat}.
%Let $\mathcal U(z)$ be the solution operator to the resolvent problem
%given by
%\[
%	\mathcal U(\lambda) f = \mathcal F^{-1}[(z+\eta|\xi|^2)^{-1} \mathcal F[f]].
%\]
%Part (i) gives resolvent estimates for forcing terms in $L_q$, yielding solutions in $W_q^2$. 
%Part (ii) establishes the corresponding estimates one spatial derivative higher, for forcing terms in $W_q^1$ and solutions in $W_q^3$. 
%These two levels of regularity are needed for the velocity and $Q$-tensor equations, respectively.
\begin{lem}\label{thm:Rbdd}
Let $\eta>0$, $1 < q < \infty$, $0 < \epsilon < \pi/2$, and $\lambda_0>0$.
Then there exists an operator family $\mathcal U(\lambda)$
such that the following assertions hold.
%\begin{enumerate}
%\item \label{U1}  
For any $z = \zeta + i\tau \in \Sigma_{\epsilon, \lambda_0}$ and $f \in L_q(\mathbb R^N)^N$, 
\[
	\mathcal U \in {\rm Hol}(\Sigma_{\epsilon}, \mathcal L(L_q(\mathbb R^N)^N, W^2_q(\mathbb R^N)^N)),
\]
$u = \mathcal U(z)f$ is a unique solution of problem \eqref{resolvent prob heat},
and 
\begin{equation}\label{R-bdd heat1}
\begin{aligned}
	\mathcal R_{\mathcal L(L_q(\mathbb R^N))} (\{(\tau \partial_\tau)^\ell z \mathcal U(z) \mid z \in \Sigma_{\epsilon, \lambda_0}\}) &\le r,\\
	\mathcal R_{\mathcal L(L_q(\mathbb R^N), W^2_q(\mathbb R^N))} (\{(\tau \partial_\tau)^\ell \mathcal U(z) \mid z \in \Sigma_{\epsilon, \lambda_0}\}) &\le r \max\{1, \lambda_0^{-1/2}, \lambda_0^{-1}\}
\end{aligned}
\end{equation}
for $\ell = 0, 1$, where
%$\mathcal S_\lambda u = (\lambda, \lambda^{1/2} \nabla, \nabla^2) u$ and
$r=r(N, q, \epsilon, \eta)$ is a constant independent of $z$ and $\lambda_0$.
%\item \label{U2}
%For any $z = \zeta + i\tau \in \Sigma_{\epsilon, \lambda_0}$ and $f \in W^1_q(\mathbb R^N)^{N^2}$, 
%\[
%	\mathcal U(z) \in {\rm Hol}(\Sigma_{\epsilon, \lambda_0}, \mathcal L(W^1_q(\mathbb R^N)^{N^2}, W^3_q(\mathbb R^N)^{N^2})),
%\]
%$u = \mathcal U(z)f$ is a unique solution of problem \eqref{resolvent prob heat},
%and 
%\begin{equation}\label{R-bdd heat2}
%\begin{aligned}
%%	\mathcal R_{\mathcal L(W^1_q(\mathbb R^N))} (\{(\tau \partial_\tau)^\ell \lambda \mathcal U(\lambda) \mid \lambda \in \Sigma_{\epsilon}\}) &\le r,\\
%	\mathcal R_{\mathcal L(W^1_q(\mathbb R^N))} (\{(\tau \partial_\tau)^\ell \mathcal S_\lambda \mathcal U(\lambda) \mid \lambda \in \Sigma_\epsilon\}) &\le r,\\
%	\mathcal R_{\mathcal L(W^1_q(\mathbb R^N), W^3_q(\mathbb R^N))} (\{(\tau \partial_\tau)^\ell \mathcal U(\lambda) \mid \lambda \in \Sigma_{\epsilon, \lambda_0}\}) &\le r \max\{1, \lambda_0^{-1/2}, \lambda_0^{-1}\}
%\end{aligned}
%\end{equation}
%for $\ell = 0, 1$, where
%$r=r(N, q, \epsilon, \eta)$ is a constant independent of $\lambda$ and $\lambda_0$.
%\end{enumerate}
\end{lem}
\begin{proof}
The solution formula for \eqref{resolvent prob heat} is given by the Fourier transform as follows:
\begin{equation}\label{sol form heat}
	u=\mathcal F^{-1}[(z + \eta |\xi|^2)^{-1}\mathcal F[f]].
\end{equation}
In terms of \eqref{sol form heat}, we set
\[
	\mathcal U(z)f = \mathcal F^{-1}[(z + \eta |\xi|^2)^{-1}\mathcal F[f]].
\]
Now, we prove this operator $\mathcal U(z)$ satisfies \eqref{R-bdd heat1} for $\ell=0$.
By the estimates for the multiplier in the proof of Lemma 3.5.3 in \cite{S}, for any $\alpha \in \mathbb N_0^N$ and $(\xi, z) \in (\mathbb R^N \setminus\{0\}) \times \Sigma_{\epsilon, \lambda_0}$ there exists a positive constant $C_\alpha$ such that
\[
	\left| D^\alpha_\xi \frac{z^{j/2} \xi^\beta}{z + \eta|\xi|^2}\right| \le C_\alpha |\xi|^{-|\alpha|} \lambda_0^{-k/2}
\]
for any $j, k \in \mathbb N_0$ and $\beta \in \mathbb N^N_0$ with $j + k + |\beta| = 2$.
Applying Theorem 3.3, proved in \cite{ES}, we obtain \eqref{R-bdd heat1} for $\ell=0$.
Next, we prove the uniqueness of the solution.
Assume that $u \in W^2_q(\mathbb R^N)^N$ satisfies 
\[
	z u - \eta \Delta u = 0
\]
for $z \in \Sigma_{\epsilon}$.
For any $g \in L_{q'}(\mathbb R^N)^N$, there exists $v = \mathcal U(\bar z) g$ such that $(\bar z - \eta \Delta)v = g$,
where $q'=q/(q-1)$ and $\bar z$ is the complex conjugate of $z$.
Then it holds that
\[
	(u, g) = (u, (\bar z - \eta \Delta)v) = ((z - \eta \Delta)u, v) = 0
\]
for arbitrary $g \in L_{q'}(\mathbb R^N)^N$, which implies that $u=0$.
Thus, $z - \eta \Delta$ is an isomorphism from $W^2_q(\mathbb R^N)^N$ onto $L_q(\mathbb R^N)^N$ for any $z \in \Sigma_\epsilon$.
Hence, 
$\mathcal U(z) = (z - \eta \Delta)^{-1}$ is the resolvent operator of $\eta \Delta$, and therefore $\mathcal U$ is holomorphic on $\Sigma_\epsilon$.

Furthermore, noting that
\[
	(\tau \partial_\tau) \nabla^j \mathcal U(z) = -i \frac{\tau}{z} \nabla^j \mathcal U(z)(z \mathcal U(z))
\]
for $j=0, 1, 2$, and
\[
	(\tau \partial_\tau)(z\mathcal U(z)) = i \frac{\tau}{z}\left(z \mathcal U(z) - (z\mathcal U(z))^2\right),
\]
we obtain \eqref{R-bdd heat1} for $\ell=1$ by the fact that $|\tau / z| \le 1$.
This completes the proof of Lemma \ref{thm:Rbdd}.

\end{proof}
Since spatial derivatives commute with $\mathcal U(z)$, the corresponding estimates also hold for forcing terms in $W_q^1$ and solutions in $W_q^3$.
This result is needed for the $Q$-tensor equation.

\subsection{Proof of Theorem \ref{thm:mr heat full}}
Let $\eta>0$. We consider
the shifted heat equation:
\begin{equation}\label{shifted heat full}
\left\{
	\begin{aligned}
		&\partial_t u - \eta \Delta u + au
		=f & \quad&\text{in $\mathbb R^N \times (0, T)$}, \\
		&u|_{t=0} = u_0& \quad&\text{in $\mathbb R^N$}
	\end{aligned}\right.
\end{equation}
for $a>0$.
We decompose $u = u_1 + u_2$,
where $u_1$ and $u_2$ satisfy
\begin{equation}\label{shifted heat for mr}
	\partial_t u_1 - \eta \Delta u_1 + au_1 = f, \quad u_1|_{t=0} = 0,
\end{equation}
and 
\begin{equation}\label{shifted heat for semi}
	\partial_t u_2 - \eta \Delta u_2 + au_2 = 0, \quad u_2|_{t=0} = u_0,
\end{equation}
respectively.

\subsubsection{The inhomogeneous problem with zero initial data}

%\begin{thm}\label{thm:mr heat}
%Let $1<p, q<\infty$. Let $0 \le \gamma < a/2$.
%Then the following assertions hold.
%\begin{enumerate}
%\item\label{mr:shift heat1}
%For any 
%$e^{\gamma t} f \in L_p((0, T), L_q(\mathbb R^N)^N)$,
%\eqref{shifted heat for mr} admits a solution
%\[
%	e^{\gamma t} u \in W^1_p((0, T), L_q(\mathbb R^N)^N) \cap L_p((0, T), W^2_q(\mathbb R^N)^N)
%\]
%possessing the estimate 
%\[
%	\begin{aligned}
%		&\|e^{\gamma t} \partial_t u\|_{L_p((0, T), L_q(\mathbb R^N))}
%		+
%		\|e^{\gamma t} u\|_{L_p((0, T), W^2_q(\mathbb R^N))}\\
%		&\le
%		C \max\{1, a^{-1/2}, a^{-1}\}
%		\|e^{\gamma t}f\|_{L_p((0, T), L_q(\mathbb R^N))},
%	\end{aligned}
%\]
%where $C$ is a constant depending on $N$, $p$, $q$, and $\eta$.
%\item\label{mr:shift heat2}
%For any 
%$e^{\gamma t} f \in L_p((0, T), W^1_q(\mathbb R^N)^{N^2})$,
%\eqref{shifted heat for mr} admits a solution
%\[
%	e^{\gamma t} u \in W^1_p((0, T), W^1_q(\mathbb R^N)^{N^2}) \cap L_p((0, T), W^3_q(\mathbb R^N)^{N^2})
%\]
%possessing the estimate 
%\[
%	\begin{aligned}
%		&\|e^{\gamma t} \partial_t u\|_{L_p((0, T), W^1_q(\mathbb R^N))}
%		+
%		\|e^{\gamma t} u\|_{L_p((0, T), W^3_q(\mathbb R^N))}\\
%		&\le
%		C \max\{1, a^{-1/2}, a^{-1}\}
%		\|e^{\gamma t}f\|_{L_p((0, T), W^1_q(\mathbb R^N))},
%	\end{aligned}
%\]
%where $C$ is a constant depending on $N$, $p$, $q$, and $\eta$.
%
%\end{enumerate}
%\end{thm}
%
%\begin{proof}
Let us consider \eqref{shifted heat for mr}.
Fix $0< \epsilon < \pi/2$ and choose $\lambda_0=a/2$ in Lemma \ref{thm:Rbdd}.
To apply the Laplace transform to \eqref{shifted heat for mr}, we define 
$f_0$ as the zero extension of $f$ to $\mathbb R$.
Then we consider  
\begin{equation}\label{shifted eq}
	\partial_t u_1 - \eta \Delta u_1 + a u_1 = f_0 \quad \text{in $\mathbb R^N \times \mathbb R$}.
\end{equation}
For $\lambda = -\gamma + i\tau$ with $0 \le \gamma < a/2$, formally applying the Laplace transform to \eqref{shifted eq},
\[
	(\lambda + a) \mathcal L[u_1] - \eta \Delta \mathcal L[u_1] = \mathcal L[f_0].
\]
Since $\lambda+a \in \Sigma_{\epsilon, \lambda_0}$, we define $u_1$ by
\begin{align*}
	u_1(t) &= \mathcal L^{-1}[\mathcal U(\lambda+a) \mathcal L [f_0](\lambda)](t)\\
	&= e^{-\gamma t} \mathcal F^{-1}[\mathcal U(\lambda+a) \mathcal F[e^{\gamma t}f_0]](t).
\end{align*}
Furthermore, %since 
%\[
%	\mathcal L[\partial_t u] = \lambda \mathcal L[u] = \lambda \mathcal U(\widetilde \lambda) \mathcal{L}[f_0],
%\]
we have
\[
	\partial_t u_1(t) = e^{-\gamma t}\mathcal F^{-1}[\lambda \mathcal U(\lambda+a) \mathcal F[e^{\gamma t}f_0]](t).
\]
Here, noting that
\[
	\lambda \mathcal U(\lambda+a) = \frac{\lambda}{\lambda+a} (\lambda+a)\mathcal U(\lambda+a)
\]
and $|(\tau \partial_\tau)^\ell (\lambda/(\lambda+a))| \le 2$ for $\ell =0, 1$,
we obtain
\begin{equation}\label{R-bdd for lambda U}
	\mathcal R_{\mathcal L(L_q(\mathbb R^N))}
	(\{(\tau \partial_\tau)^\ell \lambda \mathcal U(\lambda+a) \mid
	\tau \in \mathbb R\})
	\le Cr
\end{equation}
for $\ell = 0, 1$.
Therefore, Theorem \ref{Weis} combined with \eqref{R-bdd heat1} and \eqref{R-bdd for lambda U} furnishes the maximal regularity estimates:
\begin{align*}
	\|e^{\gamma t} \partial_t u_1\|_{L_p(\mathbb R, L_q(\mathbb R^N))}  + \|e^{\gamma t} u_1\|_{L_p(\mathbb R, W^2_q(\mathbb R^N))} 
	\le C \max\{1, a^{-1/2}, a^{-1}\} \|e^{\gamma t} f_0\|_{L_p(\mathbb R, L_q(\mathbb R^N))}
%	\|e^{\gamma t} \partial_t u\|_{L_p(\mathbb R, W^1_q(\mathbb R^N))}  + \|e^{\gamma t} u\|_{L_p(\mathbb R, W^3_q(\mathbb R^N))} 
%	\le C \max\{1, a^{-1/2}, a^{-1}\} \|e^{\gamma t} f_0\|_{L_p(\mathbb R, W^1_q(\mathbb R^N))}
\end{align*}
for any $0 \le \gamma < a/2$, where $C$ is a constant depending on $N$, $p$, $q$, and $\eta$. 
Since spatial derivatives commute with $\mathcal U(\lambda+a)$, we also have
\[
	\|e^{\gamma t} \partial_t u_1\|_{L_p(\mathbb R, W^1_q(\mathbb R^N))}  + \|e^{\gamma t} u_1\|_{L_p(\mathbb R, W^3_q(\mathbb R^N))} 
	\le C \max\{1, a^{-1/2}, a^{-1}\} \|e^{\gamma t} f_0\|_{L_p(\mathbb R, W^1_q(\mathbb R^N))}.
\]
By the definition of $\mathcal U(\lambda+a)$, we see that $u_1$ satisfies \eqref{shifted eq}. 

It remains to show that $u_1|_{t=0} = 0$.
Let $\{T(t)\}_{t \ge 0}$ be the heat semigroup generated by $\eta \Delta$.
Since 
\[
	\mathcal U(\lambda+a) f = \int^\infty_0 e^{-\lambda t} e^{-at} T(t) f\,dt,
\]
the convolution theorem for the Laplace transform yields that
\[
	u_1(t) = \int^t_{-\infty} e^{-a(t-s)} T(t-s) f_0(s)\,ds.
\]
Since $f_0(t) = 0$ for $t<0$, we have $u_1(t) = 0$ for $t<0$. 
Combining this fact and the embedding property \cite[(1.17)]{T}
\begin{align*}
	 W^1_p(\mathbb R, W^m_q(\mathbb R^N)) \cap L_p(\mathbb R, W^{m+2}_q(\mathbb R^N)) \subset C(\mathbb R, B^{m+2(1-1/p)}_{q, p}(\mathbb R^N))
\end{align*}
for $1<p, q<\infty$ and $m=0, 1$,
we have
\[
	e^{\gamma t}u_1 \in
	C(\mathbb R, B^{m+2(1-1/p)}_{q, p}(\mathbb R^N)).
\]
Since $u_1(t) = 0$ for $t<0$, we obtain $u_1|_{t=0}=0$ in $B^{m+2(1-1/p)}_{q, p}(\mathbb R^N)$ for $m=0, 1$.
Therefore, there exists a solution of \eqref{shifted heat for mr} such that 
\begin{equation}\label{mr:heat}
\begin{aligned}
	&\|e^{\gamma t} \partial_t u_1\|_{L_p((0, T), W^m_q(\mathbb R^N))}  + \|e^{\gamma t} u_1\|_{L_p((0, T), W^{m+2}_q(\mathbb R^N))} \\
	& \enskip \le C \max\{1, a^{-1/2}, a^{-1}\} \|e^{\gamma t} f\|_{L_p((0, T), W^m_q(\mathbb R^N))}
\end{aligned}
\end{equation}
for $m=0, 1$ and any $0 \le \gamma <a/2$, where $C=C(N, p, q, \eta)$.
%This completes the proof of Theorem \ref{thm:mr heat}.
%\end{proof}

%\begin{thm}\label{thm:mr Stokes}
%Let $1<p, q<\infty$ and $\mu>0$. Let $0 \le \gamma < a/2$.
%Then for any 
%$e^{\gamma t} f \in L_p((0, T), L_q(\mathbb R^N)^N)$,
%\eqref{shifted Stokes} admits a unique solution
%\begin{align*}
%	e^{\gamma t} u &\in W^1_p((0, T), J_q(\mathbb R^N)) \cap L_p((0, T), W^2_q(\mathbb R^N)^N),\\
%	e^{\gamma t} p &\in L_p((0, T), \widehat H^1_q(\mathbb R^N)), 
%\end{align*}
%unique up to additive constant on $p$,
%possessing the estimate 
%\begin{equation}\label{est:mr Stokes}
%	\begin{aligned}
%		&\|e^{\gamma t} \partial_t u\|_{L_p((0, T), L_q(\mathbb R^N))}
%		+
%		\|e^{\gamma t} u\|_{L_p((0, T), W^2_q(\mathbb R^N))} + \|e^{\gamma t} \nabla p\|_{L_p((0, T), L_q(\mathbb R^N))}\\
%		&\le
%		C \max\{1, a^{-1/2}, a^{-1}\}
%		\|e^{\gamma t}f\|_{L_p((0, T), L_q(\mathbb R^N))},
%	\end{aligned}
%\end{equation}
%where $C$ is a constant depending on $N$, $p$, $q$, and $\mu$.
%\end{thm}
%

\subsubsection{The homogeneous problem with nonzero initial data}
Let us consider \eqref{shifted heat for semi}.
The solution to \eqref{shifted heat for semi} is given by
\[
	u_2(t) = e^{-at} T(t) u_0.
\]
By the standard estimates for the heat semigroup and a real interpolation argument
(cf. Shibata and Shimizu \cite[Proof of Theorem 3.9]{SS2}), we have
\begin{equation}\label{est:semi high}
	\|\partial_t T(t)u_0\|_{L_p(\mathbb R_+, W^m_q(\mathbb R^N))} + \|\nabla^2 T(t)u_0\|_{L_p(\mathbb R_+, W^m_q(\mathbb R^N))} \le C \|u_0\|_{B^{m+2(1-1/p)}_{q, p}(\mathbb R^N)}
\end{equation}
for $m=0, 1$ and some constant $C=C(N, p, q, \eta)$.
Furthermore, since $a-\gamma>a/2$, the boundedness of $T(t)$ on $W^m_q(\mathbb R^N)$ yields that
\begin{equation}\label{est:semi low}
	\|e^{\gamma t} u_2\|_{L_p(\mathbb R_+, W^m_q(\mathbb R^N))}
	\le C\|e^{-(a-\gamma)t}\|_{L_p(\mathbb R_+)} \|u_0\|_{W^m_q(\mathbb R^N)}
	\le Ca^{-1/p}\|u_0\|_{W^m_q(\mathbb R^N)}.
\end{equation}
Combining \eqref{est:semi high} and \eqref{est:semi low} with the interpolation inequality
\[
	\|\nabla v\|_{W^m_q(\mathbb R^N)} \le C\|v\|^{1/2}_{W^m_q(\mathbb R^N)} \|\nabla^2v\|^{1/2}_{W^m_q(\mathbb R^N)},
\]
we obtain
\[
	\|e^{\gamma t} \nabla u_2\|_{L_p(\mathbb R_+, W^m_q(\mathbb R^N))}
	\le Ca^{-1/(2p)}\|u_0\|_{B^{m+2(1-1/p)}_{q, p}(\mathbb R^N)}.
\]
On the other hand,
since
\[
	\partial_t u_2(t) = e^{-at} \partial_t T(t)u_0 - au_2(t),
\]
\eqref{est:semi high} and \eqref{est:semi low} yield that
\[
	\|e^{\gamma t} \partial_t u_2\|_{L_p(\mathbb R_+, W^m_q(\mathbb R^N))}
	\le C(1+a^{1-1/p})\|u_0\|_{B^{m+2(1-1/p)}_{q, p}(\mathbb R^N)}.
\]
Consequently, we obtain
\begin{equation}\label{mr Stokes semi}
\begin{aligned}
	&\|e^{\gamma t} \partial_t u_2\|_{L_p(\mathbb R_+, W^m_q(\mathbb R^N))}
	+ \|e^{\gamma t} u_2\|_{L_p(\mathbb R_+, W^{m+2}_q(\mathbb R^N))}\\
	&\enskip \le C (1+a) \max\{1, a^{-1/p}, a^{-1/(2p)}\} 
	\|u_0\|_{B^{m+2(1-1/p)}_{q, p}(\mathbb R^N)}
\end{aligned}
\end{equation}
for any $0 \le \gamma <a/2$ with some constant $C=C(N, p, q, \eta)$.
Combining \eqref{mr:heat} and \eqref{mr Stokes semi}, we obtain
\begin{equation*}\label{mr:heat Stokes}
\begin{aligned}
	&\|e^{\gamma t} \partial_t u\|_{L_p((0, T), W^m_q(\mathbb R^N))}
	+ \|e^{\gamma t} u\|_{L_p((0, T), W^{m+2}_q(\mathbb R^N))}\\
	&\enskip \le C M_a 
	(\|u_0\|_{B^{m+2(1-1/p)}_{q, p}(\mathbb R^N)} + \|e^{\gamma t}f\|_{L_p((0, T), W^m_q(\mathbb R^N))}).
\end{aligned}
\end{equation*}

The uniqueness of the solution follows from the fact that $\eta \Delta - a$ generates a semigroup on $W^m_q(\mathbb R^N)$.
Taking $m=1$ and $\eta = \nu$, we complete the proof of Theorem \ref{thm:mr heat full}.

\subsection{Proof of Theorem \ref{thm:mr Stokes full}}
We first determine the pressure by using the unique solvability of the weak Dirichlet-Neumann problem.
For $f(t) \in L_q(\mathbb R^N)^N$, the weak Dirichlet-Neumann problem:
\[
	(\nabla \pi(t), \nabla \varphi) = (f(t), \nabla \varphi)
\]
has a unique solution $\pi(t) \in \widehat H^1_q(\mathbb R^N)$, up to an additive function of time, for any $\varphi \in \widehat H^1_{q'}(\mathbb R^N)$.
Here, we define the operator $K \in \mathcal L(L_q(\mathbb R^N)^N, \widehat H^1_q(\mathbb R^N))$ such that $\pi(t) = K(f(t))$.
Setting 
\begin{equation}\label{pressure}
	p(t) = K(f(t)),
\end{equation}
we have
\[
	\|\nabla p(t)\|_{L_q(\mathbb R^N)} \le C \|f(t)\|_{L_q(\mathbb R^N)},
\]
which implies that
\begin{equation}\label{est:pressure}
	\|e^{\gamma t} \nabla p\|_{L_p((0, T), L_q(\mathbb R^N))} \le C \|e^{\gamma t}f\|_{L_p((0, T), L_q(\mathbb R^N))}.
\end{equation}
Then it is sufficient to consider
\begin{equation}\label{shifted solenoidal}
	\partial_t u - \mu \Delta u + au = f - \nabla K(f), \quad u|_{t=0} = u_0.
\end{equation}
In fact, set $g = f - \nabla K(f)$. 
By the definition of $K$, we see that $g \in J_q(\mathbb R^N)$. 
Since spatial derivatives commute with the heat semigroup $\{T(t)\}_{t \ge 0}$,
$T(t)$ leaves $J_q(\mathbb R^N)$ invariant.
Thus, the solution formula
\[
	u(t) = e^{-at} T(t) u_0 + \int^t_0 e^{-a(t-s)} T(t-s) g(s)\,ds
\]
combined with $u_0 \in J_q(\mathbb R^N)$, implies that $u(t) \in J_q(\mathbb R^N)$.

%Applying the Laplace transform $\mathcal L$ to \eqref{shifted solenoidal} for $\lambda \in \mathbb C$, and then taking the duality pairing with $\nabla \varphi \in \widehat H^1_{q'}(\mathbb R^N)$,
%\begin{align}
%	0 &= (\lambda + a)(\mathcal L[u], \nabla \varphi) - \mu (\Delta \mathcal L[u], \nabla \varphi) \nonumber\\
%	&= (\lambda + a)(\mathcal L[u], \nabla \varphi) - \mu (\nabla {\rm div} \mathcal L[u], \nabla \varphi), \label{proof of Jq}
%\end{align}
%where we have used $g \in J_q(\mathbb R^N)$.
%Choosing $\varphi \in H^1_{q'}(\mathbb R^N)$, it holds that
%\[
%	(\lambda + a)({\rm div} \mathcal L[u], \varphi) + \mu (\nabla {\rm div} \mathcal L[u], \nabla \varphi) = 0.
%\]
%The fact that $v \in H^1_q(\mathbb R^N)$ satisfies 
%\[
%	(\lambda v, \varphi) + \mu (\nabla v, \nabla \varphi) = 0
%\]
%for any $\varphi \in H^1_{q'}(\mathbb R^N)$ with some $\lambda \neq 0$, then $v=0$ holds, so that ${\rm div} \mathcal L[u] = 0$.
%Then plugging into \eqref{proof of Jq}, we have $(\mathcal L[u], \nabla \varphi) = 0$, which implies that $(u, \nabla \varphi) = 0$.
%Hence, $u \in J_q(\mathbb R^N)$ holds.

By the preceding argument with $m=0$ and $\eta = \mu$, \eqref{shifted solenoidal}
has a unique solution satisfying 
\begin{align*}
	&\|e^{\gamma t} \partial_t u\|_{L_p((0, T), L_q(\mathbb R^N))}
	+ \|e^{\gamma t} u\|_{L_p((0, T), W^2_q(\mathbb R^N))}\\
	&\enskip \le C M_a 
	(\|u_0\|_{B^{2(1-1/p)}_{q, p}(\mathbb R^N)} + \|e^{\gamma t}(f-\nabla K(f))\|_{L_p((0, T), L_q(\mathbb R^N))})\\
	&\enskip \le C M_a 
	(\|u_0\|_{B^{2(1-1/p)}_{q, p}(\mathbb R^N)} + \|e^{\gamma t}f\|_{L_p((0, T), L_q(\mathbb R^N))}).
\end{align*}

Finally, we consider the uniqueness of the solution.
It suffices to show that the homogeneous Stokes problem with zero initial data admits only the trivial solution, since the difference of any two solutions satisfies this problem.
Let us consider the homogeneous problem:
\begin{equation}\label{homo Stokes}
\left\{
	\begin{aligned}
		&\partial_t u - \mu \Delta u + au + \nabla p
		=0, \quad {\rm div} u = 0& \quad&\text{in $\mathbb R^N \times (0, T)$}, \\
		&u|_{t=0} = 0& \quad&\text{in $\mathbb R^N$}.
	\end{aligned}\right.
\end{equation}
Applying the Helmholtz projection $P: L_q(\mathbb R^N)^N \to J_q(\mathbb R^N)$ to the first equation, since $u \in J_q(\mathbb R^N)$, we have 
\[
	\partial_t u - \mu \Delta u + au = 0.
\]
Then the uniqueness of \eqref{shifted heat} implies that $u=0$.
Furthermore, plugging $u=0$ into \eqref{homo Stokes}, we have $\nabla p = 0$, 
which completes the proof of Theorem \ref{thm:mr Stokes full}.

\subsection{The $L_r$-$L_q$ decay estimates for the Stokes semigroup}
The $L_r$-$L_q$ decay estimates for the Stokes semigroup are used to control the initial-data term and the Duhamel terms (see, e.g., \eqref{Duhamel u2} and \eqref{Duhamel u}). 
Combined with maximal regularity, these estimates enable us to derive the time-weighted bounds required for global well-posedness.
Set $\sigma(r, q) = (N/2) (1/r - 1/q)$.
Let $T(t) = e^{\eta \Delta t}$. Let $1 \le r \le q \le \infty$. 
We know that the $L_r$-$L_q$ decay estimates for the heat semigroup $\{T(t)\}_{t \ge 0}$:
\begin{equation}\label{heat semi}
	\|\nabla^j \partial_t^k T(t)f\|_{L_q(\mathbb R^N)} \le C t^{- \frac{j}{2} -k - \sigma(r, q)}\|f\|_{L_r(\mathbb R^N)}
\end{equation}
for any $f \in L_r(\mathbb R^N)$, $t>0$, and $j, k \in \mathbb N_0$.
with some constant $C=C(j, k, N, r, q, \eta)$.
Let $\{S(t)\}_{t \ge 0}$ denote the the Stokes semigroup generates by $\mu \Delta$ on $J_r(\mathbb R^N)$, $1<r<\infty$.
Since $\{S(t)\}_{t \ge 0}$ coincides with the heat semigroup $\{T(t)\}_{t\ge 0}$ on $J_r(\mathbb R^N)$, we have the $L_r$-$L_q$ decay estimates on $J_r(\mathbb R^N)$.
Furthermore, $\{S(t)\}_{t \ge 0}$ satisfies the domain estimate.

\begin{lem}\label{lem:Stokes semi}
Let $1 < r < \infty$ and $r \le q \le \infty$.
Let $P$ be the Helmholtz projection.
%Let $P$ be the Helmholtz projection.
%Let $\{T(t)\}_{t \ge 0}$ be the Stokes semigroup on $J_q(\mathbb R^N)$.
For any $f \in L_r(\mathbb R^N)$, $t>0$, $j=0, 1, 2$, and $k=0, 1$,
the following estimate holds.
\begin{equation}\label{decay Stokes semi}
		\|\nabla^j \partial_t^k S(t) Pf\|_{L_q(\mathbb R^N)} \le C t^{- \frac{j}{2} -k - \sigma(r, q)}\|f\|_{L_r(\mathbb R^N)}
\end{equation}
with some constant $C=C(j, k, N, r, q, \mu)$.
In addition, 
for $f \in W^2_q(\mathbb R^N)^N \cap J_q(\mathbb R^N)$ and $t>0$, it follows that
\begin{equation}\label{domain est}
	\|S(t) f\|_{W^2_q(\mathbb R^N)} + \|\partial_t S(t) f\|_{L_q(\mathbb R^N)} \le C_{N, q, \mu} \|f\|_{W^2_q(\mathbb R^N)}.
\end{equation}
\end{lem}
\begin{proof}
The estimate \eqref{decay Stokes semi} follows from \eqref{heat semi} with $\eta = \mu$ and the boundedness of $P$ on $L_r(\mathbb R^N)^N$.
Furthermore, since
\[
	\partial_t S(t) f = \mu T(t) \Delta f,
\]
the boundedness of the heat semigroup on $L_q(\mathbb R^N)$ yields \eqref{domain est}.
%
%We only consider \eqref{domain est}.
%Define the graph norm of $\mu \Delta$ as
%$\|f\|_{D(\mu \Delta)} = \|\mu \Delta f\|_{L_q(\mathbb R^N)} + \|f\|_{L_q(\mathbb R^N)}$.
%Let $f \in D(\mu \Delta)$.
%Since $\mu \Delta S(t) f = S(t) \mu \Delta f$ for $f \in D(\mu \Delta)$, and also $\|S(t) f\|_{L_q(\mathbb R^N)} \le \|f\|_{L_q(\mathbb R^N)}$,
%the following estimate holds.
%\begin{align*}
%	\|S(t) f\|_{D(\mu \Delta)} 
%	&= \|\mu S(t) \Delta f\|_{L_q(\mathbb R^N)} + \|S(t) f\|_{L_q(\mathbb R^N)}\\
%	& \le \|\mu \Delta f\|_{L_q(\mathbb R^N)} + \|f\|_{L_q(\mathbb R^N)}
%	= \|f\|_{D(\mu \Delta)}.
%\end{align*}
%Since
%$\partial_t S(t) f = \mu \Delta S(t) f$, we have
%\[
%	\|S(t) f\|_{D(\mu \Delta)} + \|\partial_t S(t) f\|_{L_q(\mathbb R^N)} \le 2 \|f\|_{D(\mu \Delta)}.
%\]
%Then \eqref{domain est} holds by $\|f\|_{W^2_q(\mathbb R^N)} \le C_{N, q, \mu}\|f\|_{D(\mu \Delta)}$ and $\|f\|_{D(\mu \Delta)} \le C_{N, q, \mu}\|f\|_{W^2_q(\mathbb R^N)}$.
\end{proof}

%Theorem \ref{thm:Rbdd} \eqref{U2} implies that $\{e^{t \Delta}\}_{t \ge 0}$ is the heat semigroup on $W^1_q(\mathbb R^N)$ generated by $\Delta$ with domain $D(\Delta) = W^3_q(\mathbb R^N)$. 
%The $L_p$-$L_q$ decay estimates for the heat semigroup holds by \eqref{decay Stokes semi}.
%Furthermore, in the same manner as the proof of \eqref{domain est}, we have the domain estimate as follows.
%
%
%\begin{lem}\label{thm:decay Q}
%Let $1 < q \le p < \infty$.
%For any $f \in W^1_q(\mathbb R^N)^{N^2}$, $t>0$, $j=0, 1, 2$, and $k=0, 1$,
%the following estimate holds.
%\[
%		\|\nabla^j \partial_t^k e^{t \Delta} f\|_{W^1_p(\mathbb R^N)} \le C t^{- \frac{j}{2} -k - \sigma(p, q)}\|f\|_{W^1_q(\mathbb R^N)}
%\]
%with some constant $C=C(j, k, N, p, q)$.
%In addition, 
%for $f \in W^3_q(\mathbb R^N)^{N^2}$ and $t>0$ 
%\[
%	\|e^{t\Delta} f\|_{W^3_q(\mathbb R^N)} + \|\partial_t e^{t \Delta} f\|_{W^1_q(\mathbb R^N)} \le C \|f\|_{W^3_q(\mathbb R^N)}.
%\]
%\end{lem}

\section{Global well-posedness for $a>0$ and $1 < p \le 2$}\label{proof of main}
In this section, we prove Theorem \ref{global} by the Banach fixed-point argument.
Let $p$, $r$, $q_1$, and $q_2$ be exponents given in Theorem \ref{global}.
Let $0<\epsilon<1$ be a small number 
and let $X_{p, q, T}^1$ and $X_{p, q, T}^2$ be solution spaces defined in \eqref{sol space}.
Let $\mathcal N_1 (u)(T)$ and $\mathcal N_2 (Q)(T)$ be the norms defined in \eqref{N}.
We define the underlying space $\mathcal I_{T, \epsilon}$ as
\begin{align*}%\label{space}
	\mathcal I_{T, \epsilon}
	= \{ u \in X_{p, q_1, T}^1 \cap X_{p, q_2, T}^1, \enskip & Q \in X_{p, r, T}^2 \cap X_{p, q_1, T}^2 \cap X_{p, q_2, T}^2\\
	\mid &(u, Q)|_{t=0} = (u_0, Q_0), 
	\enskip \mathcal N_1 (u)(T) + \mathcal N_2 (Q)(T) \le \epsilon
	\}.
\end{align*}
Given $(v, R) \in \mathcal I_{T, \epsilon}$, 
let $(u, Q)$ be a solution to the equation:
\begin{equation}\label{nonlinear1}
\left\{
	\begin{aligned}
		&\partial_t u - \mu \Delta u + \nabla p +\kappa {\rm Div} Q = f(v, R),
		\enskip
		{\rm div} u=0
		& \quad&\text{in $\mathbb R^N \times (0, T)$}, \\
		&\partial_t Q -\nu \Delta Q + aQ
		=G(v, R) & \quad&\text{in $\mathbb R^N \times (0, T)$}, \\
		&(u, Q)|_{t=0} = (u_0, Q_0)& \quad&\text{in $\mathbb R^N$}.
	\end{aligned}\right.
\end{equation}
In the following, let us prove the crucial inequality in several steps:
\begin{equation}\label{extend}
	\mathcal N_1 (u)(T) + \mathcal N_2 (Q)(T) \le \epsilon.
\end{equation}
%Throughout the following steps, 
%we use the estimate \eqref{infty}.
First, we consider the equation for $Q$: 
\begin{equation}\label{eq:Q}
	\left\{
	\begin{aligned}
		&\partial_t Q -\nu \Delta Q + a Q
		=G(v, R) & \quad&\text{in $\mathbb R^N \times (0, T)$}, \\
		&Q|_{t=0} = Q_0& \quad&\text{in $\mathbb R^N$}.
	\end{aligned}\right.
\end{equation}
We divide $u$ and $p$ into two parts : $u = u_1 + u_2$ and $p = p_1 + p_2$,
where $u_1$ and $p_1$ satisfy the time-shifted equations:
\begin{equation}\label{shift}
	\left\{
	\begin{aligned}
		&\partial_t u_1 + u_1 - \mu \Delta u_1 + \nabla p_1 =-\kappa {\rm Div} Q + f(v, R),
		\enskip
		{\rm div} u_1=0
		& \quad&\text{in $\mathbb R^N \times (0, T)$}, \\
		&u_1|_{t=0} = 0& \quad&\text{in $\mathbb R^N$},
	\end{aligned}\right.
\end{equation}
$u_2$ and $p_2$ satisfy the compensation equations:
\begin{equation}\label{compensation}
	\left\{
	\begin{aligned}
		&\partial_t u_2 - \mu \Delta u_2  + \nabla p_2= u_1,
		\enskip
		{\rm div} u_2=0
		& \quad&\text{in $\mathbb R^N \times (0, T)$}, \\
		&u_2|_{t=0} = u_0& \quad&\text{in $\mathbb R^N$}.
	\end{aligned}\right.
\end{equation}

\subsection{Estimates of the nonlinear terms}
Before proceeding with the analysis of above equations, we prepare the estimates of nonlinear terms $f(u, Q)$ and $G(u, Q)$
by Sobolev's embedding theorem provided by $q_2 > N$,
where $f(u, Q)$ and $G(u, Q)$ are defined in \eqref{nonlinear term}.
For notational simplicity, we write
\begin{align*}
	\|f\|_{L_p(X)} &=\left(\int^T_0 \|f(\cdot, t)\|_{X(\mathbb R^N)}^p\,dt\right)^{1/p}, \quad
	\|f\|_{L_{p, \beta}(X)} = \left(\int^T_0 <t>^{\beta p}\|f(\cdot, t)\|_{X(\mathbb R^N)}^p\,dt\right)^{1/p}, \\
	\|G\|_{L_{p, e}(X)} &= \left(\int^T_0 e^{\gamma p t}\|G(\cdot, t)\|_{X(\mathbb R^N)}^p\,dt\right)^{1/p}
\end{align*}
where  $X = L_q$ or $X= W^\ell_q$ with $\ell = 1, 2$.  
If $Q$ has the exponential decay properties for $\gamma > 0$, $Q$ also has polynomial decay in $L_q(\mathbb R^N)$. In fact,
\[
	\|Q\|_{L_{p, \beta}(L_{q})} \le \sup_{0<t<T} <t>^{\beta} e^{-\gamma t} \|e^{\gamma t} Q\|_{L_p(L_{q})} \le M_{\beta, \gamma} \|e^{\gamma t} Q\|_{L_p(L_{q})},
\]
where
\begin{equation}\label{M gamma}
	M_{\beta, \gamma} = \left\{
	\begin{aligned}
	&1& \quad &\text{if $0< \beta \le \gamma$},\\
	&\left(\frac{\beta}{\gamma}\right)^\beta e^{\gamma-\beta}& \quad &\text{if $\beta > \gamma$}.
	\end{aligned}\right.
\end{equation}
In particular, $Q$ decays even in $L_p(L_{q_1})$.
Then we have the following estimates:
\begin{equation}\label{esnon}
\begin{aligned}
	&\|f(u, Q)\|_{L_{p, \beta}(L_q)}\\
	&\enskip \leq C (\|u\|_{L_\infty(L_q)}\|\nabla u\|_{L_{p, \beta}(W^1_{q_2})}
	+ \|\nabla Q\|_{L_\infty(L_q)}\|\nabla^2 Q\|_{L_{p, \beta}(W^1_{q_2})}
	%+ \sum_{k=1}^3 \|Q\|_{L_\infty(W^1_{q_2})} ^k \|\nabla Q\|_{L_{p, b}(L_q)}\\
	+ \|Q\|_{L_\infty(W^1_{q_2})}\|\nabla^3 Q\|_{L_{p, \beta}(L_q)}),\\
	&\|G(u, Q)\|_{L_{p, e}(W^1_q)}\\
	&\enskip \le C (\|\nabla u\|_{L_p(W^1_{q_2})}\|Q\|_{L_{\infty, e}(W^1_q)}
	+ \|u\|_{L_\infty(L_q)}\|\nabla Q\|_{L_{p, e}(W^2_{q_2})} \\
	%+ \|Q\|_{L_\infty(L_q)}\|\nabla Q\|_{L_{p, e} (W^1_{q_2})}\\
	&\enskip+ \|Q\|_{L_{\infty, e}(W^1_{q_2})} \|\nabla^2 u\|_{L_p(L_q)} %+ \sum_{k=0}^1 \|Q\|_{L_\infty(L_q)}\|\nabla Q\|_{L_{p, e}(W^1_{q_2})} \|Q\|_{L_\infty(W^1_{q_2})}^k\\
	 + \sum_{k=1}^2 \|Q\|_{L_\infty(W^1_{q_2})}^k \|Q\|_{L_{p, e}(W^1_q)})
\end{aligned}
\end{equation}
with $q=q_1$ and $q_2$, where $C=C(N, q_2, L, b, c)$.
In addition, it holds that when $N=3$, 
\begin{equation}\label{esnon2}
\begin{aligned}
	&\|f(u, Q)\|_{L_{p, \beta}(L_r)}\\
	& \enskip \le C (\|u\|_{L_\infty(L_{2+\sigma})}\|\nabla u\|_{L_{p, \beta}(L_2)}
	+ \|Q\|_{L_\infty(W^1_{2+\sigma})}\|\nabla^2 Q\|_{L_{p, \beta}(W^1_2)}),\\
	&\|G(u, Q)\|_{L_{p, e}(W^1_r)}\\
	&\enskip \leq C (\|\nabla u\|_{L_p(L_{2+\sigma})}\|Q\|_{L_{\infty, e}(W^1_2)}
	+ \|u\|_{L_\infty(L_{2+\sigma})}\|\nabla Q\|_{L_{p, e}(W^1_2)} 
	%+ \|Q\|_{L_\infty(L_{q_1})}\|\nabla Q\|_{L_{p, e} (L_{q_1})}\\
	+ \|Q\|_{L_{\infty, e}(L_2)} \|\nabla^2 u\|_{L_p(L_{2+\sigma})} \\ %+ \sum_{k=0}^1 \|Q\|_{L_\infty(L_{q_1})}\|\nabla Q\|_{L_{p, e}(L_{q_1})} \|Q\|_{L_\infty(W^1_{q_2})}^k\\
	&\enskip + \sum_{k=0}^1 \|Q\|_{L_\infty(W^1_6)}^k \|Q\|_{L_\infty(L_{2+\sigma})} \|Q\|_{L_{p, e}(W^1_2)}),	
\end{aligned}
\end{equation}
where $C=C(N, L, b, c)$.
To control the $L_{2+\sigma}$ norm in space, we use the interpolation inequality:
\begin{equation}\label{interpolation2}
	\|f\|_{L_{2+\sigma}(\mathbb R^N)} \le C_\sigma(\|f\|_{L_2(\mathbb R^N)} + \|f\|_{L_6(\mathbb R^N)}).
\end{equation}
When $N \ge 3$, it follows that
\begin{equation}\label{esnon3}
\begin{aligned}
	&\|f(u, Q)\|_{L_{p, \beta}(L_{q_1/2})}\\
	& \enskip \le C (\|u\|_{L_\infty(L_{q_1})}\|\nabla u\|_{L_{p, \beta}(L_{q_1})}
	+ \|Q\|_{L_\infty(W^1_{q_1})}\|\nabla^2 Q\|_{L_{p, \beta}(W^1_{q_1})}),\\
	&\|G(u, Q)\|_{L_{p, e}(W^1_{q_1/2})}\\
	&\enskip \leq C (\|\nabla u\|_{L_p(L_{q_1})}\|Q\|_{L_{\infty, e}(W^1_{q_1})}
	+ \|u\|_{L_\infty(L_{q_1})}\|\nabla Q\|_{L_{p, e}(W^1_{q_1})} 
	%+ \|Q\|_{L_\infty(L_{q_1})}\|\nabla Q\|_{L_{p, e} (L_{q_1})}\\
	+ \|Q\|_{L_{\infty, e}(L_{q_1})} \|\nabla^2 u\|_{L_p(L_{q_1})} \\ %+ \sum_{k=0}^1 \|Q\|_{L_\infty(L_{q_1})}\|\nabla Q\|_{L_{p, e}(L_{q_1})} \|Q\|_{L_\infty(W^1_{q_2})}^k\\
	&\enskip + \sum_{k=0}^1 \|Q\|_{L_\infty(W^1_{q_2})}^k \|Q\|_{L_\infty(L_{q_1})} \|Q\|_{L_{p, e}(W^1_{q_1})}),
\end{aligned}
\end{equation}
where $C=C(N, q_2, L, b, c)$.
To control the $L_\infty$ norm in time, we use the following lemma, which is proved by the trace method of the real interpolation theorem (cf. \cite[Lemma 1]{SS0}).
\begin{lem}\label{interpolation}
Let $1<p, q<\infty$ and $T>0$.
Let $u \in W^1_p((0, T), L_q(\mathbb R^N)^N) \cap L_p((0, T), W^2_q(\mathbb R^N)^N)$ and
$Q \in W^1_p((0, T), W^1_q(\mathbb R^N)^{N^2}) \cap L_p((0, T), W^3_q(\mathbb R^N)^{N^2})$.
Then there exists a constant $C$
independent of $T$ such that  
\[
\begin{aligned}
	\sup_{0 < t < T} \|u (\cdot, t)\|_{B^{2(1-1/p)}_{q,p}(\mathbb R^N)} &\leq C(\|u(\cdot, 0)\|_{B^{2(1-1/p)}_{q,p}(\mathbb R^N)} + \|\partial_t u\|_{L_p((0, T), L_q(\mathbb R^N))}
	+ \|u\|_{L_p((0, T), W^2_q(\mathbb R^N))}),\\
	\sup_{0 < t < T} \|Q (\cdot, t)\|_{B^{3-2/p}_{q,p}(\mathbb R^N)} &\leq C(\|Q(\cdot, 0)\|_{B^{3-2/p}_{q,p}(\mathbb R^N)} + \|\partial_t Q\|_{L_p((0, T), W^1_q(\mathbb R^N))}
	+ \|Q\|_{L_p((0, T), W^3_q(\mathbb R^N))}).
\end{aligned}
\]
\end{lem}

\subsection{Analysis of the equation for the order parameter tensor}\label{sec:Q small p}
Let us consider \eqref{eq:Q}.
%Recall that $C_a = (1+a)^2 \max\{1, a^{-1/p}, a^{-1/(2p)}\}$, which define in Lemma \ref{lem:mr Q}.
%Set $\widetilde C_a = \max\{1, a^{-1/2}, a^{-1}\}$.
Let $0 \le \gamma < a/2$.
Applying Theorem \ref{thm:mr heat full} to \eqref{eq:Q}, and then by \eqref{esnon}, \eqref{esnon2}, \eqref{esnon3}, and \eqref{interpolation2}
$Q$ satisfies
\begin{equation}\label{est:mr Q1}
\begin{aligned}
	&\sum_{q=r, q_1, q_2}\|e^{\gamma t} \partial_t Q\|_{L_p((0, T), W^1_q(\mathbb R^N))}  + \|e^{\gamma t} Q\|_{L_p((0, T), W^3_q(\mathbb R^N))} \\
	&\enskip \le C M_a \sum_{q=r, q_1, q_2}(\|Q_0\|_{B^{3-2/p}_{q, p}(\mathbb R^N)} + \|e^{\gamma t} G(v, R)\|_{L_p((0, T), W^1_q(\mathbb R^N))})\\
	&\enskip \le C M_a \left(\mathcal I + \sum^3_{k=2} (\mathcal N_1(v)(T) + \mathcal N_2(R)(T))^k \right),
\end{aligned}
\end{equation}
where $C=C(N, p, \sigma, q_1, q_2, \nu, L, b, c)$ is a constant independent of $a$ and $\gamma$.

Lemma \ref{interpolation} and the fact that
$B^{3-2/p}_{q,p}(\mathbb R^N) \subset W^1_q(\mathbb R^N)$ for $p>1$ imply that
\begin{equation}\label{sup Q}
\begin{aligned}
	&\|e^{\gamma t} Q\|_{L_\infty((0, T), W^1_q(\mathbb R^N))} \\
	&\enskip \le C (\|Q_0\|_{B^{3-2/p}_{q, p}(\mathbb R^N)} + \|e^{\gamma t} \partial_t Q\|_{L_p((0, T), W^1_q(\mathbb R^N))}  + \|e^{\gamma t} Q\|_{L_p((0, T), W^3_q(\mathbb R^N))}).
\end{aligned}
\end{equation}

Since $(v, R) \in \mathcal I_{T, \epsilon}$,
\eqref{est:mr Q1} and \eqref{sup Q} furnish that
\begin{equation}\label{est:mr Q2}
	\mathcal N_2(Q)(T) \le C M_a (\mathcal I + \epsilon^2)
\end{equation}
with $C=C(N, p, \sigma, q_1, q_2, \nu, L, b, c)$, where we have used $0 < \epsilon < 1$.

\subsection{Analysis of the time-shifted equations}
To obtain the time-weighted estimates for \eqref{shift}, we consider 
the time-shifted Stokes equation:
\begin{equation}\label{linearshift}
	\left\{
	\begin{aligned}
		&\partial_t u + u - \mu \Delta u + \nabla p = g,
		\enskip
		{\rm div} u=0
		& \quad&\text{in $\mathbb R^N \times (0, T)$}, \\
%		&\partial_t Q -\Delta Q + aQ
%		=G & \quad&\text{in $\mathbb R^N \times (0, T)$}, \\
		&u|_{t=0} = 0& \quad&\text{in $\mathbb R^N$}.
	\end{aligned}\right.
\end{equation}
The maximal regularity for the Stokes equation implies the following theorem.
\begin{thm}\label{thm:mr2}
Let $1 < p, q < \infty$. Let $\beta \ge 0$.
%Let $Q$ be a solution to \eqref{eq:Q}.
Then for any  
$<t>^\beta g \in L_p((0, T), L_q(\mathbb R^N)^N)$,
\eqref{linearshift} admits 
unique solutions
\begin{equation}\label{regularity}
\begin{aligned}
	u \in W^1_p((0, T), J_q(\mathbb R^N)) \cap L_p((0, T), W^2_q(\mathbb R^N)^N \cap J_q(\mathbb R^N)),\enskip
	p \in L_p((0, T), \widehat H^1_q(\mathbb R^N))
\end{aligned}
\end{equation}
possessing the estimate
\begin{equation}\label{mr u}
	\begin{aligned}
		&\|<t>^{\beta} \partial_t u\|_{L_p((0, T), L_q(\mathbb R^N))}
		+
		\|<t>^{\beta} u\|_{L_p((0, T), W^2_q(\mathbb R^N))} + \|<t>^{\beta} \nabla p\|_{L_p((0, T), L_q(\mathbb R^N))}\\
		&\enskip \le
		C \|<t>^{\beta} g\|_{L_p((0, T), L_q(\mathbb R^N))},
	\end{aligned}
\end{equation}
where $C$ is a constant depending on $N$, $p$, $q$, $\mu$, and $\beta$.
\end{thm}

\begin{proof}
%First, we mention the pressure term.
%The Helmholtz decomposition implies that 
%\[
%	g(t) = P g(t) + \nabla \Psi g(t),
%\] 
%where $P$ is the Helmholtz projection and $\Psi$ is an operator defined as
%\[
%	\Psi g = - \mathcal F^{-1}\left[ \frac{i\xi \cdot \mathcal F[g]}{|\xi|^2}\right]
%\]
%for $g \in L_q(\mathbb R^N)^N$.
%Set $p(t) = \Psi g(t)$.
%It is sufficient to consider the following equations:
%\begin{equation}\label{shift Stokes}
%	\left\{
%	\begin{aligned}
%		&\partial_t u + \lambda_1 u - \mu \Delta u = Pg & \quad&\text{in $\mathbb R^N \times (0, T)$}, \\
%		&u|_{t=0} = 0& \quad&\text{in $\mathbb R^N$},
%	\end{aligned}\right.
%\end{equation}
%where we have used $P\Delta u = \Delta Pu = \Delta u$ if $u \in J_q(\mathbb R^N)$.
It holds by Theorem \ref{thm:mr Stokes full} that
\begin{equation}\label{mr:shift Stokes}
	\begin{aligned}
		\|\partial_t u\|_{L_p((0, T), L_q(\mathbb R^N))}
		+
		\|u\|_{L_p((0, T), W^2_q(\mathbb R^N))} + \|\nabla p\|_{L_p((0, T), L_q(\mathbb R^N))}
		\le C\|g\|_{L_p((0, T), L_q(\mathbb R^N))},
	\end{aligned}
\end{equation}
where $C$ is a constant depending on $N$, $p$, $q$, and $\mu$.

Let $\beta \in (0, 1]$. Set $v = <t>^{\beta} u$. Multiplying $<t>^{\beta}$,   
\eqref{linearshift} is equivalent to 
\[
\left\{
	\begin{aligned}
		&\partial_t v + v - \mu \Delta v + \nabla(<t>^{\beta} p) = <t>^{\beta} g + (\partial_t <t>^{\beta}) u & \quad&\text{in $\mathbb R^N \times (0, T)$}, \\
		&v|_{t=0} = 0& \quad&\text{in $\mathbb R^N$}.
	\end{aligned}\right.
\]
Note that $|\partial_t(<t>^{\beta})| \le 1$. By \eqref{mr:shift Stokes}, we have
\begin{align*}
	&\|<t>^{\beta}\partial_t u\|_{L_p((0, T), L_q(\mathbb R^N))} 
	+ \|<t>^{\beta} u\|_{L_p((0, T), W^2_q(\mathbb R^N))} + \|<t>^{\beta}\nabla p\|_{L_p((0, T), L_q(\mathbb R^N))}\\
	& \enskip \le C\|<t>^{\beta} g\|_{L_p((0, T), L_q(\mathbb R^N))}.
%	& \enskip \le C(\|<t>^{\beta} f\|_{L_p((0, T), L_q(\mathbb R^N))} + \|<t>^{\beta} {\rm Div} Q\|_{L_p((0, T), L_q(\mathbb R^N))}),
\end{align*}
%which combined \eqref{mr Q}, \eqref{mr u} holds.
If $\beta > 1$, the repeated use of the argument above yields 
estimates \eqref{mr u} for any $\beta > 0$, which completes the proof of 
Theorem \ref{thm:mr2}. 
\end{proof}

Applying Theorem \ref{thm:mr2} to \eqref{shift} yields
\begin{equation}\label{mr u1}
\begin{aligned}
	&\sum_{q=r, q_1, q_2}\|<t>^{\beta} \partial_t u_1\|_{L_p((0, T), L_q(\mathbb R^N))}  + \|<t>^{\beta} u_1\|_{L_p((0, T), W^2_q(\mathbb R^N))} + \|<t>^{\beta} \nabla p_1\|_{L_p((0, T), L_q(\mathbb R^N))} \\
	&\enskip \le C \sum_{q=r, q_1, q_2} (\|<t>^{\beta} f(v, R)\|_{L_p((0, T), L_q(\mathbb R^N))} + \kappa \|<t>^{\beta} {\rm Div} Q\|_{L_p((0, T), L_q(\mathbb R^N))}),
\end{aligned}
\end{equation}
which combined with \eqref{esnon}, \eqref{esnon2}, \eqref{interpolation2}, \eqref{esnon3}, and \eqref{est:mr Q1},
\begin{equation}\label{n v1p1}
\begin{aligned}
	&\sum_{q=r, q_1, q_2}\|<t>^{\beta} \partial_t u_1\|_{L_p((0, T), L_q(\mathbb R^N))}  + \|<t>^{\beta} u_1\|_{L_p((0, T), W^2_q(\mathbb R^N))} \\
	& \quad + \|<t>^{\beta} \nabla p_1\|_{L_p((0, T), L_q(\mathbb R^N))} \\
	&\enskip \le C M_{\beta, \gamma} (\mathcal N_1(v)(T) + \mathcal N_2(R)(T))^2 + C \kappa M_a M_{\beta, \gamma} \left(\mathcal I + \sum^3_{k=2} (\mathcal N_1(v)(T) + \mathcal N_2(R)(T))^k \right)\\
	&\enskip \le C(1 + \kappa) M_a M_{\beta, \gamma} (\mathcal I +  \epsilon^2)
\end{aligned}
\end{equation}
for $(v, R) \in \mathcal I_{T, \epsilon}$ and $\beta \ge 0$, where we have used $0< \epsilon <1$.
Note that, since the order parameter can be estimated in $L_r(\mathbb R^N)$, the $L_r(\mathbb R^N)$-estimate for $u_1$ can also be closed.

Lemma \ref{interpolation} and the fact that
$B^{2(1-1/p)}_{q,p}(\mathbb R^N) \subset L_q(\mathbb R^N)$ for $p>1$ imply
\begin{equation}\label{sup}
\begin{aligned}
	&\|<t>^{\beta} u_1\|_{L_\infty((0, T), L_q(\mathbb R^N))}\\
 &\enskip \le C (\|u_0\|_{B^{2(1-1/p)}_{q, p}(\mathbb R^N)} + \|<t>^{\beta} \partial_t u_1\|_{L_p((0, T), L_q(\mathbb R^N))} + \|<t>^{\beta} u_1\|_{L_p((0, T), W^2_q(\mathbb R^N))})
\end{aligned}
\end{equation}
for $\beta \ge 0$,
which combined with \eqref{n v1p1}
\begin{equation}\label{est:u1 Q1}
	\mathcal N_1(u_1)(T) \le C(1 + \kappa) M_a M_{\beta, \gamma} (\mathcal I +  \epsilon^2),
\end{equation}
where $C$ is a constant depending on $N$, $p$, $\sigma$, $q_1$, $q_2$, $\mu$, $\nu$, $b$, $c$, $L$ and $\beta$.

\subsection{Analysis of compensation equations}\label{subsect:compensation}
In this subsection, we consider the problem \eqref{compensation}.
%Applying the Helmholtz projection $P$ to the first equation of \eqref{compensation}, 
%since $u_1 \in J_q(\mathbb R^N)$, we have $\partial_t u_2 -\mu \Delta u_2 = \lambda_1 u_1$, which implies that $\nabla p_2 = 0$.
%Then it is sufficient to consider
%\begin{equation}\label{Solenoidal}
%	\left\{
%	\begin{aligned}
%		&\partial_t u_2 - \mu \Delta u_2 = \lambda_1 u_1,
%		\enskip
%		{\rm div} u_2=0
%		& \quad&\text{in $\mathbb R^N \times (0, T)$}, \\
%		&u_2|_{t=0} = u_0& \quad&\text{in $\mathbb R^N$}.
%	\end{aligned}\right.
%\end{equation}
Let $\{S(t)\}_{t \ge 0}$ be the Stokes semigroup generated by $\mu \Delta$.
Since $u_0 \in B^{2(1-1/p)}_{q, p}(\mathbb R^N) \cap J_q(\mathbb R^N)$ and
$u_1 \in W^1_p((0, T), J_q(\mathbb R^N)) \cap L_p((0, T), W^2_q(\mathbb R^N)^N \cap J_q(\mathbb R^N))$ with $q = q_1, q_2$, 
Duhamel's principle yields the solution formula of 
\eqref{compensation} as follows:
\begin{align}
	u_2(t) &= S(t)u_0 + \int^t_0 S(t-s) u_1(s)\,ds
	:= u^1_2(t) + u^2_2(t), \label{Duhamel u2}\\
	\nabla p_2 &=0.\nonumber
\end{align}
\subsubsection{Estimate of $u^1_2(t)$}
Let $u_0 \in \bigcap_{q=q_1, q_2} \left(B^{2(1-1/p)}_{q, p}(\mathbb R^N)^N \cap J_q(\mathbb R^N)\right) \cap L_r(\mathbb R^N)^N$.
Applying \eqref{decay Stokes semi} with $q = q_1, q_2$ if $t > 1$, 
\eqref{mr Stokes semi} if $0<t<1$, we have
\begin{equation}\label{est:u12}
	\mathcal N_1(u_2^1)(T) \le C \mathcal I
\end{equation}
with $C=C(N, p, \sigma, q_1, q_2, \mu)$

\subsubsection{Estimate of $u^2_2(t)$}

Let
\[
	[[u_1(t)]] 
	=\|u_1(\cdot, t)\|_{L_r(\mathbb R^N)} + 
	\sum_{q=q_1, q_2} \|u_1(\cdot, t)\|_{W^2_q(\mathbb R^N)}.
\]
Set 
\[
	\widetilde {\mathcal N} (u_1)(T) = \left(\int^T_0 (<t>^{\beta} [[ u_1(t)]])^p\,dt \right)^{1/p}.
\]
Since $(v, R) \in \mathcal I_{T, \epsilon}$, \eqref{n v1p1} implies
\begin{equation}\label{est:tilde N}
	\widetilde {\mathcal N} (u_1)(T) \le C (1+\kappa) M_a M_{\beta, \gamma} (\mathcal I + \epsilon^2).
\end{equation}
In the following, we verify that $\mathcal N_1(u^2_2)(T)$ can be estimated by $\widetilde {\mathcal N} (u_1)(T)$.

\noindent
\underline{The estimates of spatial derivatives in $L_p$-$L_q$ setting}

In the case $2 \le t \le T$,
let $v_2^2 = \bar \nabla^1 \nabla u^2_2$ if $q=q_1$
and
$v_2^2 = \bar \nabla^2 u^2_2$ if $q=q_2$,
where $\bar \nabla^m f = \{D^\alpha_x f \mid |\alpha| \le m\}$.
Then
\begin{align*}
	\|v_2^2(\cdot, t)\|_{L_q(\mathbb R^N)}
	&\le 
	\left( \int^{t/2}_0 + \int^{t-1}_{t/2} + \int^t_{t-1}\right) 
	\|(\bar \nabla^1 \nabla \text{ or } \bar \nabla^2) 
	S(t-s) u_1(\cdot, s)\|_{L_q(\mathbb R^N)}\, ds\\
	&=: I_q(t) + II_q(t)+III_q(t).
\end{align*}
Let us consider estimates of $I_q(t)$, $II_q(t)$, and $III_q(t)$ by \eqref{decay Stokes semi} and \eqref{domain est}.
Set 
\[
	\ell = \frac{N}{2}\left( \frac{1}{r} - \frac{1}{q_1}\right) + \frac12.
\]
Since $q_1<q_2$, one can see that
all the decay rates used below, which are obtained by \eqref{decay Stokes semi},
are greater than or equal to $\ell$.
%In fact,
%by \eqref{condi:pq} and \eqref{decay Stokes semi} with $(p, q)=(q_1, r)$, $(q_2, r)$, 
%we have the following decay rates:
%\begin{align*}
%	&\frac{N}{2}\left(\frac{1}{r} - \frac{1}{q_1}\right) + \frac j2
%	= \frac{N}{2 (2 + \sigma)} + \frac{j}{2} \geq \ell \enskip (j=1, 2),\\
%	&\frac{N}{2}\left(\frac{1}{r} - \frac{1}{q_2}\right) + \frac{j}{2} 
%	> \frac{2N}{2 (2 + \sigma)} - \frac{N-(2+\sigma)}{2(2+\sigma)}+ \frac{j}{2} 
%	\geq \ell \enskip (j=0, 1, 2).
%\end{align*}

Since $1-p' \beta < 0$, \eqref{decay Stokes semi} furnishes that 
\begin{equation}\label{Iq(t)}
\begin{aligned}
	I_q(t)&\le C \int^{t/2}_0 (t-s)^{-\ell}[[u_1(s)]]\,ds\\
	&\le C(t/2)^{-\ell}
	\left(\int^\infty_0 <s>^{-p' \beta} \,ds \right)^{1/p'}
	\left(\int^T_0 \left(<s>^{\beta} [[u_1(s)]] \right)^p \,ds\right)^{1/p}\\
	&\le Ct^{-\ell} \widetilde {\mathcal N}(u_1)(T).
\end{aligned}
\end{equation}
%Noting that $b = (N-\sigma)/(2(2+\sigma))$ when $p=2$ and $b = N/(2(2+\sigma))$ when $p=2+\sigma$, 
%we see that %$\ell - b>1/2$ when $p=2$ and $\ell - b=1/2$ when $p=2+\sigma$, so that 
Since $1-(\ell - \beta)p<0$, we have
\begin{equation}\label{Iq}
\begin{aligned}
	\int^T_2\left(<t>^{\beta} I_q(t)\right)^p \,dt
	&\le C \int^T_2 <t>^{-(\ell - \beta)p}\,dt \enskip \widetilde {\mathcal N}(u_1)(T)^p\\
	&\le C \widetilde {\mathcal N} (u_1)(T)^p
\end{aligned}
\end{equation}
with $C=C(N, p, \sigma, q_1, q_2, \mu, \beta)$.

Note that $<t>^{\beta} \leq C <s>^{\beta}$ for $t/2 < s < t-1$, then we have
\begin{equation*}\label{I}
\begin{aligned}
	&<t>^{\beta} II_q(t) \\
	&\enskip \leq C \int^{t-1}_{t/2} (t-s)^{-\ell(1/p+1/p')} <s>^{\beta} [[u_1(s)]]\,ds\\
	&\enskip \leq C \left( \int^{t-1}_{t/2} (t-s)^{-\ell}\,ds \right)^{1/p'} 
	\left(\int^{t-1}_{t/2}  (t-s)^{-\ell} \left(<s>^{\beta} [[u_1(s)]]\right)^p\,ds\right)^{1/p}.
\end{aligned}
\end{equation*}
Since $1-\ell<0$, the first integral is bounded:
\[
	\int^{t-1}_{t/2} (t-s)^{-\ell}\,ds \le \frac{1}{\ell-1}.
\]
Then
Fubini's theorem yields that
\begin{equation}\label{IIq}
	\begin{aligned}
		\int^T_2 \left(<t>^{\beta} II_q(t)\right)^p \,dt
		&\enskip \leq C \int^T_1 \int^{2s}_{s+1} (t-s)^{-\ell}\,dt 
		\left(<s>^{\beta} [[u_1(s)]]\right)^p\,ds\\
		&\leq C \widetilde {\mathcal N} (u_1)(T)^p
	\end{aligned}
\end{equation}
with $C=C(N, p, \sigma, q_1, q_2, \mu, \beta)$.

In order to avoid the singularity when $s=t$, we use \eqref{domain est} provided by $u_1 \in L_p((0, T), W^2_q(\mathbb R^N))$, then
\begin{align*}
	III_q(t) &\leq C \int^t_{t-1} \|u_1(\cdot, s)\|_{W^2_q(\mathbb R^N)}\,ds
	\le C \int^t_{t-1} [[u_1(s)]]\,ds\\
	&\le C \left(\int^t_{t-1}\,ds \right)^{1/p'} \left(\int^t_{t-1}[[u_1(s)]]^p \,ds \right)^{1/p}
	= C \left(\int^t_{t-1}[[u_1(s)]]^p \,ds \right)^{1/p}
\end{align*}
with $C=C(N, q_1, q_2, \mu)$.
Similar to the estimate of $II_q(t)$, Fubini's theorem furnishes that
\begin{equation}\label{IIIq}
	\begin{aligned}
		\int^T_2 \left(<t>^{\beta} III_q(t)\right)^p \,dt
		\leq C \widetilde {\mathcal N} (u_1)(T)^p
	\end{aligned}
\end{equation}
with $C=C(N, p, q_1, q_2, \mu, \beta)$.

Combining \eqref{Iq}, \eqref{IIq}, and \eqref{IIIq}, we achieve that
\begin{equation}\label{pdx}
	\int^T_2 \left(<t>^{\beta} \|v^2_2(\cdot, t)\|_{L_q(\mathbb R^N)}\right)^p \,dt
	\leq C \widetilde {\mathcal N} (u_1)(T)^p
\end{equation}
with $C=C(N, p, \sigma, q_1, q_2, \mu, \beta)$.

In the case $0<t< \min \{2, T\}$,
similar to the estimate of $III_q(t)$, we use \eqref{domain est} and H\"older inequality:
\[
\begin{aligned}
	&\int^{\min \{2, T\}}_0 \left(<t>^{\beta} \|v_2^2(\cdot, t)\|_{L_q(\mathbb R^N)}\right)^p \,dt\\
	& \enskip \le C \int^{\min \{2, T\}}_0 \int^t_0 [[u_1(s)]]^p \,ds\,dt\\
	& \enskip = C \int^{\min \{2, T\}}_0 \int^t_0 <s>^{-\beta p}<s>^{\beta p} [[u_1(s)]]^p \,ds\,dt\\
	& \enskip \le C \widetilde {\mathcal N} (u_1)(T)^p,
\end{aligned}
\]
which combined \eqref{pdx}, we have
\[
	\begin{aligned}
	\int^T_0 \left(<t>^{\beta} \|v_2^2(\cdot, t)\|_{L_q(\mathbb R^N)}\right)^p \,dt
	\le C \widetilde {\mathcal N} (u_1)(T)^p,
	\end{aligned}
\]
that is, 
\begin{equation}\label{mainest:1}
	\|<t>^{\beta} \nabla u_2^2\|_{L_p((0, T), W^1_{q_1}(\mathbb R^N))} 
	+ \|<t>^{\beta} u_2^2\|_{L_p((0, T), W^2_{q_2}(\mathbb R^N))}
	\le C\widetilde {\mathcal N}(u_1)(T)
\end{equation}
with $C=C(N, p, \sigma, q_1, q_2, \mu, \beta)$.

\noindent
\underline{The estimates of the time derivatives in $L_p$-$L_q$ setting}

The formula of the time derivatives of $u_2^2(t)$ is
\[
	\partial_t u_2^2(t) = u_1(t) + \int^t_0 \partial_t S(t-s) u_1\,ds.
\]
Applying the same manner as \eqref{mainest:1} for the second term of $\partial_t u_2^2(t)$, we have
\begin{equation}\label{mainest:2}
\begin{aligned}
	\|<t>^{\beta} \partial_t u_2^2\|_{L_p((0, T), L_q(\mathbb R^N))} 
	 \leq  C\widetilde {\mathcal N}(u_1)(T)
\end{aligned}
\end{equation}
with $C=C(N, p, \sigma, q_1, q_2, \mu, \beta)$.

\noindent
\underline{The estimates in $L_\infty$-$L_q$ setting}

In the case $2 \le t \le T$, we estimate the following three terms:
\begin{align*}
	\|u_2^2(\cdot, t)\|_{L_q(\mathbb R^N)}
	&\le 
	\left( \int^{t/2}_0 + \int^{t-1}_{t/2} + \int^t_{t-1}\right) 
	\|S(t-s) u_1(\cdot, s)\|_{L_q(\mathbb R^N)}\, ds\\
	&=: I_{q, 0}(t) + II_{q, 0}(t)+III_{q, 0}(t).
\end{align*}
In the same way as \eqref{Iq(t)}, we have
\begin{equation}\label{Iq0}
	I_{q, 0}(t)
	\leq C(t/2)^{-\beta} \widetilde {\mathcal N} (u_1)(T).
\end{equation}
Similarly, we apply \eqref{decay Stokes semi} to $II_{q, 0}(t)$.
Since $\sigma(r, q) > \beta$ if $1 < p \le 2$ and $\beta < \ell - 1/p$, the following estimate holds if $1-\beta p'<0$.
\begin{equation}\label{IIq0}
\begin{aligned}
	II_{q, 0}(t)
	&\le C \int^{t-1}_{t/2} (t-s)^{-\sigma(q, r)}[[u_1(\cdot, s)]]\,ds\\
	&\le C \left(\int^{t-1}_{t/2} \left((t-s)^{-\beta} <s>^{-\beta} \right)^{p'}\,ds \right)^{1/p'} 
	\left( \int^{t-1}_{t/2} \left(<s>^{\beta} [[u_1(\cdot, s)]] \right)^p \,ds\right)^{1/p}\\
	&\le C <t/2>^{-\beta} \left( \int^{t-1}_{t/2} (t-s)^{-\beta p'} \,ds \right)^{1/p'} 
	\left(\int^{t-1}_{t/2} \left(<s>^{\beta} [[u_1(\cdot, s)]]\right)^p\,ds\right)^{1/p}\\
	&\le C<t>^{-\beta} \widetilde {\mathcal N} (u_1)(T).
\end{aligned}
\end{equation}

By \eqref{domain est} and $<t>^{\beta} \leq C<s>^{\beta}$ for $t-1<s<t$, we have
\begin{equation}\label{IIIq0}
\begin{aligned}
	III_{q, 0}(t) 
	&\leq C \int^t_{t-1} [[u_1(\cdot, s)]]\,ds\leq  C<t>^{-\beta} \int^t_{t-1}<s>^{\beta} [[u_1(\cdot, s)]]\,ds\\
	&\leq C <t>^{-\beta} \left( \int^t_{t-1} \,ds \right)^{1/p'} 
	\left(\int^t_{t-1} \left(<s>^{\beta} [[u_1(\cdot, s)]]\right)^p\,ds\right)^{1/p}\\
	&\leq C<t>^{-\beta}  \widetilde {\mathcal N} (u_1)(T).
	\end{aligned}
\end{equation}

Combining \eqref{Iq0}, \eqref{IIq0}, and \eqref{IIIq0},
we have
\begin{equation}\label{mainest:3}
	\|<t>^{\beta} u_2^2\|_{L_\infty((0, T), L_q(\mathbb R^N))}
	\leq C \widetilde {\mathcal N} (u_1)(T)
\end{equation}
with $C=C(N, p, \sigma, q_1, q_2, \mu, \beta)$.

Therefore, \eqref{est:u12}, \eqref{mainest:1}, \eqref{mainest:2}, and \eqref{mainest:3},
yield that
\begin{equation}\label{mr u2}
	\mathcal N_1(u_2)(T) \leq C(\mathcal I + \widetilde{\mathcal N} (u_1)(T)),
\end{equation}
which combined with \eqref{est:tilde N}, we arrive at
\begin{equation}\label{est:u2}
	\mathcal N_1(u_2)(T) \leq C M_a M_{\beta, \gamma} (\mathcal I +  \epsilon^2)
 \end{equation}
with $C=C(N, p, \sigma, q_1, q_2, \mu, b, c, L, \beta)$.

\subsection{Conclusion}
 
Recall that $u = u_1 + u_2$, where $u_1$ soves the time-shifted Stokes equation \eqref{shift} and $u_2$ solves the compensation equation \eqref{compensation}.
The estimate for $u_1$ is given by \eqref{est:u1 Q1}, while the estimate for $u_2$ follows from \eqref{est:u2}. Combining these estimates with \eqref{est:mr Q2} for $Q$, we obtain
\begin{equation}\label{iteration}
	\mathcal N_1(u)(T) + \mathcal N_2(Q)(T) \le C(1 + \kappa) M_a M_{\beta, \gamma} (\mathcal I +  \epsilon^2)
\end{equation} 
with $C=C(N, p, \sigma, q_1, q_2, \mu, \nu, b, c, L, \beta)$.

Assume that $\mathcal I \le \epsilon^2$. Then we have
	$\mathcal N_1(u)(T) + \mathcal N_2(Q)(T) \le C (1 + \kappa) M_a M_{\beta, \gamma} \epsilon^2$
with some constant $C$ independent of $\epsilon$.  
Therefore, 
choosing $\epsilon>0$ so small that $C(1 + \kappa) M_a M_{\beta, \gamma} \epsilon <1$,
we have 
\begin{equation}\label{es global}
	\mathcal N_1(u)(T) + \mathcal N_2(Q)(T) \le \epsilon.
\end{equation}
Define a map $\Phi$ acting on $(v, R) 
\in \mathcal I_{T, \epsilon}$ by $\Phi(v, R) = (u, Q)$, 
and then $\Phi$ is the map from $\mathcal I_{T, \epsilon}$ into itself.
Considering the difference
$\Phi(u_1, Q_1) - \Phi(u_2, Q_2)$
for $(u_i, Q_i) \in \mathcal I_{T, \epsilon}$ $(i = 1, 2)$,
employing the same argument as in the proof of \eqref{es global}
and choosing $\epsilon > 0$
smaller if necessary,
we see that $\Phi$ is a contraction map on $\mathcal I_{T, \epsilon}$,
and therefore there exists a fixed point $(u, Q) \in \mathcal I_{T, \epsilon}$.

Let $p_1$ and $p_2$ be the pressures corresponding to the solutions of \eqref{shift} with $(v, R) = (u, Q)$ and \eqref{compensation}, respectively. 
Here, the existence of $p_1$ and $p_2$ is provided by the unique solvability of the weak Dirichlet-Neumann problem.
Set $p = p_1 + p_2$.
Since $p_1$ and $p_2$ are uniquely determined up to additive function of time, so is $p$.
Then we see that $(u, Q, p)$ satisfies \eqref{nonlinear}.

In addition, since $\nabla p_2 = 0$, we have $\nabla p = \nabla p_1$.
Therefore, \eqref{mr u1}, together with \eqref{es global}, yields that
\begin{align*}
	\|<t>^{\beta} \nabla p\|_{L_p((0, T), L_q(\mathbb R^N))} & \le C(\|<t>^{\beta} f(u, Q)\|_{L_p((0, T), L_q(\mathbb R^N))} + \kappa \|<t>^{\beta} {\rm Div} Q\|_{L_p((0, T), L_q(\mathbb R^N))})\\
	&\le C(1+\kappa)\epsilon,
\end{align*}
where a positive constant $C$ is independent of $\kappa$, $\epsilon$, and $T$. 
	
The uniqueness of $(u, Q)$ in $\mathcal I_{T, \epsilon}$ follows immediately from the contraction mapping principle,
which completes the proof of Theorem \ref{global}.

%\begin{remark}\label{rem:pressure}
%We mention the unique existence and the estimate of the pressure.
%Now, we have constructed $(u, Q)$ satisfying 
%\begin{equation}\label{nonlinear2}
%\left\{
%	\begin{aligned}
%		&\partial_t u - \mu \Delta u + \nabla p = f(u, Q) + \kappa {\rm Div} Q,
%		\enskip
%		{\rm div} u=0
%		& \quad&\text{in $\mathbb R^N \times (0, T)$}, \\
%		&\partial_t Q -\Delta Q + aQ
%		=G(u, Q) & \quad&\text{in $\mathbb R^N \times (0, T)$}, \\
%		&(u, Q)|_{t=0} = (u_0, Q_0)& \quad&\text{in $\mathbb R^N$}
%	\end{aligned}\right.
%\end{equation}
%with \eqref{es global}.
%Let $q = q_1, q_2$.
%Since $u \in J_q(\mathbb R^N)$, we note that 
%\[
%	(\Delta u, \nabla \varphi) = (\nabla {\rm div}u, \nabla \varphi) = 0
%\]
%and $(\partial_t u, \nabla \varphi) =0$
%for any $\varphi \in \widehat H^1_{q'}(\mathbb R^N)$.
%Then the first equation of \eqref{nonlinear2} implies that
%\begin{equation}\label{wDN}
%	(\nabla p, \nabla \varphi) = (f(u, Q) + \kappa {\rm Div}Q, \nabla \varphi)
%\end{equation}
%for any $\varphi \in \widehat H^1_{q'}(\mathbb R^N)$.
%The unique solvability of the weak Dirichlet Neumann problem furnishes that there exists a unique solution $p \in \widehat H^1_q(\mathbb R^N)$ of \eqref{wDN}.
%Furthermore, it holds that
%\begin{align*}
%	\|<t>^{\beta} \nabla p\|_{L_p((0, T), L_q(\mathbb R^N))} & \le C(\|<t>^{\beta} f(u, Q)\|_{L_p((0, T), L_q(\mathbb R^N))} + \kappa \|<t>^{\beta} {\rm Div} Q\|_{L_p((0, T), L_q(\mathbb R^N))})\\
%	&\le C(1+\kappa)\epsilon.
%\end{align*}
%\end{remark}

\begin{remark}
Recall that $M_a = 1+a+a^{-1}$.
Note that $0< \gamma < a/2$.
If $a$ is sufficiently small, $ M_a \le 3 a^{-1}$ for $1<p\le 2$ and $M_{\beta, \gamma} = (\beta/e)^\beta e^\gamma \gamma^{-\beta}$.
In this case, we choose $\epsilon>0$ such that $\epsilon < C a \gamma^\beta (1 + \kappa)^{-1} <C a^{1 + \beta} (1 + \kappa)^{-1}$, which implies that the initial data gets small as $a$ goes to $0$.
Similarly, $\kappa$ is sufficiently large, we should choose $\epsilon>0$ such that $\epsilon < C M_a^{-1} M_{\beta, \gamma}^{-1} (1 + \kappa)^{-1}$. 
Thus, the admissible size of the initial data shrinks as $\kappa \to \infty$.
\end{remark}

\section{Global well-posedness for $a>0$ and $p > 2$}\label{sec:global a>0}
In this section, we prove Theorem \ref{global a>0}.
We decompose \eqref{nonlinear} into the following two equations:
\begin{equation}\label{eq:Q1}
	\left\{
	\begin{aligned}
		&\partial_t Q -\nu \Delta Q + a Q
		=G(u, Q) & \quad&\text{in $\mathbb R^N \times (0, T)$}, \\
		&Q|_{t=0} = Q_0& \quad&\text{in $\mathbb R^N$},
	\end{aligned}\right.
\end{equation}
\begin{equation}\label{eq:u}
	\left\{
	\begin{aligned}
		&\partial_t u  - \mu \Delta u + \nabla p =-\kappa {\rm Div} Q + f(u, Q),
		\enskip
		{\rm div} u=0
		& \quad&\text{in $\mathbb R^N \times (0, T)$}, \\
		&u|_{t=0} = u_0& \quad&\text{in $\mathbb R^N$}.
	\end{aligned}\right.
\end{equation}
Recall that $\ell_1 = \frac{N}{2 q_1} - \delta$, $\ell_2 = \frac{N}{q_1} - \frac{N}{2 q_2} - \delta$, and
\[
\begin{aligned}	
	%[v]_{q, \ell, (\alpha, \beta)} &= \sup_{\alpha < t < \beta} <t>^\ell \|v(\cdot, t)\|_{L_q(\mathbb R^N)}, \quad [v]_{q, \ell, T} = [v]_{q, \ell, (0, T)},\\
	\mathcal L_1 (u)(T)
	&=[u]_{\infty, \frac{N}{q_1}, T} + [\nabla u]_{\infty, \frac{N}{q_1}+\frac12, T} + [u]_{q_1, \frac{N}{2q_1}, T} + [\nabla u]_{q_1, \frac{N}{2q_1}+\frac12, T} \\
	&\enskip + [u]_{q_2, \frac{N}{q_1}-\frac{N}{2q_2}, T} + [\nabla u]_{q_2, \frac{N}{q_1}-\frac{N}{2q_2}+\frac12, T} \\ 
	& \enskip + \sum^2_{i=1} (\|<t>^{\ell_i} \partial_t u\|_{L_p((0, T), L_{q_i}(\mathbb R^N))} + \|<t>^{\ell_i} u\|_{L_p((0, T), W^2_{q_i}(\mathbb R^N))}),\\
	\mathcal L_2 (Q)(T)
	&=\sum_{q=q_1/2, q_1, q_2} 
	\big(\|e^{\gamma t} Q\|_{L_\infty((0, T), W^1_q(\mathbb R^N))}
	+ \|e^{\gamma t} \partial_t  Q\|_{L_p((0, T), W^1_q(\mathbb R^N))}\\
	&\enskip + \|e^{\gamma t} Q\|_{L_p((0, T), W^3_q(\mathbb R^N))}\big) + \|e^{\gamma t} Q\|_{L_\infty((0, T), W^1_\infty(\mathbb R^N))}.
\end{aligned}
\]
Set
\[
	\mathcal L(u, Q)(T) = \mathcal L_1(u)(T) + \mathcal L_2(Q)(T).
\]

As in the case $1 < p \le 2$, treating the nonlinear terms on the right-hand sides as given functions, a global solution can be constructed by the Banach fixed-point argument; hence, we omit the details. 
After obtaining a fixed point $(u, Q)$, the pressure $p$ can be recovered from the unique solvability of the weak Dirichlet-Neumann problem, as in the case $1 < p \le 2$.
Furthermore, the maximal regularity estimate \eqref{est:high p>2} yields the estimate for $\nabla p$.
Therefore, it suffices to establish
\begin{equation}\label{apriori p>2}
	\mathcal L (u, Q)(T) \le C \max\{M_\gamma, M_{\ell_i, \gamma}\} M_a (1 + \kappa) \left(\mathcal I + \mathcal L (u, Q)(T)^2 + \mathcal L (u, Q)(T)^3 \right),
\end{equation}
%where $C_a = (1+a)^2 \max\{1, a^{-1/p}, a^{-1/(2p)}\}$ and $\widetilde C_a = \max\{1, a^{-1/2}, a^{-1}\}$, defined in Section \ref{sec:Q small p}, and 
where $M_\gamma$ is a constant that depend on $\gamma$ and will be defined below, $M_{\ell_i, \gamma}$ is defined in \eqref{M gamma}, $M_a = 1+a+a^{-1}$, and $C$ is independent of $T$, $a$, and $\kappa$.
Throughout what follows, $C$ denotes a positive constant independent of $T$, $a$, and $\kappa$.

\subsection{Analysis of the equation for the order parameter tensor}
Let us consider \eqref{eq:Q1}.
In the same manner as in the proof of \eqref{est:mr Q1}, we have
\begin{equation}\label{est:mr Q3}
\begin{aligned}
	&\sum_{q=q_1/2, q_1, q_2}\|e^{\gamma t} \partial_t Q\|_{L_p((0, T), W^1_q(\mathbb R^N))}  + \|e^{\gamma t} Q\|_{L_p((0, T), W^3_q(\mathbb R^N))} \\
	&\enskip \le C M_a \sum_{q=q_1/2, q_1, q_2}(\|Q_0\|_{B^{3-2/p}_{q, p}(\mathbb R^N)} + \|e^{\gamma t} G(u, Q)\|_{L_p((0, T), W^1_q(\mathbb R^N))})\\
	&\enskip \le C M_a \left(\mathcal I + \mathcal L (u, Q)(T)^2 + \mathcal L (u, Q)(T)^3\right).
\end{aligned}
\end{equation}
Since the condition $2/p + N/q_2 <1$ yields 
\[
	B^{3-2/p}_{q_2, p} \hookrightarrow W^1_\infty(\mathbb R^N),
\]
Lemma \ref{interpolation} furnishes that
\begin{equation}\label{sup sup Q}
\begin{aligned}
	&\|e^{\gamma t} Q\|_{L_\infty((0, T), W^1_\infty(\mathbb R^N))} \\
	&\enskip \le C (\|Q_0\|_{B^{3-2/p}_{q_2, p}(\mathbb R^N)} + \|e^{\gamma t} \partial_t Q\|_{L_p((0, T), W^1_{q_2}(\mathbb R^N))}  + \|e^{\gamma t} Q\|_{L_p((0, T), W^3_{q_2}(\mathbb R^N))}).
\end{aligned}
\end{equation}
Since 
\eqref{sup Q} also holds in the case $p>2$, we have
\begin{equation}\label{est:mr Q4}
	\mathcal L_2(Q)(T) \le C M_a \left(\mathcal I + \mathcal L (u, Q)(T)^2 + \mathcal L (u, Q)(T)^3 \right).
\end{equation}

\subsection{Decay estimates of $u$}\label{sec:decay u p>2}
Let us consider the Stokes equation \eqref{eq:u}.
Let $\{S(t)\}_{t \ge 0}$ be the Stokes semigroup generated by $\mu \Delta$, and let $P$ be the Helmholtz projection. 
Duhamel's principle implies that
\begin{equation}\label{Duhamel u}
	u(t) = S(t) u_0 + \int^t_0 S(t-s)Pf(u(s), Q(s))\,ds - \kappa \int^t_0 S(t-s) P {\rm Div}Q(s)\,ds
\end{equation}
for $u_0 \in J_q(\mathbb R^N)$. Let $t>2$.
Let $j = 0, 1$. Then
applying \eqref{decay Stokes semi} with $(r, q)=(q_1/2, q_1)$ for $2<q_1$ to
the Duhamel term associated with the active coupling over $(0, t/2)$ yields
\begin{align*}
	\left \| \nabla^j \int^{t/2}_0 S(t-s) P{\rm Div}Q(s)\,ds \right\|_{L_{q_1}(\mathbb R^N)} 
	&\le C\int^{t/2}_0 (t-s)^{-\frac{N}{2q_1}-\frac{j}{2}} \|\nabla Q(s)\|_{L_{q_1/2}(\mathbb R^N)}\,ds\\
	&\le C t^{-\frac{N}{2q_1}-\frac{j}{2}} \left(\int^{t/2}_0 e^{-\gamma s p'}\,ds \right)^{1/p'} \|e^{\gamma s} \nabla Q\|_{L_p((0, T), L_{q_1/2}(\mathbb R^N))}\\
	&\le C \gamma^{-1} t^{-\frac{N}{2q_1}-\frac{j}{2}}\|e^{\gamma s} \nabla Q\|_{L_p((0, T), L_{q_1/2}(\mathbb R^N))}.
\end{align*}
For the integral over $(t/2, t)$,
\eqref{decay Stokes semi} with $(r, q)=(q_1, q_1)$ yields that
\begin{align*}
	\left \| \nabla^j \int^t_{t/2} S(t-s) P{\rm Div}Q(s)\,ds \right\|_{L_{q_1}(\mathbb R^N)} 
	&\le C\int^t_{t/2} (t-s)^{-\frac{j}{2}} \|\nabla Q(s)\|_{L_{q_1}(\mathbb R^N)}\,ds\\
	&\le C e^{-\gamma \frac{t}{2}}  \left(\int^t_{t/2} (t-s)^{-\frac{j}{2}p'}ds \right)^{1/p'} \|e^{\gamma s} \nabla Q\|_{L_p((0, T), L_{q_1}(\mathbb R^N))}\\
	&\le C \gamma^{- \left(\frac{1}{p'} + \frac{N}{2q_1}\right)} t^{- \frac{N}{2q_1} -\frac{j}{2}} \|e^{\gamma s} \nabla Q\|_{L_p((0, T), L_{q_1}(\mathbb R^N))},
\end{align*}
where we have used $p>2$.
Therefore, we have
\begin{equation}\label{D active q1 p>2}
\begin{aligned}
	&\left \| \nabla^j \int^t_0 S(t-s) P{\rm Div}Q(s)\,ds \right\|_{L_{q_1}(\mathbb R^N)} \\
	&\enskip \le C \max\{\gamma^{-1}, \gamma^{- \left(\frac{1}{p'} + \frac{N}{2q_1}\right)}\} t^{-\frac{N}{2q_1}-\frac{j}{2}} (\|e^{\gamma s} \nabla Q\|_{L_p((0, T), L_{q_1/2}(\mathbb R^N))} + \|e^{\gamma s} \nabla Q\|_{L_p((0, T), L_{q_1}(\mathbb R^N))}).
\end{aligned}
\end{equation}
Similarly, \eqref{decay Stokes semi} with $(r, q)=(q_1/2, q_2)$ and $(r, q)=(q_2, q_2)$ yields that
\begin{equation}\label{D active q2 p>2}
\begin{aligned}
	&\left \| \nabla^j \int^t_0 S(t-s) P{\rm Div}Q(s)\,ds \right\|_{L_{q_2}(\mathbb R^N)}\\ 
	&\enskip \le C \max\{\gamma^{-1}, \gamma^{- \left(\frac{1}{p'} + \frac{N}{q_1} - \frac{N}{2q_2}\right)}\}\\
	&\quad  t^{-\frac{N}{q_1}+\frac{N}{2q_2}-\frac{j}{2}} (\|e^{\gamma s} \nabla Q\|_{L_p((0, T), L_{q_1/2}(\mathbb R^N))} + \|e^{\gamma s} \nabla Q\|_{L_p((0, T), L_{q_2}(\mathbb R^N))}),
\end{aligned}
\end{equation}
and it also follows from \eqref{decay Stokes semi} with $(r, q)=(q_1/2, \infty)$ and $(r, q)=(q_2, \infty)$ that
\begin{equation}\label{D active qinfty p>2}
\begin{aligned}
	&\left \| \nabla^j \int^t_0 S(t-s) P{\rm Div}Q(s)\,ds \right\|_{L_{\infty}(\mathbb R^N)}\\ 
	&\enskip \le C \max\{\gamma^{-1}, \gamma^{- \left(\frac{1}{p'} + \frac{N}{q_1}\right)}\}  t^{-\frac{N}{q_1}-\frac{j}{2}} (\|e^{\gamma s} \nabla Q\|_{L_p((0, T), L_{q_1/2}(\mathbb R^N))} + \|e^{\gamma s} \nabla Q\|_{L_p((0, T), L_{q_2}(\mathbb R^N))}).
\end{aligned}
\end{equation}

We next estimate the Duhamel term associated with the nonlinear term $f(u, Q)$. The nonlinearities involving only $u$ decay polynomially in time, whereas those involving $Q$ inherit the exponential decay of $Q$. Namely, for $0<t<T$ and almost every $s \in (0, t)$,
\begin{align}
	\|(u(s) \cdot \nabla) u(s)\|_{L_{q_1/2}(\mathbb R^N)} 
	&\le C <s>^{-\frac{N}{q_1} - \frac12} [u]_{q_1, \frac{N}{2q_1}, t} [\nabla u]_{q_1, \frac{N}{2q_1}+\frac12, t}, \nonumber\\
	\|(u(s) \cdot \nabla) u(s)\|_{L_{q_1}(\mathbb R^N)} 
	&\le C <s>^{-\frac{3N}{2q_1} - \frac12}[u]_{\infty, \frac{N}{q_1}, t} [\nabla u]_{q_1, \frac{N}{2q_1}+\frac12, t}, \label{est:f5}\\
	\|(u(s) \cdot \nabla) u(s)\|_{L_{q_2}(\mathbb R^N)} 
	&\le C <s>^{-\frac{2N}{q_1} + \frac{N}{2q_2} - \frac12} [u]_{\infty, \frac{N}{q_1}, t} [\nabla u]_{q_2, \frac{N}{q_1}-\frac{N}{2q_2}+\frac12, t}, \nonumber\\
	\|(\nabla^2 Q(s)) \nabla Q(s)\|_{L_{q_1/2}(\mathbb R^N)}
	&\le C e^{-2\gamma s} \|e^{\gamma t} \nabla Q\|_{L_\infty((0, T), L_{q_1}(\mathbb R^N))} e^{\gamma s}\|\nabla^2 Q(s)\|_{L_{q_1}(\mathbb R^N)}, \nonumber\\
	\|(\nabla^2 Q(s)) \nabla Q(s)\|_{L_{q_i}(\mathbb R^N)}
	&\le C e^{-2\gamma s} \|e^{\gamma t} \nabla Q\|_{L_\infty((0, T), L_\infty(\mathbb R^N))} e^{\gamma s}\|\nabla^2 Q(s)\|_{L_{q_i}(\mathbb R^N)}, \label{est:f6}\\
	\|(\nabla^3 Q(s)) Q(s)\|_{L_{q_1/2}(\mathbb R^N)}
	&\le C e^{-2\gamma s} \|e^{\gamma t} Q\|_{L_\infty((0, T), L_{q_1}(\mathbb R^N))} e^{\gamma s}\|\nabla^3 Q(s)\|_{L_{q_1}(\mathbb R^N)},\nonumber\\
	\|(\nabla^3 Q(s)) Q(s)\|_{L_{q_i}(\mathbb R^N)}
	&\le C e^{-2\gamma s} \|e^{\gamma t} Q\|_{L_\infty((0, T), L_\infty(\mathbb R^N))} e^{\gamma s}\|\nabla^3 Q(s)\|_{L_{q_i}(\mathbb R^N)}\label{est:f7}
\end{align}
for $i=1, 2$.
For instance, we consider the estimates $(u \cdot \nabla) u$ in $L_\infty(\mathbb R^N)$.
Applying \eqref{decay Stokes semi} with $(r, q)=(q_1/2, \infty)$, we have
\begin{equation}\label{D u nabla u p>2}
\begin{aligned}
	&\left \| \nabla^j \int^{t/2}_0 S(t-s) P(u \cdot \nabla) u \,ds \right\|_{L_{\infty}(\mathbb R^N)}\\ 
	&\enskip \le C\int^{t/2}_0 (t-s)^{-\frac{N}{q_1}-\frac{j}{2}}<s>^{-\frac{N}{q_1} - \frac12} \,ds  [u]_{q_1, \frac{N}{2q_1}, t} [\nabla u]_{q_1, \frac{N}{2q_1}+\frac12, t}\\
	&\enskip \le C t^{-\frac{N}{q_1} - \frac{j}{2}} [u]_{q_1, \frac{N}{2q_1}, t} [\nabla u]_{q_1, \frac{N}{2q_1} + \frac12, t}
\end{aligned}
\end{equation}
where we have used $1-N/q_1-1/2 < 1$, which follows from $q_1 < N$.
For the integral over $(t/2, t)$, \eqref{decay Stokes semi} with $(r, q)=(q_2, \infty)$ yields that
\begin{align*}
	&\left \| \nabla^j \int^t_{t/2} S(t-s) P(u \cdot \nabla) u \,ds \right\|_{L_{\infty}(\mathbb R^N)}\\ 
	&\enskip \le C \int^t_{t/2} (t-s)^{-\frac{N}{2q_2}-\frac{j}{2}}<s>^{-\frac{2N}{q_1} + \frac{N}{2q_2} - \frac12} \,ds [u]_{\infty, \frac{N}{q_1}, t} [\nabla u]_{q_2, \frac{N}{q_1}-\frac{N}{2q_2}+\frac12, t}.
\end{align*}
Since $t/2 \le s$, $1-N/2q_2-j/2>0$ provided by $N<q_2$, and $q_1 < N$, we have
\begin{align*}
	\int^t_{t/2} (t-s)^{-\frac{N}{2q_2}-\frac{j}{2}}<s>^{-\frac{2N}{q_1} + \frac{N}{2q_2} - \frac12} \,ds
	&\le C t^{-\frac{2N}{q_1} + \frac{N}{2q_2} - \frac12} \int^t_{t/2} (t-s)^{-\frac{N}{2q_2}-\frac{j}{2}} \,ds\\
	&\le C t^{-\frac{2N}{q_1} + \frac{N}{2q_2} - \frac12 + 1-\frac{N}{2q_2}-\frac{j}{2}}
	= C t^{-\frac{N}{q_1} -\frac{j}{2} + \frac12 -\frac{N}{q_1}}\\
	&\le C t^{-\frac{N}{q_1}-\frac{j}{2}},	
\end{align*}
so that
\[
	\left \| \nabla^j \int^t_{t/2} S(t-s) P(u \cdot \nabla) u \,ds \right\|_{L_{\infty}(\mathbb R^N)} 
	\le C t^{-\frac{N}{q_1}-\frac{j}{2} } [u]_{\infty, \frac{N}{q_1}, t} [\nabla u]_{q_2, \frac{N}{q_1}-\frac{N}{2q_2}+\frac12, t},
\]
which combined with \eqref{D u nabla u p>2}, furnishes that
\[
\begin{aligned}
	&\left \| \nabla^j \int^t_0 S(t-s) P(u \cdot \nabla) u \,ds \right\|_{L_{\infty}(\mathbb R^N)}\\ 
	&\enskip \le C t^{-\frac{N}{q_1}-\frac{j}{2}} ([u]_{q_1, \frac{N}{2q_1}, t} [\nabla u]_{q_1, \frac{N}{2q_1}+\frac12, t} + [u]_{\infty, \frac{N}{q_1}, t} [\nabla u]_{q_2, \frac{N}{q_1}-\frac{N}{2q_2}+\frac12, t}).
\end{aligned}
\]
Similarly, we obtain the estimates in $L_{q_i}(\mathbb R^N)$ for $i=1, 2$.
The Duhamel terms associated with the nonlinearities involving $Q$ can be estimated in a similar manner to the active coupling term, using the exponential decay of $Q$. 
For the integral over $(t/2, t)$, we also use
\[
	\left(\frac{N}{2q_2}+\frac{j}{2}\right)p'<1
\]
for $i=1, 2$,
which follows from the assumption
\[
	\frac{2}{p}+\frac{N}{q_2}<1.
\]
Let 
\[
	M_\gamma = \max\{1, \gamma^{-1}, \gamma^{- \left(\frac{1}{p'} + \frac{N}{2q_1}\right)}, \gamma^{- \left(\frac{1}{p'} + \frac{N}{q_1} - \frac{N}{2q_2}\right)}, \gamma^{- \left(\frac{1}{p'} + \frac{N}{q_1}\right)}\}.
\]
Consequently, we obtain
we have
\begin{equation}\label{D non}
\begin{aligned}
	\left \| \nabla^j \int^t_0 S(t-s) Pf(u, Q) \,ds \right\|_{L_{\infty}(\mathbb R^N)} 
	&\le C M_\gamma t^{-\frac{N}{q_1}-\frac{j}{2}} (E_0(T) + E_2(T)),\\
	\left \| \nabla^j \int^t_0 S(t-s) Pf(u, Q) \,ds \right\|_{L_{q_1}(\mathbb R^N)} 
	&\le C M_\gamma t^{-\frac{N}{2q_1}-\frac{j}{2}} (E_0(T) + E_1(T)),\\
	\left \| \nabla^j \int^t_0 S(t-s) Pf(u, Q) \,ds \right\|_{L_{q_2}(\mathbb R^N)} 
	&\le C M_\gamma t^{-\frac{N}{q_1}+\frac{N}{2q_2}-\frac{j}{2}} (E_0(T) + E_2(T))
\end{aligned}
\end{equation}
for $T>2$,
where we have set
\begin{align*}
	E_0(T) &= [u]_{q_1, \frac{N}{2q_1}, T} [\nabla u]_{q_1, \frac{N}{2q_1}+\frac12, T} + \sum^1_{j=0} \|e^{\gamma s}\nabla^j Q\|_{L_\infty((0, T), L_{q_1}(\mathbb R^N))} \|e^{\gamma s} Q\|_{L_p((0, T), W^3_{q_1}(\mathbb R^N))},\\
	E_1(T) &= [u]_{\infty, \frac{N}{q_1}, T} [\nabla u]_{q_1, \frac{N}{2q_1}+\frac12, T} + \sum^1_{j=0} \|e^{\gamma s}\nabla^j Q\|_{L_\infty((0, T), L_{\infty}(\mathbb R^N))}\|e^{\gamma s} Q\|_{L_p((0, T), W^3_{q_1}(\mathbb R^N))},\\
	E_2(T) &= [u]_{\infty, \frac{N}{q_1}, T} [\nabla u]_{q_2, \frac{N}{q_1}-\frac{N}{2q_2}+\frac12, T} + \sum^1_{j=0} \|e^{\gamma s}\nabla^j Q\|_{L_\infty((0, T), L_{\infty}(\mathbb R^N))}\|e^{\gamma s} Q\|_{L_p((0, T), W^3_{q_2}(\mathbb R^N))}.
\end{align*}
Combining \eqref{D active q1 p>2}, \eqref{D active q2 p>2}, \eqref{D active qinfty p>2}, and \eqref{D non}, yield that
\[
\begin{aligned}
	&[u]_{\infty, \frac{N}{q_1}, (2, T)} + [\nabla u]_{\infty, \frac{N}{q_1}+\frac12, (2, T)}\\
	& \enskip \le C M_\gamma \left(\|u_0\|_{L_{q_1/2}(\mathbb R^N)} + E_0(T) + E_2(T) + \kappa \sum_{q=q_1/2, q_2}\|e^{\gamma s} \nabla Q\|_{L_p((0, T), L_q(\mathbb R^N))}\right),\\
	&[u]_{q_1, \frac{N}{2q_1}, (2, T)} + [\nabla u]_{q_1, \frac{N}{2q_1}+\frac12, (2, T)}\\
	& \enskip \le C M_\gamma \left(\|u_0\|_{L_{q_1/2}(\mathbb R^N)} + E_0(T) + E_1(T) + \kappa \sum_{q=q_1/2, q_1}\|e^{\gamma s} \nabla Q\|_{L_p((0, T), L_q(\mathbb R^N))}\right),\\
	&[u]_{q_2, \frac{N}{q_1}-\frac{N}{2q_2}, (2, T)} + [\nabla u]_{q_2, \frac{N}{q_1}-\frac{N}{2q_2}+\frac12, (2, T)}\\
	& \enskip \le C M_\gamma \left(\|u_0\|_{L_{q_1/2}(\mathbb R^N)} + E_0(T) + E_2(T) + \kappa \sum_{q=q_1/2, q_2}\|e^{\gamma s} \nabla Q\|_{L_p((0, T), L_q(\mathbb R^N))}\right).
\end{aligned}
\]
For the short-time interval $(0, \min\{2, T\})$, the required estimates for $u$ follow from the maximal regularity estimates on the finite time interval and Lemma \ref{interpolation}.
Indeed, the conditions $p>2$ and $2/p + N/q_2 <1$ imply 
\[
	B^{2(1-1/p)}_{q_i, p} \hookrightarrow W^1_{q_i}(\mathbb R^N)~(i=1, 2), \quad B^{2(1-1/p)}_{q_2, p} \hookrightarrow W^1_\infty(\mathbb R^N),
\]
respectively.
Note that if $T \le 2$, these short-time estimates cover the entire interval $(0, T)$.
Combining the short-time and long-time estimates, we obtain, for any $T>0$,
\begin{equation}\label{decay u p>2}
\begin{aligned}
%	&[u]_{\infty, \frac{N}{q_1}, T} + [\nabla u]_{\infty, \frac{N}{q_1}+\frac12, (2, T)}\\
%	& \enskip \le C \left(\|u_0\|_{B^{2(1-1/p)}_{q_2, p}} + \|u_0\|_{L_{q_1/2}(\mathbb R^N)} + E_0(T) + E_2(T) + \kappa \sum_{q=q_1/2, q_2}\|e^{\gamma s} \nabla Q\|_{L_p((0, T), L_q(\mathbb R^N))}\right),\\
%	&[u]_{q_1, \frac{N}{2q_1}, T} + [\nabla u]_{q_1, \frac{N}{2q_1}+\frac12, (2, T)}\\
%	& \enskip \le C \left(\|u_0\|_{B^{2(1-1/p)}_{q_1, p}} + \|u_0\|_{L_{q_1/2}(\mathbb R^N)} + E_0(T) + E_1(T) + \kappa \sum_{q=q_1/2, q_1}\|e^{\gamma s} \nabla Q\|_{L_p((0, T), L_q(\mathbb R^N))}\right),\\
%	&[u]_{q_2, \frac{N}{q_1}-\frac{N}{2q_2}, T} + [\nabla u]_{q_2, \frac{N}{q_1}-\frac{N}{2q_2}+\frac12, (2, T)}\\
%	& \enskip \le C \left(\|u_0\|_{B^{2(1-1/p)}_{q_2, p}} + \|u_0\|_{L_{q_1/2}(\mathbb R^N)} + E_0(T) + E_2(T) + \kappa \sum_{q=q_1/2, q_2}\|e^{\gamma s} \nabla Q\|_{L_p((0, T), L_q(\mathbb R^N))}\right).
	&[u]_{\infty, \frac{N}{q_1}, T} + [\nabla u]_{\infty, \frac{N}{q_1}+\frac12, T} + [u]_{q_1, \frac{N}{2q_1}, T} + [\nabla u]_{q_1, \frac{N}{2q_1}+\frac12, T} \\
	&+ [u]_{q_2, \frac{N}{q_1}-\frac{N}{2q_2}, T} + [\nabla u]_{q_2, \frac{N}{q_1}-\frac{N}{2q_2}+\frac12, T}\\
	& \enskip \le C M_\gamma \left(\mathcal I + \mathcal L_1(u)(T) ^2 + \mathcal L_2(Q)(T) ^2 + \kappa \mathcal L_2(Q)(T) \right).
\end{aligned}
\end{equation}

\subsection{Weighted maximal regularity estimates of $u$}
Let $i=1, 2$.
Since $<t>^{\ell_i} u$ and $<t>^{\ell_i} p$ satisfy the shifted Stokes equation:
\[
	\left\{
	\begin{aligned}
		&\partial_t (<t>^{\ell_i} u) + <t>^{\ell_i} u - \mu \Delta <t>^{\ell_i} u + \nabla <t>^{\ell_i} p \\
		& \enskip = <t>^{\ell_i} f(u, Q) - \kappa <t>^{\ell_i} {\rm Div} Q + <t>^{\ell_i} u + (\partial_t <t>^{\ell_i}) u & \quad&\text{in $\mathbb R^N \times (0, T)$}, \\
		&{\rm div} <t>^{\ell_i} u=0
		& \quad&\text{in $\mathbb R^N \times (0, T)$}, \\
%		&\partial_t Q -\Delta Q + aQ
%		=G & \quad&\text{in $\mathbb R^N \times (0, T)$}, \\
		&<t>^{\ell_i} u|_{t=0} = u_0& \quad&\text{in $\mathbb R^N$}.
	\end{aligned}\right.
\]
Theorem \ref{thm:mr Stokes full} implies that
\begin{equation}\label{est:high p>2}
\begin{aligned}
	&\|<t>^{\ell_i} \partial_t u\|_{L_p((0, T), L_{q_i}(\mathbb R^N))} + \|<t>^{\ell_i} u\|_{L_p((0, T), W^2_{q_i}(\mathbb R^N))} + \|<t>^{\ell_i} \nabla p\|_{L_p((0, T), L_{q_i}(\mathbb R^N))} \\
	&\enskip \le C (\|u_0\|_{B^{2(1-1/p)}_{q_i, p}} + \|<t>^{\ell_i} f(u, Q)\|_{L_p((0, T), L_{q_i}(\mathbb R^N))} \\
	&\quad + \kappa \|<t>^{\ell_i} {\rm Div} Q\|_{L_p((0, T), L_{q_i}(\mathbb R^N))} + \|<t>^{\ell_i} u\|_{L_p((0, T), L_{q_i}(\mathbb R^N))}).
\end{aligned}
\end{equation}
Let us estimate each term on the right-hand side of \eqref{est:high p>2}. 
We first consider the nonlinear term and the active term. 
By \eqref{est:f5},
\begin{align*}
	\|<t>^{\ell_1}(u \cdot \nabla) u\|_{L_p((0, T), L_{q_1}(\mathbb R^N))} 
	&\le C \left( \int^T_0 <t>^{\left(\ell_1 - \frac{3N}{2q_1} - \frac12 \right)p}\,dt \right)^{1/p} [u]_{\infty, \frac{N}{q_1}, T} [\nabla u]_{q_1, \frac{N}{2q_1}+\frac12, T}
\end{align*}
Since
\[
	1+ \left(\ell_1 - \frac{3N}{2q_1} - \frac12 \right)p = 1 - \left(\frac{N}{q_1} + \delta + \frac12 \right)p < 1- \delta p < 0
\]
by $1/p<\delta$, we obtain
\begin{align*}
	\|<t>^{\ell_1}(u \cdot \nabla) u\|_{L_p((0, T), L_{q_1}(\mathbb R^N))} 
%	&\le C \left( \int^T_0 <t>^{\left(\ell_1 - \frac{3N}{2q_1} - \frac12 \right)p}\,dt \right)^{1/p} [u]_{\infty, \frac{N}{q_1}, T} [\nabla u]_{q_1, \frac{N}{2q_1}+\frac12, T}\\
	&\le C  [u]_{\infty, \frac{N}{q_1}, T} [\nabla u]_{q_1, \frac{N}{2q_1}+\frac12, T}.
\end{align*}
The $L_{q_2}$ estimate is obtained in the same manner. 
Furthermore, since $Q$ decays exponentially, the polynomial weight $<t>^{\ell_i}$ can be absorbed into the exponential decay. 
Thus, using \eqref{est:f6} and \eqref{est:f7}, we obtain
\[
	\|<t>^{\ell_i}(\nabla^2 Q) \nabla Q\|_{L_p((0, T), L_{q_i}(\mathbb R^N))} + \|<t>^{\ell_i}(\nabla^3 Q) Q\|_{L_p((0, T), L_{q_i}(\mathbb R^N))}
	\le C M_{\ell_i, \gamma} E_i(T),
\]
where $M_{\ell_i, \gamma}$ is defined in \eqref{M gamma}.
%\[
%	N_\gamma = \left\{
%	\begin{aligned}
%	&1& \quad &\text{if $0< \ell_i \le \gamma$},\\
%	&\left(\frac{\ell_i}{\gamma}\right)^{\ell_i} e^{\gamma-\ell_i}& \quad &\text{if $\ell_i > \gamma$}.
%	\end{aligned}\right.
%\]
Similarly, it holds that
\[
	\|<t>^{\ell_i} {\rm Div} Q\|_{L_p((0, T), L_{q_i}(\mathbb R^N))} 
	\le C M_{\ell_i, \gamma} \mathcal L_2(Q)(T).
\]
Consequently, we have
\begin{equation}\label{est:high non p>2}
\begin{aligned}
	&\|<t>^{\ell_i} f(u, Q)\|_{L_p((0, T), L_{q_i}(\mathbb R^N))} + \kappa
	\|<t>^{\ell_i} {\rm Div} Q\|_{L_p((0, T), L_{q_i}(\mathbb R^N))} \\
	&\enskip \le C M_{\ell_i, \gamma} (E_i(T) + \kappa \mathcal L_2(Q)(T)).
\end{aligned}
\end{equation}

It remains to estimate the lower-order term. 
Note that
\begin{align*}
	<t>^{\ell_1} \|u\|_{L_{q_i}(\mathbb R^N)} &\le C <t>^{-\delta} [u]_{q_i, \ell_i + \delta, T}
%	<t>^{\ell_2} \|u\|_{L_{q_2}(\mathbb R^N)} &\le C <t>^{-\delta} [u]_{q_2, \frac{N}{q_1}-\frac{N}{2q_2}, T}
\end{align*}
for $i=1, 2$.
Since $1/p < \delta$,
%\[
%	1 + \left\{\widetilde \ell_1 - \left( \frac{N}{2q_1} - \frac12 \right) \right\}p = 1- \delta p<0, \quad
%	1 + \left\{\widetilde \ell_2 - \left( \frac{N}{2q_2} + \frac12 \right) \right\}p = 1- \delta p<0,
%\] 
it follows from \eqref{decay u p>2} that
\begin{equation}\label{est:high low p>2}
\begin{aligned}
	&\|<t>^{\ell_1} u\|_{L_p((0, T), L_{q_1}(\mathbb R^N))} + \|<t>^{\ell_2} u\|_{L_p((0, T), L_{q_2}(\mathbb R^N))}\\
	&\enskip \le C M_\gamma \left(\mathcal I + \mathcal L_1(u)(T) ^2 + \mathcal L_2(Q)(T) ^2 + \kappa \mathcal L_2(Q)(T) \right).
\end{aligned}
\end{equation}
Finally, since
\[
	E_i(T) \le C (\mathcal L_1(u)(T)^2+\mathcal L_2(Q)(T)^2)
\]
for $i=0, 1, 2$, 
combining \eqref{est:high p>2} with \eqref{est:high non p>2} and \eqref{est:high low p>2}, we obtain
\begin{equation}\label{est:high1 p>2}
\begin{aligned}
	&\|<t>^{\ell_i} \partial_t u\|_{L_p((0, T), L_{q_i}(\mathbb R^N))} + \|<t>^{\ell_i} u\|_{L_p((0, T), W^2_{q_i}(\mathbb R^N))}\\
	&\enskip \le C \max\{M_\gamma, M_{\ell_i, \gamma}\} \left(\mathcal I + \mathcal L_1(u)(T) ^2 + \mathcal L_2(Q)(T) ^2 + \kappa \mathcal L_2(Q)(T) \right).
\end{aligned}
\end{equation}
\subsection{Conclusion}
Summing up, \eqref{est:mr Q4}, \eqref{decay u p>2}, and \eqref{est:high1 p>2} furnish that
\[
\begin{aligned}
	\mathcal L_1(u)(T) + \mathcal L_2(Q)(T)
	& \le C \max\{M_\gamma, M_{\ell_i, \gamma}\} M_a (1 + \kappa)\left(\mathcal I + \mathcal L(u, Q)(T)^2 + \mathcal L(u, Q)(T)^3 \right),
\end{aligned}
\]
which completes the proof of \eqref{apriori p>2}.

\section{Global well-posedness for $a=0$}
In this section, we prove Theorem \ref{global a=0}.
Let us consider \eqref{nonlinear0} with $a=0$; namely,
\begin{equation}\label{nonlinear a=0}
\left\{
	\begin{aligned}
		&\partial_t u - \mu \Delta u + \nabla p + \kappa {\rm Div} Q = f(u, Q),
		\enskip
		{\rm div} u=0
		& \quad&\text{in $\mathbb R^N \times (0, T)$}, \\
		&\partial_t Q - \nu \Delta Q 
		=G(u, Q) & \quad&\text{in $\mathbb R^N \times (0, T)$}, \\
		&(u, Q)|_{t=0} = (u_0, Q_0)& \quad&\text{in $\mathbb R^N$}.
	\end{aligned}\right.
\end{equation}
Recall that $\ell_1 = \frac{N}{2 q_1} - \delta$, $\ell_2 = \frac{N}{q_1} - \frac{N}{2 q_2} - \delta$, $\widetilde \ell_1 = \ell_1 - \frac12$, $\widetilde \ell_2 = \ell_2 - \frac12$, and
\begin{align*}
	\mathcal M_1(u)(T) &= [u]_{\infty, \frac{N}{q_1}-\frac12, T} + [\nabla u]_{\infty, \frac{N}{q_1}, T} + [u]_{q_1, \frac{N}{2q_1} - \frac12, T} + [\nabla u]_{q_1, \frac{N}{2q_1}, T} \\
	& \enskip+ [u]_{q_2, \frac{N}{q_1}-\frac{N}{2q_2} - \frac12, T} + [\nabla u]_{q_2, \frac{N}{q_1}-\frac{N}{2q_2}, T} \\
	& \enskip + \sum^2_{i=1} (\|<t>^{\widetilde \ell_i} \partial_t u\|_{L_p((0, T), L_{q_i}(\mathbb R^N))} + \|<t>^{\widetilde \ell_i} u\|_{L_p((0, T), W^2_{q_i}(\mathbb R^N))})\\
	\mathcal M_2(Q)(T) &= [Q]_{\infty, \frac{N}{q_1}, T} + [\nabla Q]_{\infty, \frac{N}{q_1}+ \frac12, T} + [Q]_{q_1, \frac{N}{2q_1}, T} + [\nabla Q]_{q_1, \frac{N}{2q_1} + \frac12, T}\\
	&\enskip + [Q]_{q_2, \frac{N}{q_1}-\frac{N}{2q_2}, T} + [\nabla Q]_{q_2, \frac{N}{q_1}-\frac{N}{2q_2}+\frac12, T}\\
	&\enskip + \sum^2_{i=1} (\|<t>^{\ell_i} \partial_t Q\|_{L_p((0, T), W^1_{q_i}(\mathbb R^N))} + \|<t>^{\ell_i} Q\|_{L_p((0, T), W^3_{q_i}(\mathbb R^N))}).
\end{align*}
Set
\[
	\mathcal M(u, Q)(T) = \mathcal M_1(u)(T) + \mathcal M_2(Q)(T).
\]
%As in the case $a > 0$, once the nonlinear terms on the right-hand side are treated as given functions, a global solution can be constructed by the Banach fixed-point argument; hence, we omit the details. 
%After obtaining a fixed point $(u,Q)$, the pressure $p$ can be recovered from the unique solvability of the weak Dirichlet-Neumann problem, as in the case $a>0$.
%Furthermore, the maximal regularity estimate \eqref{est:high} yields the estimate for $\nabla p$.
Similar to Section \ref{sec:global a>0}, it suffices to establish
\begin{equation}\label{apriori a=0}
	\mathcal M(u, Q)(T) \le C(1 + \kappa) (\mathcal I + \mathcal M(u, Q)(T)^2 + \mathcal M(u, Q)(T)^3),
\end{equation}
where $C$ is independent of $T$ and $\kappa$.
Throughout what follows, $C$ denotes a positive constant independent of $T$ and $\kappa$.
Due to the active coupling term $-\kappa {\rm Div} Q$, the decay behavior of $u$ is determined by that of $Q$. We therefore first establish the decay estimates for $Q$. 
In particular, the absence of exponential decay of $Q$ in $L_{q_1/2}(\mathbb R^N)$ leads to a loss of one-half power in the decay rate of $u$; see Section \ref{sec:low u} for details.

\subsection{Decay estimates of $Q$}\label{sec:low Q}
Let us consider the heat equation:
\[
\left\{
	\begin{aligned}
		&\partial_t Q - \nu \Delta Q 
		=G(u, Q) & \quad&\text{in $\mathbb R^N \times (0, T)$}, \\
		&Q|_{t=0} = Q_0& \quad&\text{in $\mathbb R^N$}.
	\end{aligned}\right.
\]
Let $\{T(t)\}_{t\ge 0}$ be the heat semigroup.
Duhamel's principle implies that
\begin{equation}\label{Duhamel Q}
	Q(t) = T(t)Q_0 + \int^t_0 T(t-s) G(u(s), Q(s))\, ds.
\end{equation}semi
For $0 < t < T$ and almost every $s \in (0, t)$, the nonlinear term satisfies the following estimates.
\begin{align}
	\|G(u(s), Q(s))\|_{L_{q_1/2}(\mathbb R^N)} &\le C<s>^{-\frac{N}{q_1}} D_0(t), \label{est:G q1/2}\\
	\|G(u(s), Q(s))\|_{L_{q_1}(\mathbb R^N)} &\le C<s>^{-\frac{3N}{2q_1}} D_1(t), \nonumber\\
	\|G(u(s), Q(s))\|_{L_{q_2}(\mathbb R^N)} &\le C<s>^{-\frac{2N}{q_1} + \frac{N}{2q_2}} D_2(t), \label{est:G q2}
\end{align}
where we have set
\begin{align*}
	D_0(t) &=[u]_{q_1, \frac{N}{2q_1}-\frac12, t} [\nabla Q]_{q_1, \frac{N}{2q_1}+\frac12, t} + [Q]_{q_1, \frac{N}{2q_1}, t} [\nabla u]_{q_1, \frac{N}{2q_1}, t} + [Q]_{q_1, \frac{N}{2q_1}, t}^2 + [Q]_{\infty, \frac{N}{q_1}, t} [Q]_{q_1, \frac{N}{2q_1}, t}^2,\\
	D_1(t) &=[u]_{\infty, \frac{N}{q_1}-\frac12, t} [\nabla Q]_{q_1, \frac{N}{2q_1}+\frac12, t} + [Q]_{\infty, \frac{N}{q_1}, t} [\nabla u]_{q_1, \frac{N}{2q_1}, t} + [Q]_{\infty, \frac{N}{q_1}, t} [Q]_{q_1, \frac{N}{2q_1}, t} + [Q]_{\infty, \frac{N}{q_1}, t}^2 [Q]_{q_1, \frac{N}{2q_1}, t},\\  
	D_2(t) &=[u]_{\infty, \frac{N}{q_1}-\frac12, t} [\nabla Q]_{q_2, \frac{N}{q_1}-\frac{N}{2q_2}+\frac12, t} + [Q]_{\infty, \frac{N}{q_1}, t} [\nabla u]_{q_2, \frac{N}{q_1}-\frac{N}{2q_2}, t} + [Q]_{\infty, \frac{N}{q_1}, t} [Q]_{q_2, \frac{N}{q_1}-\frac{N}{2q_2}, t} \\
	& \enskip+ [Q]_{\infty, \frac{N}{q_1}, t}^2 [Q]_{q_2, \frac{N}{q_1}-\frac{N}{2q_2}, t}.
\end{align*}
%Here, we note that the decay rate of $u$ is lower than that of $Q$ due to the active term; see section \ref{sec:low u} for the details.
The decay estimates of the heat equation with nonlinear term $g(\mathbf u, \mathbb Q)$ were established in \cite[section 5]{SS}.
Since the decay order of our nonlinear term $G(u, Q)$ is the same as $g(\mathbf u, \mathbb Q)$ in $L_{q_1/2}(\mathbb R^N)$ and $L_{q_1}(\mathbb R^N)$, 
the estimates for the lower-order terms of $Q$ can be obtained through calculations analogous to those for the equation of $d$ in \cite{SS}.
The estimates in $L_{q_2}(\mathbb R^N)$ are obtained in the same manner.
The estimates in $L_\infty(\mathbb R^N)$ follow from the same manner as the estimates for the Duhamel term associated with $P(u \cdot \nabla)u$ in Section \ref{sec:decay u p>2}.
%, we only consider the estimate of the Duhamel term in $L_\infty(\mathbb R^N)$.
%Let $j = 0, 1$, and let $t>2$.
%The $L_p$-$L_q$ decay estimates of the heat semigroup \eqref{heat semi} with $(r, q) = (q_1/2, \infty)$ for $1 \le q_1/2$ and \eqref{est:G q1/2} imply that
%\begin{align*}
%	\left \| \nabla^j \int^{t/2}_0 T(t-s) G(u, Q)\,ds \right\|_{L_\infty(\mathbb R^N)} 
%	& \le C\int^{t/2}_0 (t-s)^{-\frac{N}{q_1}-\frac{j}{2}} <s>^{-\frac{N}{q_1}}\,ds D_0(t)\\
%	& \le C t^{-\frac{N}{q_1}-\frac{j}{2}} \int^{t/2}_0 <s>^{-\frac{N}{q_1}}\,ds D_0(t)\\
%	& \le C t^{-\frac{N}{q_1}-\frac{j}{2}} D_0(t),
%\end{align*}
%where we have used $q_1 < N$.
%On the other hand, for the integral over $(t/2, t)$, applying
%\eqref{heat semi} with $(r, q) = (q_2, \infty)$ and \eqref{est:G q2}, together with $t/2 \le s$, it holds that
%\begin{align*}
%	\left \| \nabla^j \int^t_{t/2} T(t-s) G(u, Q)\,ds \right\|_{L_\infty(\mathbb R^N)} 
%	& \le C\int^t_{t/2} (t-s)^{-\frac{N}{2q_2}-\frac{j}{2}} <s>^{-\frac{2N}{q_1}+\frac{N}{2q_2}}\,ds D_2(t)\\
%	& \le C t^{-\frac{2N}{q_1}+\frac{N}{2q_2}} \int^t_{t/2} (t-s)^{-\frac{N}{2q_2}-\frac{j}{2}}\,ds D_2(t).
%\end{align*}
%Since $1 - N/2q_2 - j/2 >0$, provided by $q_2>N$, it follows that 
%\begin{align*}
%	\left \| \nabla^j \int^t_{t/2} T(t-s) G(u, Q)\,ds \right\|_{L_\infty(\mathbb R^N)} 
%	& \le C t^{-\frac{2N}{q_1}+\frac{N}{2q_2} + 1-\frac{N}{2q_2}-\frac{j}{2}} D_2(t)\\
%	& = C t^{-\frac{N}{q_1} - \frac{j}{2} + 1 -\frac{N}{q_1}} D_2(t) \\
%	& \le C t^{-\frac{N}{q_1}-\frac{j}{2}} D_2(t),
%\end{align*}
%where we have used $q_1 < N$.
Hence, for $T>2$, we obtain
\[
	[Q]_{\infty, \frac{N}{q_1}, (2, T)} + [\nabla Q]_{\infty, \frac{N}{q_1} + \frac12, (2, T)} \le C (\|Q_0\|_{L_{q_1/2}(\mathbb R^N)} + D_0(T) + D_2(T)).
\]
Similarly, it holds that
\begin{align*}
	&[Q]_{q_1, \frac{N}{2q_1}, (2, T)} + [\nabla Q]_{q_1, \frac{N}{2q_1} + \frac12, (2, T)} \le C (\|Q_0\|_{L_{q_1/2}(\mathbb R^N)} + D_0(T) + D_1(T)),\\
	&[Q]_{q_2, \frac{N}{q_1}-\frac{N}{2q_2}, (2, T)} + [\nabla Q]_{q_2, \frac{N}{q_1}-\frac{N}{2q_2}+\frac12, (2, T)} \le C (\|Q_0\|_{L_{q_1/2}(\mathbb R^N)} + D_0(T) + D_2(T))
\end{align*}
under the conditions $2 < q_1<N<q_2$.
%The corresponding estimates on $(0, \min\{2, T\})$ follow from the maximal regularity estimates on the finite time interval and Lemma \ref{interpolation}.
%In particular, the condition $p>2$ and $2/p + N/q_2 <1$ yields 
%\[
%	B^{2(1-1/p)}_{q_i, p} \hookrightarrow W^1_{q_i}(\mathbb R^N)~(i=1, 2), \quad B^{2(1-1/p)}_{q_2, p} \hookrightarrow W^1_\infty(\mathbb R^N),
%\]
%respectively.
%Combining the short-time and long-time estimates, we obtain, for any $T>0$,
The corresponding estimates on $(0, \min\{2, T\})$ follow in the same manner as in section \ref{sec:decay u p>2}. Hence, we obtain
\begin{equation}\label{decay Q}
\begin{aligned}
	&[Q]_{\infty, \frac{N}{q_1}, T} + [\nabla Q]_{\infty, \frac{N}{q_1} + \frac12, T} \le C (\|Q_0\|_{B^{2(1-1/p)}_{q_2, p}} + \|Q_0\|_{L_{q_1/2}(\mathbb R^N)} + D_0(T) + D_2(T)),\\
	&[Q]_{q_1, \frac{N}{2q_1}, T} + [\nabla Q]_{q_1, \frac{N}{2q_1} + \frac12, T} \le C (\|Q_0\|_{B^{2(1-1/p)}_{q_1, p}} + \|Q_0\|_{L_{q_1/2}(\mathbb R^N)} + D_0(T) + D_1(T)),\\
	&[Q]_{q_2, \frac{N}{q_1}-\frac{N}{2q_2}, T} + [\nabla Q]_{q_2, \frac{N}{q_1}-\frac{N}{2q_2}+\frac12, T} \le C (\|Q_0\|_{B^{2(1-1/p)}_{q_2, p}} + \|Q_0\|_{L_{q_1/2}(\mathbb R^N)} + D_0(T) + D_2(T)).
\end{aligned}
\end{equation}

\subsection{Weighted maximal regularity estimates of $Q$}
Let $i = 1, 2$. Since $<t>^{\ell_i} Q$ satisfies the shifted heat equation:
\[
\left\{
	\begin{aligned}
		&\partial_t (<t>^{\ell_i} Q) + <t>^{\ell_i} Q - \nu \Delta (<t>^{\ell_i} Q) \\
		&\quad = <t>^{\ell_i} G(u, Q) + <t>^{\ell_i} Q  + (\partial_t <t>^{\ell_i}) Q& \quad&\text{in $\mathbb R^N \times (0, T)$}, \\
		&<t>^{\ell_i} Q|_{t=0} = Q_0& \quad&\text{in $\mathbb R^N$}.
	\end{aligned}\right.
\]
%The equation for $Q$ can be treated in the same manner as that for $u$.
Theorem \ref{thm:mr heat full} implies that
\begin{equation}\label{est:high Q}
\begin{aligned}
	&\|<t>^{\ell_i} \partial_t Q\|_{L_p((0, T), W^1_{q_i}(\mathbb R^N))} + \|<t>^{\ell_i} Q\|_{L_p((0, T), W^3_{q_i}(\mathbb R^N))}\\
	&\enskip \le C (\|Q_0\|_{B^{3-2/p}_{q_i, p}} + \|<t>^{\ell_i} G(u, Q)\|_{L_p((0, T), W^1_{q_i}(\mathbb R^N))} + \|<t>^{\ell_i} Q\|_{L_p((0, T), W^1_{q_i}(\mathbb R^N))}).
\end{aligned}
\end{equation}
First, we consider the lower-order term on the right-hand side.
The definition of the time-weighted decay norms and the hypothesis $1/p < \delta$, together with \eqref{decay Q}, imply that
\begin{equation}\label{est:high low Q1}
\begin{aligned}
	\|<t>^{\ell_i} Q\|_{L_p((0, T), W^1_{q_i}(\mathbb R^N))} & \le C\left(\int_0^T <t>^{-\delta p}\,dt \right)^{1/p}([Q]_{q_i, \ell_i + \delta, T} + [\nabla Q]_{q_i, \ell_i + \delta + \frac12, T})\\
	& \le C ([Q]_{q_i, \ell_i + \delta, T} + [\nabla Q]_{q_i, \ell_i + \delta + \frac12, T}),\\
	& \le C (\|Q_0\|_{B^{2(1-1/p)}_{q_i, p}} + \|Q_0\|_{L_{q_1/2}(\mathbb R^N)} + D_0(T) + D_i(T)).
\end{aligned}
\end{equation}
%Similarly,
%we have
%\begin{equation}\label{est:high low Q2}
%\begin{aligned}
%	\|<t>^{\ell_2} Q\|_{L_p((0, T), W^1_{q_2}(\mathbb R^N))} & \le C ([Q]_{q_2, \frac{N}{q_1}-\frac{N}{2q_2}, T} + [\nabla Q]_{q_2, \frac{N}{q_1}-\frac{N}{2q_2} + \frac12, T})\\
%	&\le C (\|Q_0\|_{B^{2(1-1/p)}_{q_2, p}} + \|Q_0\|_{L_{q_1/2}(\mathbb R^N)} + D_0(T) + D_2(T)).
%\end{aligned}
%\end{equation}
Next, we consider the nonlinear term.
We note that, although $u$ decays more slowly than $Q$ by a factor of $<t>^{1/2}$ due to the active coupling term, this loss is compensated by the $L_\infty$-decay of $Q$.
In fact, it follows from $\ell_i = \widetilde \ell_i + 1/2$ and $1/2 - N/q_1 < 0$ that
\begin{align*}
	<t>^{\ell_i} \|Q \nabla^2 u\|_{L_{q_i}(\mathbb R^N)} &\le C <t>^{\frac12}\|Q\|_{L_\infty(\mathbb R^N)} <t>^{\widetilde \ell_i} \|\nabla^2 u\|_{L_{q_i}(\mathbb R^N)}\\
	 &\le C <t>^{\frac12- \frac{N}{q_1}}[Q]_{\infty, \frac{N}{q_1}, T} <t>^{\widetilde \ell_i} \|\nabla^2 u\|_{L_{q_i}(\mathbb R^N)}\\
	 &\le C [Q]_{\infty, \frac{N}{q_1}, T} <t>^{\widetilde \ell_i} \|\nabla^2 u\|_{L_{q_i}(\mathbb R^N)}.
\end{align*}
The remaining terms are estimated in the same manner by using the decay estimates \eqref{decay Q}, the corresponding decay estimates for $u$, and the condition $1/p<\delta$. Consequently, we have
\begin{equation}\label{est:non G}
	\|<t>^{\ell_i} G(u, Q)\|_{L_p((0, T), W^1_{q_i}(\mathbb R^N))} \le C (\mathcal M(u, Q)(T)^2 + \mathcal M(u, Q)(T)^3).
\end{equation}
Combining \eqref{est:high Q} with \eqref{est:high low Q1} and \eqref{est:non G},
\begin{equation}\label{est:high Q1}
\begin{aligned}
	&\|<s>^{\ell_i} \partial_t Q\|_{L_p((0, T), W^1_{q_i}(\mathbb R^N))} + \|<s>^{\ell_i} Q\|_{L_p((0, T), W^3_{q_i}(\mathbb R^N))}\\
	&\enskip \le C (\|Q_0\|_{B^{3-2/p}_{q_i, p}} + \|Q_0\|_{L_{q_1/2}(\mathbb R^N)} + D_0(T) + D_i(T) + \mathcal M(u, Q)(T)^2 + \mathcal M(u, Q)(T)^3).
\end{aligned}
\end{equation}
Here and below, the estimates are not closed separately; all the estimates will be combined at the end to obtain \eqref{apriori a=0}.

\subsection{Decay estimates of $u$}\label{sec:low u}
Let us consider the Stokes equation:
\[
\left\{
	\begin{aligned}
		&\partial_t u - \mu \Delta u + \nabla p + \kappa {\rm Div} Q = f(u, Q),
		\enskip
		{\rm div} u=0
		& \quad&\text{in $\mathbb R^N \times (0, T)$}, \\
		&u|_{t=0} = u_0& \quad&\text{in $\mathbb R^N$}.
	\end{aligned}\right.
\]
Let $\{S(t)\}_{t \ge 0}$ be the Stokes semigroup, and let $P$ be the Helmholtz projection. 
Duhamel's principle implies that
\[
	u(t) = S(t) u_0 + \int^t_0 S(t-s)Pf(u(s), Q(s))\,ds - \kappa \int^t_0 S(t-s) P {\rm Div}Q(s)\,ds
\]
for $u_0 \in J_{q_1}(\mathbb R^N) \cap J_{q_2}(\mathbb R^N)$. Let $t>2$.
The loss of one-half power in the decay rate of $u$ originates from the active coupling term $-\kappa {\rm Div}Q$. 
Since this term is linear in $Q$, it does not gain any additional decay from a product of decay properties. 
In particular, the low-frequency part of $Q$ is only uniformly bounded in $L_{q_1/2}(\mathbb R^N)$.
In fact, \eqref{Duhamel Q} and \eqref{est:G q1/2} yield that
\begin{align*}
	\|Q(t)\|_{L_{q_1/2}(\mathbb R^N)} &\le C \left(\|Q_0\|_{L_{q_1/2}(\mathbb R^N)} + \int^t_0 \|G(u(s), Q(s))\|_{L_{q_1/2}(\mathbb R^N)}\,ds\right)\\
	& \le C\left(\|Q_0\|_{L_{q_1/2}(\mathbb R^N)} + \int^t_0 <s>^{-\frac{N}{q_1}}\,ds D_0(t)\right)\\
	& \le C\left(\|Q_0\|_{L_{q_1/2}(\mathbb R^N)} + D_0(t)\right),
\end{align*}
where we have used $1 - N/q_1 < 0$.
To estimate the active coupling term using this uniform bound, we shift the spatial derivative in ${\rm Div}Q$ onto the Stokes semigroup.
Let $j = 0, 1$. Then
applying \eqref{decay Stokes semi} with $(r, q)=(q_1/2, q_1)$ for $2<q_1$ to
the Duhamel term associated with the active coupling over $(0, t/2)$ yields
\begin{align*}
	\left \| \nabla^j \int^{t/2}_0 S(t-s) P{\rm Div}Q(s)\,ds \right\|_{L_{q_1}(\mathbb R^N)} 
	&\le C\int^{t/2}_0 (t-s)^{-\frac{N}{2q_1}-\frac{j+1}{2}} \|Q(s)\|_{L_{q_1/2}(\mathbb R^N)}\,ds\\
	&\le C t^{-\frac{N}{2q_1}-\frac{j+1}{2}} \int^{t/2}_0\,ds \sup_{0<s<t}\|Q(s)\|_{L_{q_1/2}(\mathbb R^N)}\\
	&\le C t^{-\frac{N}{2q_1}-\frac{j}{2}+\frac12}(\|Q_0\|_{L_{q_1/2}(\mathbb R^N)} + D_0(t)).
\end{align*}
So, the derivative shifted onto the semigroup gives a factor of $(t-s)^{-1/2}$, whereas the time integration yields a factor of order $t$.
Since no additional decay can be obtained from $\|Q(s)\|_{L_{q_1/2}(\mathbb R^N)}$, the decay rate is reduced by $1/2$ compared to the standard decay rate of the Stokes semigroup. 
This effect in the low-frequency part is the reason for introducing the weaker decay weights for $u$.

For the integral over $(t/2, t)$, instead of shifting the derivative onto the semigroup, we use the decay estimate for $\nabla Q$, which yields the same decay rate as for the integral over $(0,t/2)$.
In fact,
\eqref{decay Stokes semi} with $(r, q)=(q_1, q_1)$ yields that
\begin{align*}
	\left \| \nabla^j \int^t_{t/2} S(t-s) P{\rm Div}Q(s)\,ds \right\|_{L_{q_1}(\mathbb R^N)} 
	&\le C\int^t_{t/2} (t-s)^{-\frac{j}{2}} \|\nabla Q(s)\|_{L_{q_1}(\mathbb R^N)}\,ds\\
	&\le C t^{- \frac{N}{2q_1} - \frac12 + 1-\frac{j}{2} } [\nabla Q]_{q_1, \frac{N}{2q_1}+\frac12, t}\\
	&= C t^{- \frac{N}{2q_1} -\frac{j}{2} + \frac12} [\nabla Q]_{q_1, \frac{N}{2q_1}+\frac12, t}.
\end{align*}
Therefore, we have
\begin{equation}\label{D active q1}
\begin{aligned}
	&\left \| \nabla^j \int^t_0 S(t-s) P{\rm Div}Q(s)\,ds \right\|_{L_{q_1}(\mathbb R^N)} \\
	&\enskip \le C t^{-\frac{N}{2q_1}-\frac{j}{2}+\frac12} (\|Q_0\|_{L_{q_1/2}(\mathbb R^N)} + D_0(t) + [\nabla Q]_{q_1, \frac{N}{2q_1}+\frac12, t}).
\end{aligned}
\end{equation}
Similarly, \eqref{decay Stokes semi} with $(r, q)=(q_1/2, q_2)$ and $(r, q)=(q_2, q_2)$ yields that
\begin{equation}\label{D active q2}
\begin{aligned}
	&\left \| \nabla^j \int^t_0 S(t-s) P{\rm Div}Q(s)\,ds \right\|_{L_{q_2}(\mathbb R^N)}\\ 
	&\enskip \le C t^{-\frac{N}{q_1}+\frac{N}{2q_2}-\frac{j}{2}+\frac12} (\|Q_0\|_{L_{q_1/2}(\mathbb R^N)} + D_0(t) + [\nabla Q]_{q_2, \frac{N}{q_1}-\frac{N}{2q_2}+\frac12, t}),
\end{aligned}
\end{equation}
and it also follows from \eqref{decay Stokes semi} with $(r, q)=(q_1/2, \infty)$ and $(r, q)=(q_2, \infty)$ that
\begin{equation}\label{D active qinfty}
\begin{aligned}
	&\left \| \nabla^j \int^t_0 S(t-s) P{\rm Div}Q(s)\,ds \right\|_{L_{\infty}(\mathbb R^N)}\\ 
	&\enskip \le C t^{-\frac{N}{q_1}-\frac{j}{2}+\frac12} (\|Q_0\|_{L_{q_1/2}(\mathbb R^N)} + D_0(t) + [\nabla Q]_{q_2, \frac{N}{q_1}-\frac{N}{2q_2}+\frac12, t}).
\end{aligned}
\end{equation}

As in the case $a>0$, we first derive pointwise estimates for the nonlinear terms. 
The essential difference is that, when $a = 0$, the exponential decay of $Q$ is no longer available.
For $0<t<T$ and almost every $s \in (0, t)$,
\begin{align}
	\|(u(s) \cdot \nabla) u(s)\|_{L_{q_1/2}(\mathbb R^N)} 
	&\le C <s>^{-\frac{N}{q_1} + \frac12} [u]_{q_1, \frac{N}{2q_1}-\frac12, t} [\nabla u]_{q_1, \frac{N}{2q_1}, t}\nonumber ,\\
	\|(u(s) \cdot \nabla) u(s)\|_{L_{q_1}(\mathbb R^N)} 
	&\le C <s>^{-\frac{3N}{2q_1} + \frac12}[u]_{\infty, \frac{N}{q_1}-\frac12, t} [\nabla u]_{q_1, \frac{N}{2q_1}, t}, \label{est:non f1}\\
	\|(u(s) \cdot \nabla) u(s)\|_{L_{q_2}(\mathbb R^N)} 
	&\le C <s>^{-\frac{2N}{q_1} + \frac{N}{2q_2} + \frac12} [u]_{\infty, \frac{N}{q_1}-\frac12, t} [\nabla u]_{q_2, \frac{N}{q_1}-\frac{N}{2q_2}, t},\nonumber\\
	\|(\nabla^2 Q(s)) \nabla Q(s)\|_{L_{q_1/2}(\mathbb R^N)}
	&\le C <s>^{-\frac{N}{2q_1} - \frac12- \ell_1} [\nabla Q]_{q_1, \frac{N}{2q_1}+\frac12, t} <s>^{\ell_1} \|\nabla^2 Q(s)\|_{L_{q_1}(\mathbb R^N)},\nonumber \\
	\|(\nabla^2 Q(s)) \nabla Q(s)\|_{L_{q_i}(\mathbb R^N)}
	&\le C <s>^{-\frac{N}{q_1} - \frac12- \ell_i} [\nabla Q]_{\infty, \frac{N}{q_1}+\frac12, t} <s>^{\ell_i} \|\nabla^2 Q(s)\|_{L_{q_i}(\mathbb R^N)},\label{est:non f3} \\
	\|(\nabla^3 Q(s)) Q(s)\|_{L_{q_1/2}(\mathbb R^N)}
	&\le C <s>^{-\frac{N}{2q_1}- \ell_1} [Q]_{q_1, \frac{N}{2q_1}, t} <s>^{\ell_1} \|\nabla^3 Q(s)\|_{L_{q_1}(\mathbb R^N)},\nonumber \\
	\|(\nabla^3 Q(s)) Q(s)\|_{L_{q_i}(\mathbb R^N)}
	&\le C<s>^{-\frac{N}{q_1}- \ell_i} [Q]_{\infty, \frac{N}{q_1}, t} <s>^{\ell_i} \|\nabla^3 Q(s)\|_{L_{q_i}(\mathbb R^N)}\label{est:non f4}
\end{align}
for $i=1, 2$.
In particular, we illustrate the Duhamel estimates for $(u \cdot \nabla)u$ and $(\nabla^3 Q)Q$; the remaining terms are treated analogously.
First, we consider the term with $(u \cdot \nabla) u$.
Applying \eqref{decay Stokes semi} with $(r, q)=(q_1/2, \infty)$, we have
\begin{align*}
	&\left \| \nabla^j \int^{t/2}_0 S(t-s) P(u \cdot \nabla) u \,ds \right\|_{L_{\infty}(\mathbb R^N)}\\ 
	&\enskip \le C\int^{t/2}_0 (t-s)^{-\frac{N}{q_1}-\frac{j}{2}}<s>^{-\frac{N}{q_1} + \frac12} \,ds [u]_{q_1, \frac{N}{2q_1}-\frac12, t} [\nabla u]_{q_1, \frac{N}{2q_1}, t}.
\end{align*}
Here, we have
\begin{align*}
	\int^{t/2}_0 (t-s)^{-\frac{N}{q_1}-\frac{j}{2}}<s>^{-\frac{N}{q_1} + \frac12} \,ds 
	&\le C t^{-\frac{N}{q_1}-\frac{j}{2}} \int^{t/2}_0 <s>^{-\frac{N}{q_1} + \frac12} \,ds\\
	&\le C t^{-\frac{N}{q_1}-\frac{j}{2}+\frac12}.
\end{align*}
In fact, set $\alpha = N/q_1 - 1/2$. Since $q_1<N$, one can see that $\alpha >1/2$. Then
we observe that for $t>2$
\begin{align*}
	\int^{t/2}_0 <s>^{-\alpha} \,ds &\le 
		\left\{
			\begin{aligned}
				&C t^{1-\alpha} &\enskip &(1/2 < \alpha <1)\\
				&C \log t &\enskip& (\alpha =1)\\
				&C  &\enskip& (\alpha >1)
			\end{aligned}
		\right. \\
	&\le Ct^{1/2}.
\end{align*}
Notice that, in contrast to the case $a>0$, the above estimate exhibits a loss of one-half power in the decay rate.
Hence, we have
\begin{equation}\label{D u nabla u}
	\left \| \nabla^j \int^{t/2}_0 S(t-s) P(u \cdot \nabla) u \,ds \right\|_{L_{\infty}(\mathbb R^N)} 
	\enskip \le C t^{-\frac{N}{q_1} - \frac{j}{2} + \frac12} [u]_{q_1, \frac{N}{2q_1}-\frac12, t} [\nabla u]_{q_1, \frac{N}{2q_1}, t}.
\end{equation}
For the integral over $(t/2, t)$, \eqref{decay Stokes semi} with $(r, q)=(q_2, \infty)$ yields that
\begin{align*}
	&\left \| \nabla^j \int^t_{t/2} S(t-s) P(u \cdot \nabla) u \,ds \right\|_{L_{\infty}(\mathbb R^N)}\\ 
	&\enskip \le C \int^t_{t/2} (t-s)^{-\frac{N}{2q_2}-\frac{j}{2}}<s>^{-\frac{2N}{q_1} + \frac{N}{2q_2} + \frac12} \,ds [u]_{\infty, \frac{N}{q_1}-\frac12, t} [\nabla u]_{q_2, \frac{N}{q_1}-\frac{N}{2q_2}, t}.
\end{align*}
Since $t/2 \le s$, $1-N/2q_2-j/2>0$ provided by $N<q_2$, and $q_1 < N$, we have
\begin{align*}
	\int^t_{t/2} (t-s)^{-\frac{N}{2q_2}-\frac{j}{2}}<s>^{-\frac{2N}{q_1} + \frac{N}{2q_2} + \frac12} \,ds
	&\le C t^{-\frac{2N}{q_1} + \frac{N}{2q_2} + \frac12} \int^t_{t/2} (t-s)^{-\frac{N}{2q_2}-\frac{j}{2}} \,ds\\
	&\le C t^{-\frac{2N}{q_1} + \frac{N}{2q_2} + \frac12 + 1-\frac{N}{2q_2}-\frac{j}{2}}
	= C t^{-\frac{N}{q_1} + \frac12 -\frac{j}{2} + 1 -\frac{N}{q_1}}\\
	&\le C t^{-\frac{N}{q_1}+\frac12-\frac{j}{2}},	
\end{align*}
so that
\[
	\left \| \nabla^j \int^t_{t/2} S(t-s) P(u \cdot \nabla) u \,ds \right\|_{L_{\infty}(\mathbb R^N)} 
	\le C t^{-\frac{N}{q_1}-\frac{j}{2} + \frac12} [u]_{\infty, \frac{N}{q_1}-\frac12, t} [\nabla u]_{q_2, \frac{N}{q_1}-\frac{N}{2q_2}, t},
\]
which combined with \eqref{D u nabla u}, furnishes that
\begin{equation}\label{D u nabla u infty}
\begin{aligned}
	&\left \| \nabla^j \int^t_0 S(t-s) P(u \cdot \nabla) u \,ds \right\|_{L_{\infty}(\mathbb R^N)}\\ 
	&\enskip \le C t^{-\frac{N}{q_1}-\frac{j}{2} + \frac12} ([u]_{q_1, \frac{N}{2q_1}-\frac12, t} [\nabla u]_{q_1, \frac{N}{2q_1}, t} + [u]_{\infty, \frac{N}{q_1}-\frac12, t} [\nabla u]_{q_2, \frac{N}{q_1}-\frac{N}{2q_2}, t}).
\end{aligned}
\end{equation}
We also obtain the estimates in $L_{q_i}(\mathbb R^N)$ for $i=1, 2$:
\begin{equation}\label{D u nabla u i}
\begin{aligned}
	&\left \| \nabla^j \int^t_0 S(t-s) P(u \cdot \nabla) u \,ds \right\|_{L_{q_1}(\mathbb R^N)}\\ 
	&\enskip \le C t^{-\frac{N}{2q_1}-\frac{j}{2} + \frac12} ([u]_{q_1, \frac{N}{2q_1}-\frac12, t} [\nabla u]_{q_1, \frac{N}{2q_1}, t} + [u]_{\infty, \frac{N}{q_1}-\frac12, t} [\nabla u]_{q_1, \frac{N}{2q_1}, t}),\\
	&\left \| \nabla^j \int^t_0 S(t-s) P(u \cdot \nabla) u \,ds \right\|_{L_{q_2}(\mathbb R^N)}\\ 
	&\enskip \le C t^{-\frac{N}{q_1} + \frac{N}{2q_2} - \frac{j}{2} + \frac12} ([u]_{q_1, \frac{N}{2q_1}-\frac12, t} [\nabla u]_{q_1, \frac{N}{2q_1}, t} + [u]_{\infty, \frac{N}{q_1}-\frac12, t} [\nabla u]_{q_2, \frac{N}{q_1}-\frac{N}{2q_2}, t}).
\end{aligned}
\end{equation}

Next, we consider the term with $(\nabla^3 Q)Q$.
Applying \eqref{decay Stokes semi} with $(r, q)=(q_1/2, \infty)$, we have
\begin{align*}
	&\left \| \nabla^j \int^{t/2}_0 S(t-s) P(\nabla^3 Q) Q \,ds \right\|_{L_{\infty}(\mathbb R^N)}\\ 
	&\enskip \le C\int^{t/2}_0 (t-s)^{-\frac{N}{q_1}-\frac{j}{2}}<s>^{-\frac{N}{2q_1}- \ell_1} [Q]_{q_1, \frac{N}{2q_1}, t} <s>^{\ell_1} \|\nabla^3 Q\|_{L_{q_1}(\mathbb R^N))}\\
	&\enskip \le C t^{-\frac{N}{q_1}-\frac{j}{2}} \left(\int^{t/2}_0 <s>^{-\left(\frac{N}{q_1}- \delta \right)p'}\,ds \right)^{1/p'} [Q]_{q_1, \frac{N}{2q_1}, t} \|<s>^{\ell_1} Q\|_{L_p((0, t), W^3_{q_1}(\mathbb R^N))}.
\end{align*}
Since 
$1-(N/q_1 - \delta)p'<0$ provided by $\delta < 1/p + N/q_1 -1$, we have
\begin{equation}\label{D nabla3 Q1}
	\left \| \nabla^j \int^{t/2}_0 S(t-s) P(\nabla^3 Q) Q \,ds \right\|_{L_{\infty}(\mathbb R^N)} 
	\le C t^{-\frac{N}{q_1}-\frac{j}{2}} [Q]_{q_1, \frac{N}{2q_1}, t} \|<s>^{\ell_1} Q\|_{L_p((0, t), W^3_{q_1}(\mathbb R^N))}.
\end{equation}
Similarly, since $1-(N/2q_2 + j/2)p' > 0$ provided by $2/p + N/q_2 <1$, the integral over $(t/2, t)$ is estimated by
\begin{align*}
	&\left \| \nabla^j \int^t_{t/2} S(t-s) P(\nabla^3 Q) Q \,ds \right\|_{L_{\infty}(\mathbb R^N)}\\ 
	&\enskip \le C \int^t_{t/2} (t-s)^{-\frac{N}{2q_2}-\frac{j}{2}} <s>^{-\frac{N}{q_1}-\ell_2} [Q]_{\infty, \frac{N}{q_1}, t}<s>^{\ell_2} \| Q\|_{W^3_{q_2}(\mathbb R^N)}\,ds\\
	&\enskip \le C t^{-\frac{N}{q_1}-\ell_2} \left(\int^t_{t/2} (t-s)^{-\left(\frac{N}{2q_2}+\frac{j}{2}\right)p'}\,ds \right)^{1/p'} [Q]_{\infty, \frac{N}{q_1}, t} \|<s>^{\ell_2} Q\|_{L_p((0, t), W^3_{q_2}(\mathbb R^N))}\\
	&\enskip \le C t^{-\frac{2N}{q_1}+\frac{N}{2q_2}+\delta + \frac{1}{p'} -\left(\frac{N}{2q_2}+\frac{j}{2}\right)} [Q]_{\infty, \frac{N}{q_1}, t} \|<s>^{\ell_2} Q\|_{L_p((0, t), W^3_{q_2}(\mathbb R^N))}\\
	&\enskip \le C t^{-\frac{N}{q_1}-\frac{j}{2}} [Q]_{\infty, \frac{N}{q_1}, t} \|<s>^{\ell_2} Q\|_{L_p((0, t), W^3_{q_2}(\mathbb R^N))},
\end{align*}
where we have used $\delta < 1/p + N/q_1 - 1$, which combined with \eqref{D nabla3 Q1} implies that
\begin{equation}\label{D nabla3 Q infty}
\begin{aligned}
	&\left \| \nabla^j \int^t_0 S(t-s) P(\nabla^3 Q) Q \,ds \right\|_{L_{\infty}(\mathbb R^N)}\\
	&\enskip \le C t^{-\frac{N}{q_1}-\frac{j}{2}} ([Q]_{q_1, \frac{N}{2q_1}, t} \|<s>^{\ell_1} Q\|_{L_p((0, t), W^3_{q_1}(\mathbb R^N))} + [Q]_{\infty, \frac{N}{q_1}, t}\|<s>^{\ell_2} Q\|_{L_p((0, t), W^3_{q_2}(\mathbb R^N))}).
\end{aligned}
\end{equation}
Similarly,
\begin{equation}\label{D nabla3 Q i}
\begin{aligned}
	&\left \| \nabla^j \int^t_0 S(t-s) P(\nabla^3 Q) Q \,ds \right\|_{L_{q_1}(\mathbb R^N)}\\
	&\enskip \le C t^{-\frac{N}{2q_1} -\frac{j}{2}} ([Q]_{q_1, \frac{N}{2q_1}, t} \|<s>^{\ell_1} Q\|_{L_p((0, t), W^3_{q_1}(\mathbb R^N))} \\
	&\quad + [Q]_{\infty, \frac{N}{q_1}, t}\|<s>^{\ell_1} Q\|_{L_p((0, t), W^3_{q_1}(\mathbb R^N))}),\\
	&\left \| \nabla^j \int^t_0 S(t-s) P(\nabla^3 Q) Q \,ds \right\|_{L_{q_2}(\mathbb R^N)}\\
	&\enskip \le C t^{-\frac{N}{q_1} + \frac{N}{2q_2}-\frac{j}{2}} ([Q]_{q_1, \frac{N}{2q_1}, t} \|<s>^{\ell_1} Q\|_{L_p((0, t), W^3_{q_1}(\mathbb R^N))} \\
	&\quad + [Q]_{\infty, \frac{N}{q_1}, t}\|<s>^{\ell_2} Q\|_{L_p((0, t), W^3_{q_2}(\mathbb R^N))}).
\end{aligned}
\end{equation}

Since another Duhamel term with $(\nabla^2 Q)Q$ is estimated in the same manner as $(\nabla^3 Q) Q$, together with \eqref{decay Q}, \eqref{D active q1}, \eqref{D active q2}, \eqref{D active qinfty}, \eqref{D u nabla u infty}, \eqref{D u nabla u i}, \eqref{D nabla3 Q infty}, and \eqref{D nabla3 Q i} we have
\begin{equation}\label{decay u short}
\begin{aligned}
	&[u]_{\infty, \frac{N}{q_1}-\frac12, (2, T)} + [\nabla u]_{\infty, \frac{N}{q_1}, (2, T)}\\
	& \enskip \le C \{\|u_0\|_{L_{q_1/2}(\mathbb R^N)} + E_0(T) + E_2(T) + \kappa(\|Q_0\|_{L_{q_1/2}(\mathbb R^N)} + \|Q_0\|_{B^{2(1-1/p)}_{q_2, p}} + D_0(T) + D_2(T))\},\\
	&[u]_{q_1, \frac{N}{2q_1}-\frac12, (2, T)} + [\nabla u]_{q_1, \frac{N}{2q_1}, (2, T)}\\
	& \enskip \le C \{\|u_0\|_{L_{q_1/2}(\mathbb R^N)} + E_0(T) + E_1(T) + \kappa(\|Q_0\|_{L_{q_1/2}(\mathbb R^N)} + \|Q_0\|_{B^{2(1-1/p)}_{q_1, p}} + D_0(T) + D_1(T))\},\\
	&[u]_{q_2, \frac{N}{q_1}-\frac{N}{2q_2} - \frac12, (2, T)} + [\nabla u]_{q_2, \frac{N}{q_1}-\frac{N}{2q_2}, (2, T)}\\
	& \enskip \le C \{\|u_0\|_{L_{q_1/2}(\mathbb R^N)} + E_0(T) + E_2(T) + \kappa(\|Q_0\|_{L_{q_1/2}(\mathbb R^N)} + \|Q_0\|_{B^{2(1-1/p)}_{q_2, p}} + D_0(T) + D_2(T))\}
\end{aligned}
\end{equation}
for $T>2$,
where we have set
\begin{align*}
	E_0(T) &= [u]_{q_1, \frac{N}{2q_1}-\frac12, T} [\nabla u]_{q_1, \frac{N}{2q_1}, T} + \sum^1_{j=0} [\nabla^j Q]_{q_1, \frac{N}{2q_1} + \frac{j}{2}, T}\|<s>^{\ell_1} Q\|_{L_p((0, T), W^3_{q_1}(\mathbb R^N))},\\
	E_1(T) &= [u]_{\infty, \frac{N}{q_1}-\frac12, T} [\nabla u]_{q_1, \frac{N}{2q_1}, T} + \sum^1_{j=0} [\nabla^j Q]_{\infty, \frac{N}{q_1} + \frac{j}{2}, T}\|<s>^{\ell_1} Q\|_{L_p((0, T), W^3_{q_1}(\mathbb R^N))},\\
	E_2(T) &= [u]_{\infty, \frac{N}{q_1}-\frac12, T} [\nabla u]_{q_2, \frac{N}{q_1}-\frac{N}{2q_2}, T} + \sum^1_{j=0} [\nabla^j Q]_{\infty, \frac{N}{q_1} + \frac{j}{2}, T}\|<s>^{\ell_2} Q\|_{L_p((0, T), W^3_{q_2}(\mathbb R^N))}.
\end{align*}
The corresponding estimates on $(0, \min\{2, T\})$ follow in the same manner as in section \ref{sec:decay u p>2}. Hence, we obtain
\begin{equation}\label{decay u}
\begin{aligned}
	&[u]_{\infty, \frac{N}{q_1}-\frac12, T} + [\nabla u]_{\infty, \frac{N}{q_1}, T}
	\le C \{\|u_0\|_{L_{q_1/2}(\mathbb R^N)} + \|u_0\|_{B^{2(1-1/p)}_{q_2, p}} + E_0(T) + E_2(T) \\
	& \enskip + \kappa(\|Q_0\|_{L_{q_1/2}(\mathbb R^N)} + \|Q_0\|_{B^{2(1-1/p)}_{q_2, p}} + D_0(T) + D_2(T))\},\\
	&[u]_{q_1, \frac{N}{2q_1}-\frac12, T} + [\nabla u]_{q_1, \frac{N}{2q_1}, T} \le C \{\|u_0\|_{L_{q_1/2}(\mathbb R^N)} + \|u_0\|_{B^{2(1-1/p)}_{q_1, p}} + E_0(T) + E_1(T) \\
	&\enskip + \kappa(\|Q_0\|_{L_{q_1/2}(\mathbb R^N)} + \|Q_0\|_{B^{2(1-1/p)}_{q_1, p}} + D_0(T) + D_1(T))\},\\
	&[u]_{q_2, \frac{N}{q_1}-\frac{N}{2q_2}-\frac12, T} + [\nabla u]_{q_2, \frac{N}{q_1}-\frac{N}{2q_2}, T} \le C \{\|u_0\|_{L_{q_1/2}(\mathbb R^N)} + \|u_0\|_{B^{2(1-1/p)}_{q_2, p}} + E_0(T) + E_2(T) \\
	&\enskip + \kappa(\|Q_0\|_{L_{q_1/2}(\mathbb R^N)} + \|Q_0\|_{B^{2(1-1/p)}_{q_2, p}} + D_0(T) + D_2(T))\}.
\end{aligned}
\end{equation}

\subsection{Weighted maximal regularity estimates of $u$}
Let $i=1, 2$.
Recall that $\widetilde \ell_i = \ell_i -1/2$.
Since $<t>^{\widetilde \ell_i} u$ and $<t>^{\widetilde \ell_i} p$ satisfy the shifted Stokes equation:
\[
	\left\{
	\begin{aligned}
		&\partial_t (<t>^{\widetilde \ell_i} u) + <t>^{\widetilde \ell_i} u - \mu \Delta <t>^{\widetilde \ell_i} u + \nabla <t>^{\widetilde \ell_i} p \\
		& \enskip = <t>^{\widetilde \ell_i} f(u, Q) - \kappa <t>^{\widetilde \ell_i} {\rm Div} Q + <t>^{\widetilde \ell_i} u + (\partial_t <t>^{\widetilde \ell_i}) u & \quad&\text{in $\mathbb R^N \times (0, T)$}, \\
		&{\rm div} <t>^{\widetilde \ell_i} u=0
		& \quad&\text{in $\mathbb R^N \times (0, T)$}, \\
%		&\partial_t Q -\Delta Q + aQ
%		=G & \quad&\text{in $\mathbb R^N \times (0, T)$}, \\
		&<t>^{\widetilde \ell_i} u|_{t=0} = u_0& \quad&\text{in $\mathbb R^N$}.
	\end{aligned}\right.
\]
Theorem \ref{thm:mr Stokes full} implies that
\begin{equation}\label{est:high}
\begin{aligned}
	&\|<t>^{\widetilde \ell_i} \partial_t u\|_{L_p((0, T), L_{q_i}(\mathbb R^N))} + \|<t>^{\widetilde \ell_i} u\|_{L_p((0, T), W^2_{q_i}(\mathbb R^N))} + \|<t>^{\widetilde \ell_i} \nabla p\|_{L_p((0, T), L_{q_i}(\mathbb R^N))} \\
	&\enskip \le C (\|u_0\|_{B^{2(1-1/p)}_{q_i, p}} + \|<t>^{\widetilde \ell_i} f(u, Q)\|_{L_p((0, T), L_{q_i}(\mathbb R^N))} \\
	&\quad + \kappa \|<t>^{\widetilde \ell_i} {\rm Div} Q\|_{L_p((0, T), L_{q_i}(\mathbb R^N))} + \|<t>^{\widetilde \ell_i} u\|_{L_p((0, T), L_{q_i}(\mathbb R^N))}).
\end{aligned}
\end{equation}
Let us estimate each term on the right-hand side separately.
First, we consider the nonlinear term.
Using hypothesis $1/p < \delta$, we observe that
\[
	1+ \left(\widetilde \ell_1 - \frac{3N}{2q_1} + \frac12 \right)p = 1 - \left(\frac{N}{q_1} + \delta \right)p < 1- \delta p < 0.
\]
Hence, by \eqref{est:non f1}
\begin{align*}
	\|<t>^{\widetilde \ell_1}(u \cdot \nabla) u\|_{L_p((0, T), L_{q_1}(\mathbb R^N))} 
	&\le C \left( \int^T_0 <t>^{\left(\widetilde \ell_1 - \frac{3N}{2q_1} + \frac12 \right)p}\,dt \right)^{1/p} [u]_{\infty, \frac{N}{q_1}-\frac12, T} [\nabla u]_{q_1, \frac{N}{2q_1}, T}\\
	&\le C [u]_{\infty, \frac{N}{q_1}-\frac12, T} [\nabla u]_{q_1, \frac{N}{2q_1}, T}.
\end{align*}
%Similarly, \eqref{est:non f2} gives
%\[
%	\|<t>^{\widetilde \ell_2}(u \cdot \nabla) u\|_{L_p((0, T), L_{q_2}(\mathbb R^N))} 
%	\le C [u]_{\infty, \frac{N}{q_1}-\frac12, T} [\nabla u]_{q_2, \frac{N}{q_1}-\frac{N}{2q_2}, T}
%\]
%if $1/p < \delta$.
%Note that $\widetilde \ell_i = \ell_i - 1/2$.
%By \eqref{est:non f3} and \eqref{est:non f4}, it follows that
The corresponding $L_{q_2}$ estimate follows in the same manner. 
Moreover, using \eqref{est:non f3} and \eqref{est:non f4} together with $\widetilde \ell_i  =\ell_i  -1/2$, we obtain
%\begin{align*}
%	<t>^{\widetilde \ell_i}\|(\nabla^2 Q) \nabla Q\|_{L_{q_i}(\mathbb R^N)}
%	& \le C <t>^{-\frac12} \|\nabla Q\|_{L_\infty(\mathbb R^N)} <t>^{\ell_i}\|\nabla^2 Q\|_{L_{q_i}(\mathbb R^N)}\\
%	& \le C <t>^{-\frac12 - \left(\frac{N}{q_1} + \frac12 \right)} [\nabla Q]_{\infty, \frac{N}{q_1} + \frac12, T} <t>^{\ell_i}\|\nabla^2 Q\|_{L_{q_i}(\mathbb R^N)},\\
%	<t>^{\widetilde \ell_i}\|(\nabla^3 Q) Q\|_{L_{q_i}(\mathbb R^N)}
%	& \le C <t>^{-\frac12} \|Q\|_{L_\infty(\mathbb R^N)} <t>^{\ell_i}\|\nabla^3 Q\|_{L_{q_i}(\mathbb R^N)}\\
%	& \le C <t>^{-\frac12 - \frac{N}{q_1}} [Q]_{\infty, \frac{N}{q_1}, T} <t>^{\ell_i}\|\nabla^3 Q\|_{L_{q_i}(\mathbb R^N)},
%\end{align*}
%which gives
%\begin{align*}
%	\|<t>^{\widetilde \ell_i}(\nabla^2 Q) \nabla Q\|_{L_p((0, T), L_{q_i}(\mathbb R^N))}
%	%&\enskip \le C \left(\int^T_0 <t>^{-\left( \frac{N}{q_1} +1 \right)p'}\,dt \right)^{1/p'} [\nabla Q]_{\infty, \frac{N}{q_1}+\frac12, (0, T)} \|<t>^{\ell_i} \nabla^2 Q\|_{L_p((0, T), L_{q_i}(\mathbb R^N))}\\
%	&\le C[\nabla Q]_{\infty, \frac{N}{q_1}+\frac12, (0, T)} \|<t>^{\ell_i} \nabla^2 Q\|_{L_p((0, T), L_{q_i}(\mathbb R^N))},\\
%	\|<t>^{\widetilde \ell_i}(\nabla^3 Q) Q\|_{L_p((0, T), L_{q_i}(\mathbb R^N))}
%	%&\enskip \le C\left(\int^T_0 <t>^{-\left( \frac{N}{q_1} +\frac12 \right)p'}\,dt \right)^{1/p'}[Q]_{\infty, \frac{N}{q_1}, (0, T)} \|<t>^{\ell_i} \nabla^3 Q\|_{L_p((0, T), L_{q_i}(\mathbb R^N))}\\
%	&\le C[Q]_{\infty, \frac{N}{q_1}, (0, T)} \|<t>^{\ell_i} \nabla^3 Q\|_{L_p((0, T), L_{q_i}(\mathbb R^N))}.
%\end{align*}
%Therefore, we have
\begin{equation}\label{est:high non}
	\|<t>^{\widetilde \ell_i} f(u, Q)\|_{L_p((0, T), L_{q_i}(\mathbb R^N))} \le C E_i(T).
\end{equation}

Next, we consider the active term.
Since $1/p < \delta$, the right-hand side of the following estimate is integrable in time,
\begin{align*}
	<t>^{\widetilde \ell_i} \|{\rm Div} Q\|_{L_{q_i}(\mathbb R^N)} &\le C<t>^{-(\delta + 1)}[\nabla Q]_{q_i, \widetilde \ell_i + \delta +1, T},
%	<t>^{\widetilde \ell_2} \|{\rm Div} Q\|_{L_{q_2}(\mathbb R^N)} &\le C<t>^{-(\delta + 1)}[\nabla Q]_{q_2, \frac{N}{q_1}-\frac{N}{2q_2} + \frac12, T},
\end{align*}
we have
\begin{align*}
	 \|<t>^{\widetilde \ell_i} {\rm Div} Q\|_{L_p((0, T), L_{q_i}(\mathbb R^N))} &\le C[\nabla Q]_{q_i, \widetilde \ell_i + \delta +1, T}
%	\|<t>^{\widetilde \ell_2} {\rm Div} Q\|_{L_p((0, T), L_{q_2}(\mathbb R^N))} & \le C[\nabla Q]_{q_2, \frac{N}{q_1}-\frac{N}{2q_2} + \frac12, T}.
\end{align*}
for $i=1, 2$.
Combining these estimates with \eqref{decay Q} gives
\begin{equation}\label{est:high active}
	 \|<t>^{\widetilde \ell_i} {\rm Div} Q\|_{L_p((0, T), L_{q_i}(\mathbb R^N))} \le C (\|Q_0\|_{L_{q_1/2}(\mathbb R^N)} + \|Q_0\|_{B^{2(1-1/p)}_{q_i, p}} + D_0(T) + D_i(T)).
\end{equation}

It remains to estimate the lower-order term. 
Similar to ${\rm Div} Q$,
%\begin{align*}
%	<t>^{\widetilde \ell_i} \|u\|_{L_{q_i}(\mathbb R^N)} &\le C <t>^{-\delta} [u]_{q_i, \widetilde \ell_i + \delta, T}.
%%	<t>^{\widetilde \ell_2} \|u\|_{L_{q_2}(\mathbb R^N)} &\le C <t>^{-\delta} [u]_{q_2, \frac{N}{q_1}-\frac{N}{2q_2}-\frac12, T}
%\end{align*}
since $1/p < \delta$,
%\[
%	1 + \left\{\widetilde \ell_1 - \left( \frac{N}{2q_1} - \frac12 \right) \right\}p = 1- \delta p<0, \quad
%	1 + \left\{\widetilde \ell_2 - \left( \frac{N}{2q_2} + \frac12 \right) \right\}p = 1- \delta p<0,
%\] 
it follows from \eqref{decay u} that
\begin{equation}\label{est:high low}
\begin{aligned}
	&\|<t>^{\widetilde \ell_i} u\|_{L_p((0, T), L_{q_i}(\mathbb R^N))}
	\le C\{\|u_0\|_{L_{q_1/2}(\mathbb R^N)} + \|u_0\|_{B^{2(1-1/p)}_{q_i, p}} + E_0(T) + E_i(T) \\
	&\enskip + \kappa(\|Q_0\|_{L_{q_1/2}(\mathbb R^N)} + \|Q_0\|_{B^{2(1-1/p)}_{q_i, p}} + D_0(T) + D_i(T))\}.
\end{aligned}
\end{equation}
Finally, combining \eqref{est:high} with \eqref{est:high non}, \eqref{est:high active}, and \eqref{est:high low}, we obtain
\begin{equation}\label{est:high1}
\begin{aligned}
	&\|<t>^{\widetilde \ell_i} \partial_t u\|_{L_p((0, T), L_{q_i}(\mathbb R^N))} + \|<t>^{\widetilde \ell_i} u\|_{L_p((0, T), W^2_{q_i}(\mathbb R^N))}\\
	&\enskip \le C \{\|u_0\|_{L_{q_1/2}(\mathbb R^N)} + \|u_0\|_{B^{2(1-1/p)}_{q_i, p}} + E_0(T) + E_i(T) \\
	&\quad + \kappa(\|Q_0\|_{L_{q_1/2}(\mathbb R^N)} + \|Q_0\|_{B^{2(1-1/p)}_{q_i, p}} + D_0(T) + D_i(T))\}.
\end{aligned}
\end{equation}

\subsection{Conclusion}
Summing up, \eqref{decay Q}, \eqref{est:high Q1}, \eqref{decay u}, and \eqref{est:high1} furnish that
\[
\begin{aligned}
	\mathcal M(u, Q)(T)
	&\le C \left\{\mathcal I + \sum_{i=0}^2 E_i(T) + (1 + \kappa) \left(\mathcal I + \sum_{i=0}^2 D_i(T)\right) + \mathcal M(u, Q)(T)^2 + \mathcal M(u, Q)(T)^3\right\}\\
	& \le C(1 + \kappa)(\mathcal I + \mathcal M(u, Q)(T)^2 + \mathcal M(u, Q)(T)^3),
\end{aligned}
\]
which completes the proof of \eqref{apriori a=0}.

\begin{remark}\label{rem loss}
We note that the loss of one-half power in the decay rate of the velocity field in the case $a=0$ is not due to our treatment of the active coupling term as an external force. In fact, the same loss can be observed by considering the semigroup associated with the linear coupled system.

Applying the Fourier transform to the homogeneous linear coupled system with $a=0$, we obtain
\[
	\widehat u(t,\xi)
	=e^{-\mu t|\xi|^2} \widehat u_0(\xi)
	-i \kappa t P(\xi)\widehat Q_0(\xi) \xi
	\int_0^1 e^{-c_\theta t|\xi|^2} \,d\theta,
\]
where $P(\xi)=I-\xi\otimes\xi/|\xi|^2$ for $\xi\neq0$ and $c_\theta=(1-\theta)\mu+\theta\nu$.

In the low-frequency part $|\xi| \sim t^{-1/2}$ as $t \to \infty$, we have
\[
	t |\xi| \int_0^1 e^{-c_\theta t|\xi|^2} \,d\theta
	\sim t^{1/2},
\]
which suggests a loss of one-half power in the decay rate of the velocity compared with that of the Stokes semigroup. 
To see how this factor appears in the $L_r$-$L_q$ decay estimates of the coupling term, let
$E(x, t) = \mathcal F^{-1}[P(\xi) e^{-t |\xi|^2}](x)$ denote the fundamental solution of the Stokes equation. 
The kernel associated with the coupling term is given by
\[
	K(x, t) = t \int_0^1\nabla E(x, c_\theta t) \,d\theta.
\]
Using the pointwise estimate
\[
	|\nabla E(x, t)|\le C(|x| + \sqrt{t})^{-N-1},
\]
we obtain
\[
	\|K(\cdot, t)\|_{L_s(\mathbb R^N)}
	\le Ct^{-\frac N2 (1-\frac1s) + \frac12}
\]
for $1 \le s \le \infty$ and $t>0$. 
Hence, by Young's inequality, we have
\[
	\|u(t)-S(t) u_0\|_{L_q(\mathbb R^N)}
	\le C \kappa t^{-\frac N2(\frac1r-\frac1q)+\frac12}
	\|Q_0\|_{L_r(\mathbb R^N)}
\]
for $\kappa>0$, $1 \le r \le q \le \infty$, and $t>0$, where $\{S(t)\}_{t \ge 0}$ is the Stokes semigroup.

Thus, the factor $t^{1/2}$ arising from the low-frequency behavior of the coupling multiplier is also reflected in the $L_r$-$L_q$ decay estimates. 
This shows that the direct analysis of the coupled semigroup yields the same loss of one-half power in the decay estimates as that obtained by treating the active coupling term as an external force.
\end{remark}

\section{The zero-activity limit}
In this section, we prove Theorem \ref{thm:lim}. 
Let $(u^\kappa, p^\kappa, Q^\kappa)$ denote the solution to the system with activity parameter $\kappa>0$ and initial data $(u_0^\kappa, Q_0^\kappa)$, namely,
\begin{equation}\label{nonlinear4}
\left\{
	\begin{aligned}
		&\partial_t u^\kappa - \mu \Delta u^\kappa + \nabla p^\kappa = f(u^\kappa, Q^\kappa) - \kappa {\rm Div} Q^\kappa,
		\enskip
		{\rm div} u^\kappa=0
		& \quad&\text{in $\mathbb R^N \times (0, T)$}, \\
		&\partial_t Q^\kappa -\nu \Delta Q^\kappa + aQ^\kappa
		=G(u^\kappa, Q^\kappa) & \quad&\text{in $\mathbb R^N \times (0, T)$}, \\
		&(u^\kappa, Q^\kappa)|_{t=0} = (u^\kappa_0, Q^\kappa_0)& \quad&\text{in $\mathbb R^N$}.
	\end{aligned}\right.
\end{equation}
The following system is the passive system corresponding to \eqref{nonlinear4}.
\begin{equation}\label{nonlinear5}
\left\{
	\begin{aligned}
		&\partial_t u - \mu \Delta u + \nabla p = f(u, Q),
		\enskip
		{\rm div} u=0
		& \quad&\text{in $\mathbb R^N \times (0, T)$}, \\
		&\partial_t Q -\nu \Delta Q + aQ
		=G(u, Q) & \quad&\text{in $\mathbb R^N \times (0, T)$}, \\
		&(u, Q)|_{t=0} = (u_0, Q_0)& \quad&\text{in $\mathbb R^N$}.
	\end{aligned}\right.
\end{equation}
To consider the zero-activity limit, uniform estimates for the solutions to the active system  \eqref{nonlinear4} with respect to $\kappa$ are crucial. 
Hence, throughout this section, we only keep track of the dependence of the constants on $\kappa$, and disregard their dependence on $a$.

Fix $\kappa_0>0$ and let $0 < \kappa \le \kappa_0$.
Recalling \eqref{iteration} and absorbing all constants depending on $a$ into $C_1$, we have 
\[
	\mathcal N_1(u^\kappa)(T) + \mathcal N_2(Q^\kappa)(T) \le C_1(1 + \kappa_0) (\mathcal I (u_0^\kappa, Q_0^\kappa) + \epsilon^2),
\]
where $C_1$ is a constant independent of $\kappa$, $\epsilon$, and $T$. 
Similarly, for the passive system \eqref{nonlinear5}, the argument used in the proof of 
\eqref{iteration} yields that
\[
	\mathcal N_1(u)(T) + \mathcal N_2(Q)(T) \le C_2( \mathcal I (u_0, Q_0) + \epsilon^2),
\]
where $C_2$ is a constant independent of $\epsilon$ and $T$. 
Set 
\[
	\epsilon_0 = \min \left \{\frac{1}{2C_1 (1 + \kappa_0)}, \frac{1}{2C_2} \right \}.
\] 
Then for any
$0 < \epsilon \le \epsilon_0$, if
\[
	\sup_{0 < \kappa \le \kappa_0} \mathcal I (u_0^\kappa, Q_0^\kappa) \le \epsilon^2, \quad
	\mathcal I (u_0, Q_0)  \le \epsilon^2,
\]
the fixed-point argument used in the proof of Theorem \ref{global} applies uniformly for $0 < \kappa \le \kappa_0$.
Consequently, \eqref{nonlinear4} and \eqref{nonlinear5} have unique global solutions $(u^\kappa, Q^\kappa, p^\kappa)$ and $(u, Q, p)$, respectively, satisfying
\begin{equation}\label{est:global}
\begin{aligned}
	\sup_{0 < \kappa \le \kappa_0} \left(\mathcal N_1(u^\kappa)(\infty) + \mathcal N_2(Q^\kappa)(\infty)\right) \le \epsilon, \quad
	\mathcal N_1(u)(\infty) + \mathcal N_2(Q)(\infty) \le \epsilon.
\end{aligned}
\end{equation}
Set $w = u^\kappa- u$, $S = Q^\kappa - Q$, and $\pi = p^\kappa - p$.
Then $(w, S, \pi)$ satisfies
\begin{equation}\label{nonlinear6}
\left\{
	\begin{aligned}
		&\partial_t w - \mu \Delta w + \nabla \pi = f(u^\kappa, Q^\kappa) - f(u, Q) - \kappa {\rm Div} Q^\kappa,
		\enskip
		{\rm div} w=0
		& \quad&\text{in $\mathbb R^N \times (0, T)$}, \\
		&\partial_t S -\nu \Delta S + aS
		=G(u^\kappa, Q^\kappa) - G(u, Q) & \quad&\text{in $\mathbb R^N \times (0, T)$}, \\
		&(w, S)|_{t=0} = (u^\kappa_0 - u_0, Q^\kappa_0 - Q_0)& \quad&\text{in $\mathbb R^N$}.
	\end{aligned}\right.
\end{equation}
Applying the estimates for the heat and Stokes equations: \eqref{est:mr Q1}, \eqref{sup Q}, \eqref{mr u1}, \eqref{sup}, and \eqref{mr u2} to \eqref{nonlinear6}, for any $0 < T < \infty$, and then letting $T \to \infty$, we obtain
\begin{equation}\label{lim mr}
\begin{aligned}
	&\mathcal N_1(w)(\infty) + \mathcal N_2(S)(\infty)
	\le C \Big{\{}\mathcal I (u_0^\kappa - u_0, Q_0^\kappa- Q_0) \\
	& \quad + \sum_{q = q_1/2, q_1, q_2} (\|<t>^{\beta} (f(u^\kappa, Q^\kappa) - f(u, Q))\|_{L_p(\mathbb R_+, L_q(\mathbb R^N))} + \kappa \|<t>^{\beta} {\rm Div} Q^\kappa\|_{L_p(\mathbb R_+, L_q(\mathbb R^N))}\\
	& \quad + \|e^{\gamma t}(G(u^\kappa, Q^\kappa) - G(u, Q))\|_{L_p(\mathbb R_+, W^1_q(\mathbb R^N))}) \Big{\}},\\
	&\sum_{q=q_1, q_2} \|<t>^{\beta} \nabla \pi\|_{L_p(\mathbb R_+, L_q(\mathbb R^N))} \\
	&\enskip \le C\sum_{q=q_1, q_2} (\|<t>^{\beta} (f(u^\kappa, Q^\kappa) - f(u, Q))\|_{L_p(\mathbb R_+, L_q(\mathbb R^N))} + \kappa \|<t>^{\beta} {\rm Div} Q^\kappa\|_{L_p(\mathbb R_+, L_q(\mathbb R^N))})
\end{aligned}
\end{equation}
where we have used the fact that the constants in the above estimates are independent of $T$.
In the same manner as \eqref{esnon} and \eqref{esnon3}, together with \eqref{est:global}, we have
\begin{equation}\label{lim esnon}
\begin{aligned}
	&\|<t>^{\beta} (f(u^\kappa, Q^\kappa) - f(u, Q))\|_{L_p(\mathbb R_+, L_q(\mathbb R^N))} + 
	\|e^{\gamma t}(G(u^\kappa, Q^\kappa) - G(u, Q))\|_{L_p(\mathbb R_+, W^1_q(\mathbb R^N))} \\
	&\enskip \le C(\mathcal N_1(w)(\infty) + \mathcal N_2(S)(\infty)) \sum^2_{j=1}(\mathcal N_1(u^\kappa)(\infty) + \mathcal N_2(Q^\kappa)(\infty) + \mathcal N_1(u)(\infty) + \mathcal N_2(Q)(\infty))^j\\
	&\enskip \le C \epsilon (\mathcal N_1(w)(\infty) + \mathcal N_2(S)(\infty))
\end{aligned}
\end{equation}
for $q=q_1/2, q_1, q_2$,
where $C$ is a constant independent of $\kappa$ and $\epsilon$,
which combined with \eqref{lim mr} and \eqref{est:global}, yield that
\begin{equation}\label{lim mr2}
\begin{aligned}
	\mathcal N_1(w)(\infty) + \mathcal N_2(S)(\infty)
	&\le C_3 (\mathcal I (u_0^\kappa - u_0, Q_0^\kappa- Q_0) + \epsilon (\mathcal N_1(w)(\infty) + \mathcal N_2(S)(\infty))
	 + \kappa \epsilon),\\
	\sum_{q=q_1, q_2} \|<t>^{\beta} \nabla \pi\|_{L_p(\mathbb R_+, L_q(\mathbb R^N))} &\le C_4 (\epsilon (\mathcal N_1(w)(\infty) + \mathcal N_2(S)(\infty)) + \kappa \epsilon).
\end{aligned}
\end{equation}
Set 
\[
	\epsilon_1 = \min \left \{\epsilon_0, \frac{1}{2C_3} \right \}.
\]
Then for any $0 < \epsilon \le \epsilon_1$, the first estimate of \eqref{lim mr2} furnishes that
\[
	\mathcal N_1(w)(\infty) + \mathcal N_2(S)(\infty)
	\le 2C_3 (\mathcal I (u_0^\kappa - u_0, Q_0^\kappa- Q_0) + \kappa \epsilon),
\]
which, together with the convergence of the initial data \eqref{converge initial}, implies that
\begin{equation}\label{est:lim}
	\mathcal N_1(w)(\infty) + \mathcal N_2(S)(\infty)
	\to 0
\end{equation}
as $\kappa \to 0$.
Combining the second estimate in \eqref{lim mr2} with \eqref{est:lim}, we obtain
\[
	\sum_{q=q_1, q_2} \|<t>^{\beta} \nabla \pi\|_{L_p(\mathbb R_+, L_q(\mathbb R^N))} \to 0
\]
as $\kappa \to 0$,
which completes the proof of Theorem \ref{thm:lim}.

\end{document}